\documentclass[a4paper,10pt]{article}

\usepackage[a4paper]{geometry}

\usepackage{amsmath, amsthm, amssymb, soul}
\numberwithin{equation}{section}

\usepackage{aliascnt}
\usepackage[hidelinks]{hyperref}
\usepackage[nameinlink]{cleveref}

\usepackage{xcolor}
\definecolor{sunburstorange}{HTML}{FF8E00}

\usepackage{bm}
\usepackage{mathtools}
\newcommand{\Rho}{P}

\newcommand{\R}{{\mathbb R}}
\newcommand{\Rd}{{\R^d}}

\newcommand{\defeq}{\coloneqq}
\newcommand{\mob}{\mathfrak{m}}

\DeclareMathOperator{\supp}{supp}

\newtheorem{theorem}{Theorem}[section]
\newaliascnt{lemma}{theorem}
\newtheorem{lemma}[lemma]{Lemma}
\aliascntresetthe{lemma}
\newaliascnt{proposition}{theorem}
\newtheorem{proposition}[proposition]{Proposition}
\aliascntresetthe{proposition}
\newaliascnt{corollary}{theorem}

\aliascntresetthe{corollary}
\newtheorem{definition}{Definition}[section]
\theoremstyle{definition}
\newaliascnt{remark}{theorem}
\newtheorem{remark}[remark]{Remark}
\aliascntresetthe{remark}

\usepackage{subcaption}
\usepackage{enumitem}
\newlist{enumerateroman}{enumerate}{1}
\setlist[enumerateroman]{label=\textup{(\roman*)}, ref=\textup{(\roman*)}, wide, labelindent=0pt}
\newlist{enumeratealpha}{enumerate}{1}
\setlist[enumeratealpha]{label=(\alph*), ref=(\alph*), wide, labelindent=0pt}

\usepackage[backend=biber,giveninits=true,url=false,eprint=false]{biblatex}
\newcommand{\Z}{\mathbb{Z}}
\newcommand{\N}{\mathbb{N}}
\newcommand{\s}{\textup{sign}}
\newcommand{\E}{\mathcal{E}}
\newcommand{\I}{\mathcal{I}}
\newcommand{\T}{\mathcal{T}}
\newcommand{\SSS}{\mathcal{S}}

\usepackage{todonotes}

\title{Finite-volume schemes for \\ the Porous-Medium Equation with non-local pressure}
\author{Félix del Teso \and David Gómez-Castro \and Espen R. Jakobsen}
\date{}

\makeatletter
\newcommand{\addresses}{}
\newcommand{\address}[2][]{\g@addto@macro\addresses{\@address{#1}{#2}}}
\newcommand{\email}[1]{\g@addto@macro\addresses{\@email{#1}}}
\newcommand{\urladdr}[1]{\g@addto@macro\addresses{\@urladdr{#1}}}
\newcommand{\printaddresses}{\par\begingroup\footnotesize\interlinepenalty\@M
  \def\@address##1##2{\par\addvspace{\bigskipamount}\indent
    \if\relax\detokenize{##1}\relax\else(##1) \fi{\scshape ##2}\par}%
  \def\@email##1{\nobreak\indent\textit{Email address}:\space{\ttfamily ##1}\par}%
  \def\@urladdr##1{\nobreak\indent\textit{URL}:\space{\ttfamily ##1}\par}%
  \addresses\endgroup}
\makeatother

\address[F. del Teso]{Departamento de Matem\'aticas, Universidad Aut\'onoma de Madrid (UAM), Campus de Cantoblanco, 28049 Madrid, Spain}
\email{felix.delteso@uam.es}
\urladdr{https://sites.google.com/view/felixdelteso}

\address[D.~G\'omez-Castro]{Departamento de Matem\'aticas, Universidad Aut\'onoma de Madrid (UAM), Campus de Cantoblanco, 28049 Madrid, Spain \& Instituto de Ciencias Matem\'aticas, Consejo Superior de Investigaciones Cient\'ificas, Spain}
\email{david.gomezcastro@uam.es}
\urladdr{https://gomezcastro.xyz}

\address[E.~R.~Jakobsen]{Department of Mathematical Sciences, Norwegian University of Science and Technology}
\email{espen.jakobsen@ntnu.no}
\urladdr{https://folk.ntnu.no/erj}

\begin{document}

\maketitle

\begin{abstract}
  We construct and analyze an implicit upwind finite-volume scheme for the porous medium equation with nonlocal pressure. We prove existence of nonnegative discrete solutions, $L^p$ stability, and dissipation of the discrete energies. These estimates yield  $L^1$ convergence of the scheme. We identify the limits as weak solutions. Numerical experiments illustrate empirical convergence rates and the failure of the comparison principle.
\end{abstract}

\begin{quote}
  \par
\end{quote}

\setcounter{tocdepth}{1}
\tableofcontents

\section{Introduction}

In this paper we construct and analyze an implicit finite-volume scheme for the porous medium equation with nonlocal pressure
\begin{equation}\label{eq:pme}
  \begin{cases}
    \partial_t\rho=\nabla\cdot\bigl(\rho^{m-1}\nabla(-\Delta)^{-s}\rho\bigr)
                         & \text{in }\Omega\times(0,\infty),                \\
    \rho=0               & \text{in }(\R^d\setminus\Omega)\times[0,\infty), \\
    \rho(\cdot,0)=\rho_0 & \text{in }\Omega,
  \end{cases}
\end{equation}
where $m>1$, $s\in(0,1)$, $d>2s$, $\Omega\subset\R^d$ is open and bounded, and $0\leq\rho_0\in L^\infty(\R^d)$ vanishes outside $\Omega$.
We prove existence,  preservation of  positivity, stability, and energy estimates for the scheme, and use these estimates to obtain strong  $L^p$ convergence along subsequences, and identify limits as  weak solutions of \eqref{eq:pme}.
Sometimes we also consider a more general equation,
\begin{equation}\label{eq:pme lifted}
  \partial_t\rho=\nabla\cdot\bigl(\mob(\rho)\nabla(-\Delta)^{-s}\rho\bigr),
\end{equation}
with a %
nonnegative nondecreasing mobility $\mob$. %
Note that~\eqref{eq:pme lifted}  (and \eqref{eq:pme})  can be written as a conservation law $\partial_t\rho=-\nabla\cdot\bm F$, with flux $\bm F=\mob(\rho)\bm v$, velocity $\bm v=-\nabla\xi$, and (so-called) pressure $\xi=(-\Delta)^{-s}\rho$.

Formally setting
$s=0$ in equation \eqref{eq:pme} gives the classical model for degenerate diffusion and flow in %
porous media,
\[
  \partial_t\rho=\nabla\cdot\bigl(\rho^{m-1}\nabla\rho\bigr).
\]
This model is nowadays very well understood, see e.g.   %
the monograph \cite{Vazquez2006a}.
Equation~\eqref{eq:pme} is one of the two main nonlocal generalizations.
It was first introduced for $m= 2$ by Biler, Karch, and Monneau \cite{BiKaMo2010} as the derivative of a nonlinear nonlocal dislocation model. Caffarelli and V\'azquez~\cite{CaffarelliVazquez2011} studied it as a nonlinear porous medium flow with fractional potential pressure for the case $m=2$, and subsequently Stan, del Teso, and V\'azquez~\cite{stanFiniteInfiniteSpeed2016,stan2019ExistenceWeakSolutions} extended the theory to general $m>1$. For the Cauchy problem, these works establish existence of nonnegative weak solutions, energy estimates, and finite speed of propagation when $m\geq2$. The existence theory in~\cite{stan2019ExistenceWeakSolutions} covers all $m>1$ and includes nonnegative initial measures of finite mass. For $1<m<2$, infinite speed of propagation has been proved in dimension one. Explicit compactly supported self-similar solutions for $m=2$ were obtained by Biler, Imbert, and Karch in~\cite{bilerNonlocalPorousMedium2015}.
For the Newtonian case ($s=1$), Serfaty and V\'azquez~\cite{SerfatyVazquez2014} obtained weak solutions for $m=2$ by taking $s\uparrow1$.
Carrillo et al.~\cite{CarrilloGomezCastroVazquez2022AIHP,CarrilloGomezCastroVazquez2022ANONA} constructed radial self-similar profiles for nonlinear mobility.
On the torus, see~\cite{ChodronDeCourcelElbar2025} for existence of entropy solutions and weak--strong uniqueness.

The other nonlocal PME model is
\begin{align}\label{PME2}
  \partial_tu+(-\Delta)^\alpha u^m=0,
  \qquad \alpha\in(0,1).
\end{align}
Here the fractional Laplacian acts on a nonlinear function of the density. For $m>1$, this equation has comparison, $L^1$-contraction, and a general existence and uniqueness theory; nontrivial nonnegative solutions propagate instantaneously throughout the whole space~\cite{dePabloQuirosRodriguezVazquez2012}.
In contrast, the pressure model~\eqref{eq:pme} retains finite propagation for $m\geq2$, but does not have a comparison principle. Uniqueness of general weak solutions in several space dimensions remains open. In dimension one, comparison and uniqueness can instead be recovered through an integrated equation; see e.g.~\cite{delteso2023ConvergentFiniteDifferencequadrature} and the references therein.

The differences  between the two nonlocal PMEs  have direct consequences for numerical approximation. Upwind and monotone methods have a long history for scalar conservation laws, beginning with the work of Courant, Isaacson, and Rees, Godunov, and Engquist and Osher~\cite{CourantIsaacsonRees1952,Godunov1959,EngquistOsher1981}; see also~\cite{EGH00,LeVeque2002}. Related ideas have been developed for local and nonlocal degenerate diffusion equations. In particular, del Teso, Endal, and Jakobsen~\cite{DelTesoEndalJakobsen2019,DelTesoEndalJakobsen2018} give a convergence theory for monotone approximations of  generalisations of \eqref{PME2} of the form $\partial_tu-\mathcal L[\varphi(u)]=f$, where $\mathcal L$ is a symmetric diffusion operator and $\varphi$ is nondecreasing. Their analysis uses comparison and $L^1$-contraction to obtain stability and compactness under weak assumptions on the data,  and cruicially for passing to limits, %
a well-posedness theory for merely distributional solutions of the PDE
\cite{DeEnJa2017}. While the flux here is a nonlinear function of the unkown, the flux term in %
\eqref{eq:pme} has a product structure, %
between a nonlinear mobility and a nonlocal pressure gradient, both depending on the unknown. This destroys the monotonicity of the problem,
preventing the use of comparison %
and contraction arguments.
It also makes it impossible to have a distributional formulation of \eqref{eq:pme} with all derivatives on test functions as in \cite{DelTesoEndalJakobsen2019}.
All of this makes it much harder to construct %
convergent methods for \eqref{eq:pme}.

A convergent approximation for the pressure mode \eqref{eq:pme}l in dimension $d=1$ was constructed by del Teso and Jakobsen~\cite{delteso2023ConvergentFiniteDifferencequadrature}. For $m\geq2$, their method discretizes the equation for the cumulative density
\[
  w(x,t)=\int_{-\infty}^{x}\rho(y,t)\,dy,
  \qquad
  \partial_tw+|\partial_xw|^{m-1}(-\Delta)^{1-s}w=0,
\]
by a explicit-in-time finite difference scheme
and recovers the density by discrete differentiation. Monotonicity of the scheme for $w$ permits a viscosity solution analysis  and strong convergence to $w$, which then is used to show weak convergence to
the densities $\rho$ %
in the Rubinstein--Kantorovich distance. That work also identifies a finite-volume interpretation of the scheme when powers of the discrete Laplacian are used. This interpretation suggests an extension to several space dimensions, but the argument based on cumulative densities is no longer available. In the present paper we  construct such an extension, working  directly with the density and  even prove strong compactness and convergence  results using discrete energy and translation estimates.

Even though the theory of aggregation-diffusion equations does not cover non-integrable potentials and equation \eqref{eq:pme lifted},  formally %
\eqref{eq:pme lifted} belongs to this family of equations with a repulsive Riesz interaction potential and nonlinear mobility; see~\cite{GomezCastro2024} for an overview. This
formulation
motivates the upwind finite-volume construction of Carrillo, Chertock, and Huang~\cite{CarrilloChertockHuang2015}, its fully discrete energy-dissipating versions in~\cite{BailoCarrilloHu2020}, and the extensions to nonlinear mobilities in~\cite{BailoCarrilloHu2021}. Carrillo, Fronzoni, and S\"uli~\cite{CarrilloFronzoniSuli2025} analyzed a finite-element method for a model with linear mobility,  regularised by an additional linear second order diffusion term,
and a pressure defined through the spectral Neumann Laplacian.  In equation \eqref{eq:pme}, the diffusion is degenerate and comes entirely from the porous medium term with nonlocal pressure.
Closer to
our work are the convergence results of Bailo, Carrillo, Murakawa, and Schmidtchen~\cite{BailoCarrilloMurakawaSchmidtchen2020} and G\'omez-Castro~\cite{GC-fv-saturation}.
They impose regularity assumptions on the interaction potential and obtain spatial compactness from a local diffusion term. In our case, the gradient of the Riesz kernel is not locally integrable when $s\leq\frac12$. Thus the pressure gradient cannot be treated as a regular drift, and the fractional structure must enter both the construction and the analysis of the scheme.

We now describe our scheme. Let $h,\tau>0$, $\bm x_{\bm i}^{(h)}=h\bm i$, $t_n=n\tau$, and let $\Rho_{\bm i}^n$ approximate the average of $\rho(\cdot,t_n)$ over the cubic cell $Q_{\bm i}^{(h)}=\bm x_{\bm i}^{(h)}+h(-\frac12,\frac12)^d$. Writing $\mathcal I_h$ for the indices whose closed cells intersect $\Omega$, we consider
\begin{subequations}\label{eq:scheneFull}
  \begin{align}
    \frac{\Rho_{\bm i}^{n+1}-\Rho_{\bm i}^n}{\tau}
     & =-\sum_{k=1}^d
    \frac{F_{\bm i+\frac12\bm e_k}^{n+1}-F_{\bm i-\frac12\bm e_k}^{n+1}}{h},
     &                                                             & \bm i\in\mathcal I_h,\label{eq:scheme} \\
    F_{\bm i+\frac12\bm e_k}^{n+1}
     & =\mob(\Rho_{\bm i}^{n+1})(v_{\bm i+\frac12\bm e_k}^{n+1})_+
    +\mob(\Rho_{\bm i+\bm e_k}^{n+1})(v_{\bm i+\frac12\bm e_k}^{n+1})_-,\label{eq:FluxUW}                   \\
    v_{\bm i+\frac12\bm e_k}^{n+1}
     & =-\frac{\xi_{\bm i+\bm e_k}^{n+1}-\xi_{\bm i}^{n+1}}{h},
    \qquad \xi_{\bm i}^{n+1}=(-\Delta_h)^{-s}[\bm\Rho^{n+1}]_{\bm i}.\label{eq:pme xi}
  \end{align}
\end{subequations}
Here $a_+=\max\{a,0\}$, $a_-=\min\{a,0\}$, $-\Delta_h$ is the standard centered discrete Laplacian, and its negative fractional power is defined through the discrete heat semigroup. We impose $\Rho_{\bm i}^n=0$ for $\bm i\notin\mathcal I_h$ and initialize the scheme with the cell averages of $\rho_0$.

A key point is the choice of discretization of the pressure. A consistent quadrature of the Riesz potential does not automatically preserve the sign properties needed to control the numerical solution at its extrema. Our choice satisfies
\[
  (-\Delta_h)(-\Delta_h)^{-s}=(-\Delta_h)^{1-s},
\]
and the operator on the right has nonnegative interaction weights. Combined with upwinding and the discrete divergence-gradient structure, this identity gives positivity and $\ell^\infty$-stability. The resulting bounds also yield existence of solutions of the implicit scheme by a fixed-point argument, without a CFL restriction. The scheme has conservative flux form and its discrete mass is nonincreasing under the zero exterior condition. These properties do not require a comparison principle for the nonlinear scheme, which is in general not true.

A main part of the convergence analysis is to obtain compactness from two different energy estimates. First, the scheme dissipates a discrete version of the free energy
\[
  \E(\rho)=\frac12\int_{\R^d}\rho(-\Delta)^{-s}\rho\,dx.
\]
Its dissipation, together with the $\ell^\infty$-bound, controls the numerical flux in $\ell^2$. Second, we prove discrete dissipation estimates for $L^p$-energies %
and use a discrete Stroock--Varopoulos argument to control fractional Sobolev seminorms of powers of the density. These are discrete counterparts of the continuous energy estimates in~\cite{stanFiniteInfiniteSpeed2016}, and their proof requires a careful treatment of the upwind flux. We turn these bounds into uniform spatial translation estimates. A discrete regularization argument then combines spatial regularity with the flux bound to obtain time translation estimates. Strong compactness follows from the Riesz--Fr\'echet--Kolmogorov theorem.

For every sequence $(h,\tau)\to(0,0)$, the piecewise constant interpolations of the numerical solutions admit a subsequence converging strongly in $L^1(\R^d\times(0,T))$. We identify the limit as a weak solution of \eqref{eq:pme} for all $m>1$ and $s\in(0,1)$ with $d>2s$.
For $s\in[\frac12,1)$ and every $m>1$, and for $s\in(0,\frac12)$ and $1<m<2(1-s)/(1-2s)$, we obtain a weak solution by controlling the discrete velocity in $\ell_h^2(\Z^d)$.
For $s\in(0,\frac12)$ and $m\geq 2(1-s)/(1-2s)$, we use a convex energy dissipation with exponent $p=m-1$ to control the mobility in a discrete fractional Sobolev space. This allows us to remove the upwind error and pass to the limit in the dual formulation, adapting the argument of the continuous case in \cite{stan2019ExistenceWeakSolutions}.
The limit also inherits the uniform bounds and space-time translation estimates of the scheme.

Finally, we present numerical experiments that measure convergence against explicit self-similar solutions, illustrate the failure of comparison, and explore the large-time behavior for $m>2$. We also consider an example with a source term on a  nonconvex domain with complicated geometry.

The paper is organized as follows. \Cref{sec:dersch} derives the scheme and \Cref{sec:mainres} states the main results. \Cref{sec:apriori} proves existence, stability, and the energy estimates. \Cref{sec:compactness,sec:proof characterisation limit} establish compactness and identify the limits. \Cref{sec:numerics} contains the numerical experiments. The appendix collect auxiliary results for powers of the discrete Laplacian.

\subsection*{Notation}

We let $\chi_B$ denote the indicator function of the set $B$, $\chi_B(y)=1$ for $y\in B$ and $=0$ otherwise.
We introduce the $\ell^p_h$ spaces for $p\in[1,\infty]$: given $\mathbb{K}\subseteq \Z^d$ and  $ \bm \Psi:\mathbb{K} \to \R$, we say that $\bm \Psi\in \ell^p_h(\mathbb{K})$ if $\|\bm \Psi\|_{\ell^p_h(\mathbb{K})}<\infty$, where
\begin{equation*}
  \|\bm \Psi\|_{\ell^p_h(\mathbb{K})}\defeq \left\{
  \begin{aligned}
     & \bigg( h^d \sum_{\bm i \in \mathbb{K} } |\Psi_{\bm i}|^{p} \bigg)^{\frac 1 p}, & \textup{if} & \quad p\in[1,\infty), \\
     & \sup_{\bm i\in \mathbb{K}} |\Psi_i|,                                           & \textup{if} & \quad p=\infty.
  \end{aligned}
  \right.
\end{equation*}

\section{Derivation of the scheme}\label{sec:dersch}

We discretize equation \eqref{eq:pme lifted} by an upwind
finite-volume method in the spirit of \cite{EGH00}. As in
\cite{BailoCarrilloHu2021}, the scheme uses nonlinear mobilities $\mob$ and velocities determined by discrete pressure gradients. We write
the equation in the conservation law form,
\begin{equation}
  \partial_t \rho + \nabla\cdot\boldsymbol{F} = 0,
  \label{eq:fv-lifted-conservation}
\end{equation}
where the flux $\bm F$ is given by $\bm F=\mob(\rho) \bm v$ for a velocity by ${\bm v}=-\nabla \xi$ and (so-called) pressure $\xi=(-\Delta)^{-s} \rho$.

\paragraph{Discretization of the space-time domain.}
For a time step $\tau>0$, we defined discrete times $t_n=n\tau$
for $n\ge 0$ and intervals $I_n=(t_{n-1},t_n]$ for $n\ge 1$.  For $h>0$ and $\boldsymbol{i}\in\mathbb{Z}^d$, we define the  spatial  grid
points and the associated cubic cells by
\[
  \boldsymbol{x}_{\boldsymbol{i}}^{(h)} = h\boldsymbol{i},
  \qquad
  Q_{\boldsymbol{i}}^{(h)}
  = \boldsymbol{x}_{\boldsymbol{i}}^{(h)} + hQ,
  \qquad
  Q = \left(-\tfrac{1}{2},\tfrac{1}{2}\right)^d.
\]
We call a grid point interior if the closure of its %
cell intersects $\Omega$. The set of indices of interior grid points is thus
given by
\[
  \mathcal I_h
  = \left\{
  \boldsymbol{i}\in\mathbb{Z}^d
  \,\middle|\,
  \overline{Q_{\boldsymbol{i}}^{(h)}}\cap\Omega
  \ne \varnothing
  \right\},
\]
and the set $\Omega_h=\cup_{i\in \mathcal{I}_h}Q_{\boldsymbol{i}}^{(h)} $.
Let $\boldsymbol{e}_k$ denote the $k$th coordinate vector. We write
$\Gamma_{\boldsymbol{i}\pm\frac{1}{2}\boldsymbol{e}_k}^{(h)}$
for the faces of $Q_{\boldsymbol{i}}^{(h)}$ with outward normals
$\pm\boldsymbol{e}_k$, so that $
  \partial Q^{(h)}_{\bm i}=\cup_{\pm}\cup_{k=1}^d\Gamma_{\bm i \pm \frac 1 2 \bm e_{ k}}^{(h)}$.
Each cell has volume $h^d$ and each face
has measure $h^{d-1}$.

On this space-time grid we define
a piecewise constant interpolation $i_{h,\tau}$ such that for if $V\in \ell^1_h(\Z^d\times\{0,1,\dots,N\})$, then $i_{h,\tau} V\in L^1(\R^d\times[0,T])$ and is given by
\begin{align}\label{interp}
  (i_{h,\tau} V)(x,t)  \coloneqq \sum_{n=0}^{N}\sum_{i\in \mathcal I_h}V_{\bm i}^n\
  \chi_{\bm i}^n(x,t)
  \qquad \text{for}\qquad(t,x)\in\R^d\times[0,T], %
\end{align}
where $\chi_{\bm i}^n(x,t)=\chi_{Q^{(h)}_{\bm i}}(x) \, \chi_{(t_{n-1},t_n]}(t)$ for $n\geq 1$ and $\chi_{\bm i}^0(x,t)=\chi_{Q^{(h)}_{\bm i}}(x) \, \chi_{\{0\}}(t)$. Note that cell averages of $i_{h,\tau} V$ equals $V_{\bm i}^n$, that is $\frac1{\tau h^d}\int_{I_n}\int_{Q^{(h)}_{\bm i}}(i_{h,\tau} V)(x,t) \,dx\,dt=V^n_{\bm i}$.

\paragraph{Finite-volume discretization of the conservation law.}
For a cell $Q_{\boldsymbol{i}}^{(h)}\subset\Omega$,
integrating \eqref{eq:fv-lifted-conservation} over
$Q_{\boldsymbol{i}}^{(h)}\times I_n$ gives
\begin{equation}
  \int_{Q_{\boldsymbol{i}}^{(h)}}
  \rho(x,t_n)\,dx- \int_{Q_{\boldsymbol{i}}^{(h)}}\rho(x,t_{n-1})dx
  =
  -\int_{I_n}\int_{\partial Q_{\boldsymbol{i}}^{(h)}}
  \boldsymbol{F}(x,t)\cdot\boldsymbol{n}\,d\sigma(x)\,dt.
  \label{eq:fv-lifted-cell-balance}
\end{equation}
Let $P_{\boldsymbol{i}}^n$ approximate the average of $\rho(x,t_n)$
over the cell $Q_{\boldsymbol{i}}^{(h)}$ and, for each face
$\Gamma_{\boldsymbol{i}\pm\frac{1}{2}\boldsymbol{e}_k}^{(h)}$. Let also
$F_{\boldsymbol{i}\pm\frac{1}{2}\boldsymbol{e}_k}^n$ approximate the
average flux through that face
over the time interval $I_n$. That is,
\[
  P_{\boldsymbol{i}}^n
  \approx
  \frac{1}{h^d}
  \int_{Q_{\boldsymbol{i}}^{(h)}} \rho(x,t_n)\,dx,
  \qquad
  F_{\boldsymbol{i}\pm\frac{1}{2}\boldsymbol{e}_k}^n
  \approx
  \frac{1}{\tau h^{d-1}}
  \int_{I_n}
  \int_{\Gamma_{\boldsymbol{i}\pm\frac{1}{2}\boldsymbol{e}_k}^{(h)}}
  \boldsymbol{F}(x,t)\cdot\boldsymbol{e}_k\,d\sigma(x)\,dt.
\]
Substituting these
approximations into \eqref{eq:fv-lifted-cell-balance} and
dividing by $\tau h^d$ yields
\begin{equation}
  \frac{P_{\boldsymbol{i}}^n-P_{\boldsymbol{i}}^{n-1}}{\tau}
  =-\sum_{k=1}^d
  \frac{
    F_{\boldsymbol{i}+\frac{1}{2}\boldsymbol{e}_k}^n
    -
    F_{\boldsymbol{i}-\frac{1}{2}\boldsymbol{e}_k}^n
  }{h}.
  \label{eq:fv-lifted-discrete-balance}
\end{equation}

\paragraph{Discretization of the flux.}
We write the flux as $\boldsymbol{F}=\mob(\rho)\boldsymbol{v}$,
where $\boldsymbol{v}=-\nabla\xi$. At any interior face
$\Gamma_{\boldsymbol{i}+\frac{1}{2}\boldsymbol{e}_k}^{(h)}$,
we approximate the velocity in the direction $\boldsymbol{e}_k$
using the difference of the pressures in the two adjacent cells,
\[
  v_{\boldsymbol{i}+\frac{1}{2}\boldsymbol{e}_k}^{n}
  = -\frac{\xi_{\boldsymbol{i}+\boldsymbol{e}_k}^{n}
    -\xi_{\boldsymbol{i}}^{n}}{h}.
\]
We evaluate the mobility in the cell from which mass flows across
the face. This is the cell with index $\boldsymbol{i}$ when the
velocity is positive and the cell with index
$\boldsymbol{i}+\boldsymbol{e}_k$ when it is negative. This gives
the upwind flux
\[
  F_{\boldsymbol{i}+\frac{1}{2}\boldsymbol{e}_k}^{n}
  =
  \mob(P_{\boldsymbol{i}}^{n})
  \bigl(v_{\boldsymbol{i}+\frac{1}{2}\boldsymbol{e}_k}^{n}\bigr)_{+}
  +
  \mob(P_{\boldsymbol{i}+\boldsymbol{e}_k}^{n})
  \bigl(v_{\boldsymbol{i}+\frac{1}{2}\boldsymbol{e}_k}^{n}\bigr)_{-},
\]
where $a_{+}=\max\{a,0\}$ and $a_{-}=\min\{a,0\}$. In particular,
if $\mathrm{m}(0)=0$, the outgoing flux from an empty cell vanishes
even when the velocity at the face is nonzero.

Occasionally it will be useful to extract $\bm v$ from $\bm F$, and hence we introduce
\begin{equation}\label{theta}
  \theta_{\bm i + \frac 1 2 \bm e_k}^{n+1} = \mob(\Rho_{\bm i}^{n+1} ) \s_+ (v_{\bm i + \frac 1 2 \bm e_k}^{n+1}) + \mob(\Rho_{\bm i + e_k}^{n+1}) \s_- (v_{\bm i + \frac 1 2 \bm e_k}^{n+1}),
\end{equation}
where $\s_\pm (a) \ge 0$ are the positive and negative sign functions. In this way, we can write
\[
  F_{\bm i + \frac 1 2 \bm e_k}^{n+1}=  \theta_{\bm i + \frac 1 2 \bm e_k}^{n+1} v_{\bm i + \frac 1 2 \bm e_k}^{n+1}.
\]

\paragraph{Discretization of the pressure.}
For $0<s<1$ and $d>2s$, the inverse fractional Laplacian of a smooth,
rapidly decaying function $f$ admits the heat semigroup and Riesz
potential representations
\[
  (-\Delta)^{-s}[f](x)
  = \frac{1}{\Gamma(s)}\int_0^\infty
  e^{t\Delta}[f](x)\,\frac{dt}{t^{1-s}}
  = c_{d,-s}\int_{\mathbb R^d}
  \frac{f(y)}{|x-y|^{d-2s}}\,dy,
  \quad %
  c_{d,-s}=\tfrac{\Gamma(\frac{d}{2}-s)}{4^s\pi^{\frac{d}{2}}\Gamma(s)}. \
\]
For a grid function $\bm P=(P_{\bm i})_{\bm i\in\mathbb Z^d}$, we use
the standard centered discretization
\[
  -\Delta_h[\bm P]_{\bm i}
  = \frac{1}{h^2}\sum_{k=1}^d
  \bigl(2P_{\bm i}-P_{\bm i+\bm e_k}-P_{\bm i-\bm e_k}\bigr).
\]
We then choose the discrete heat semigroup $e^{t\Delta_h}$ to define the negative and positive fractional powers of $-\Delta_h$ as
\begin{align}\label{eq:pdlinverso}
  (-\Delta_h)^{-s}[\bm P]_{\bm i}
   & \coloneqq \frac{1}{\Gamma(s)}\int_0^\infty
  e^{t\Delta_h}[\bm P]_{\bm i}\,\frac{dt}{t^{1-s}}.
\end{align}

With this construction, we choose $\bm \xi^n = (-\Delta_h)^{-s} [\bm \Rho^n]$.
Our choice of discretization is motivated by three requirements of our theory:

\begin{enumerateroman}
  \item\label{it:req-maxprinciple}
  At a point $\bm i_0$ where $\bm P^n$ achieves its global maximum
  \[
    \frac{1}{h}\sum_{k=1}^d
    \bigl(v_{\bm i_0+\frac12\bm e_k}^n-v_{\bm i_0-\frac12\bm e_k}^n\bigr)
    = -\Delta_h[\bm\xi^n]_{\bm i_0} \ge 0,
  \]
  and the reverse inequality holds at a point of minimum.
  \item\label{it:req-energy}
  For the energy estimates,  the weights are symmetric so that
  \begin{align*}
    h^d\sum_{\bm i\in \Z^d}P_{\bm i }\,(-\Delta_h)^{\pm s}[\bm Q]_{\bm i}
  \end{align*}
  are positive-definite bilinear forms. Furthermore, the weights have estimates such that this energies yields suitable compactness.
  \item\label{it:req-consistency}
  Given $\phi\in C_c^\infty(\mathbb R^d)$ and  $\Phi_{\bm i}=\phi(h\bm i)$, we require the consistency
  \[
    \frac{(-\Delta_h)^{-s}[\bm\Phi]_{\bm \cdot+\bm e_k}
      -(-\Delta_h)^{-s}[\bm\Phi]}{h}
    \longrightarrow
    \partial_{x_k}(-\Delta)^{-s}\phi
    \qquad\text{as }h\to0^+.
  \]
\end{enumerateroman}
We present these and many other properties of the discretizations in \Cref{ap:proppowersdisclap}.

\section{Main results}\label{sec:mainres}

In this section we present the main results of the paper. First we give some properties of powers of the discrete Laplacian. Then we state existence, positivity preservation, and several $\ell^p$ and energy stability results for the scheme. Finally we prove compactness and convergence of the scheme, and use weak consistency arguments to identify limits as weak solutions of equation \eqref{eq:pme}. For several results, only simplified versions are presented here. The full results can be found in later sections of the paper.

\subsection{Discretization of the fractional Laplacian}
As our discretization for $(-\Delta)^s$ we choose the power of the discrete Laplacian (PDL) constructed in \Cref{sec:dersch} (see also \Cref{ap:proppowersdisclap}).
Introducing the weights
\[
  \omega_{\bm m}^{(\pm s,h)}
  \coloneqq \frac{1}{|\Gamma(\mp s)|}\int_0^\infty
  G_d(\bm m,t/h^2)\,\frac{dt}{t^{1\pm s}}
  \qquad \text{with }\bm m\ne\bm 0\text{ in the $+s$ case,}
\]
where $G_d$ is the heat kernel on the unit grid,
we can write $(-\Delta_h)^{-s}$ given in \eqref{eq:pdlinverso} as
\[
  (-\Delta_h)^{-s} [\bm \Rho]_{\bm i}  = \sum_{\bm j\in\mathbb Z^d} P_{\bm j}\,\omega_{\bm i-\bm j}^{(-s,h)}.
\]
The  positive powers powers $s\in (0,1)$ of the discrete Laplacian are given by
\begin{align*}
  (-\Delta_h)^s[\bm P]_{\bm i}
   & \coloneqq \frac{1}{\Gamma(-s)}\int_0^\infty
  \bigl(e^{t\Delta_h}[\bm P]_{\bm i}-P_{\bm i}\bigr)
  \,\frac{dt}{t^{1+s}} = \sum_{\bm j\ne\bm i}
  (P_{\bm i}-P_{\bm j})\,\omega_{\bm i-\bm j}^{(s,h)}.
\end{align*}
This  %
construction has the advantageous composition rule
\[
  (-\Delta_h)^{s_1}(-\Delta_h)^{s_2} = (-\Delta_h)^{s_1+s_2},
\]
for $s_1,s_2\in(-1,1]$ with $s_1+s_2\in(-1,1]$ and $d+2a>0$ for every negative $a\in\{s_1,s_2,s_1+s_2\}$.
These discretizations satisfy the requirements described in the derivation of the scheme presented in \Cref{sec:dersch}:
\begin{enumerateroman}

  \item For $s \in(0,1)$ we have $\omega_{\bm m}^{(1-s,h)} \ge 0$ for $\bm m\ne\bm 0$, and therefore the operator $(-\Delta_h)(-\Delta_h)^{-s}=(-\Delta_h)^{1-s}$
  has a maximum principle.

  \item is due to the symmetry of the weights $\omega_{\bm m}^{(\pm s,h)}$ and their decay estimate (cf. \Cref{lem:estweights})
  \[
    \omega_{\bm m}^{(\pm s,h)}
    \asymp \frac{h^d}{|h\bm m|^{d\pm 2s}},
    \qquad \bm m\ne\bm 0.
  \]

  \item is more technical, and we prove it in \Cref{lem:consisFraGra} below.
\end{enumerateroman}
We are unaware of any other discretization with properties \ref{it:req-maxprinciple}--\ref{it:req-consistency}.

This discretization has further nice properties we use in the proof.
In the continuous case,  the  Hardy-Littlewood-Sobolev inequality states that
for $d>2s$, $p \in (1, \tfrac{d}{2s})$, and $\frac1 {q}  = \frac 1 p - \frac{2s}{d}$
\begin{equation*}
  \left\|(-\Delta)^{-s} \rho\right\|_{L^{q}(\Rd)} \le C \left\|\rho\right\|_{L^p (\Rd)}.
\end{equation*}
We give a discrete version of this inequality that is needed for the proof below. Discrete versions have existed for a long time (see e.g. \cite{SteinWainger2000}), including %
for powers of discerete Laplacians in $d = 1$ \cite[Theorem 1.3]{CiaurriRoncalStingaTorreaVarona2018}. A proof for the general $d\geq1$ case is given in Appendix \ref{pf:HLS}.
\begin{lemma}%
  \label{eq:discrete HLS}
  Assume $s\in(0,1)$, $d>2s$, $p \in (1,\frac{d}{2s})$. Then there is a constant $C = C(p,d,s)$ such that for all  $\bm P\in\ell^p_{h}(\mathbb Z^d)$ and all $q>p$ satisfying $\frac1 {q}  = \frac 1 p - \frac{2s}{d}$,
  \begin{equation}
    \label{eq:continuity of discrete Riesz potential}
    \left\|(-\Delta_h)^{-s} [\bm \Rho]\right\|_{\ell^{q}_{h}(\mathbb Z^d)} \le C\left\|\bm \Rho\right\|_{\ell^p_{h}(\mathbb Z^d)}.
    \quad
  \end{equation}
\end{lemma}
We will also need the following  interpolation inequality whose proof is given %
in \Cref{sec:intepineq}.
\begin{lemma}
  \label{lem:spectral powers discrete Lap interpolation lemma}
  Assume $h>0$, $\bm P \in \ell^1_h(\Z^d)$, and $s = \theta s_1 + (1-\theta) s_2$ with $s_1, s_2,\theta \in [0,1]$. Then
  \begin{equation*}
    \| (-\Delta_h)^s [\bm \Rho] \|_{\ell^2_h(\Z^d)}
    \le
    \| (-\Delta_h)^{s_1} [\bm \Rho] \|_{\ell^2_h(\Z^d)}^\theta
    \| (-\Delta_h)^{s_2} [\bm \Rho] \|_{\ell^2_h(\Z^d)}^{1-\theta}.
  \end{equation*}
\end{lemma}

\subsection{Properties of the scheme}

We first establish the existence of solution of the scheme, along with $\ell^1$ and $\ell^\infty$ stability.
\begin{theorem}
  \label{thm:existence}
  Let $s\in(0,1)$, $d>2s$, $\Omega \subset \R^d$ open and bounded, $\mob(t)=t^{m-1}$ for some $m>1$, $h>0$ and $0\leq \bm \Rho^0 \in \ell^\infty_h(\Z^d)$.
  Then for all $n\geq 1$:
  \begin{enumeratealpha}
    \item\label{it:existence-exist} There exists a solution $0 \le \bm \Rho^{n}\in\ell^\infty_h(\Z^d)$ of \eqref{eq:scheneFull}.
    \item\label{it:existence-bounds} Any solution $0\leq\bm \Rho^n\in\ell^\infty_h(\Z^d)$ of \eqref{eq:scheneFull} satisfies
    \[
      \|\bm \Rho^{n}\|_{\ell^\infty_h(\mathcal I_h)} \leq \|\bm \Rho^{0}\|_{\ell^\infty_h(\mathcal I_h)}\qquad \textup{and} \qquad \|\bm \Rho^{n}\|_{\ell^1_{h}(\mathcal I_h)}\le \|\bm \Rho^{0}\|_{\ell^1_{h}(\mathcal I_h)},
    \]
  \end{enumeratealpha}
\end{theorem}

\begin{remark}
  Solutions have compact support since they are zero outside of $\Omega_h$ and thus they also belong to $\ell^1_h(\Z^d)$.
\end{remark}

The a priori estimates in \ref{it:existence-bounds} are proved in \Cref{step:pme discrete sup/inf decay} and then used to prove the existence in \ref{it:existence-exist} in
\Cref{lem:existence}.

Our scheme also satisfies two type of energy estimates which are discrete versions the energy estimates for the PDE \eqref{eq:pme}. As a consequence, numerical solutions also satisfy space-time translation estimates in $\ell_h^q$. To state these results, we introduce discrete versions of  $H^{-s}$ energy and $H^{1-s}$ the bilinear form
\begin{align}\label{E1}
  \E_h[\bm \Rho]\coloneqq\frac{h^{d}}{2}\sum_{\bm i \in \Z^d} \Rho_{\bm i} (-\Delta_h)^{-s}[\bm \Rho]_{\bm i}, \qquad \mathcal{A}_{1-s}^{(h)}(\bm P, \bm Q) \coloneqq  h^d \sum_{\bm i\in \Z^d} P_{\bm i} (-\Delta_h)^{1-s}[\bm Q]_{\bm i},
\end{align}
defined for compactly supported  function $\bm \Rho\in \ell^\infty_h(\Z^d)$.

\begin{theorem}
  \label{thm:energy estimates}
  Let $\mob(t) = t^{m-1}$ with $m > 1$.
  If $0\leq \bm \Rho^0 \in \ell^\infty_h(\Z^d)$  has  support in $\mathcal I_h$  and  $0\leq\bm P^k\in \ell^\infty_h(\Z^d)$ is a %
  solution of \eqref{eq:scheneFull} for $k=0,1,2,\dots,n$, then
  \begin{enumeratealpha}
    \item\label{it:energy-free} Dissipation of the free energy:
    \begin{align*}
      \E_{h}[\bm \Rho^{n}]+ \tau h^d\sum_{l=1}^n\sum_{\bm i\in \Z^d} \sum_{k=1}^d \theta_{\bm i + \frac 1 2 \bm e_k}^{l} |v_{\bm i + \frac 1 2 \bm e_k}^{l}|^2 \le \E_{h}[\bm \Rho^{0}].
    \end{align*}

    \item\label{it:energy-Lp} Dissipation of $\ell^p_h$ norms:  For $m>1$ and $p\geq1$,
    \begin{align}\label{eq:dissipation of Lp}
      h^d \sum_{\bm i\in \Z^d}  (\Rho_{\bm i}^{n})^p
       & + \tfrac{4p(p-1)}{(p+m-1)^2} \tau  \sum_{l=1}^n \mathcal{A}_{1-s}^{(h)}((\bm \Rho^{l})^{\frac{p+m-1}{2}},(\bm \Rho^{l})^{\frac{p+m-1}{2}})  \leq
      h^d \sum_{\bm i\in \Z^d} (\Rho_{\bm i}^{0})^p.
    \end{align}
    \item\label{it:energy-translation}  Translation estimates in $\ell^q_h$:  For every $q\in[1,\infty)$ there is a constant $C>0$ and exponents $\alpha, \beta \in (0,1)$ depending only on $q,d,s, \Omega, m,T$ and $\|\bm\Rho^0\|_{\ell^\infty(\Z^d)}$ such that
    \begin{align}
      \tau \sum_{l=1}^n\|P_{\cdot+ \bm k}^l-P^l\|^q_{\ell_h^q(\Z^d)} %
      \leq C |h{\bm k}|^\alpha,
      \qquad
      \tau \sum_{n=1}^{N-r}
      \|  \Rho^{n + r} -  \Rho^{n} \|^q_{\ell^q_h(\Z^d)}
      \le C
      |r \tau|^{\beta}.
    \end{align}
  \end{enumeratealpha}
\end{theorem}

We prove \ref{it:energy-free} %
in \Cref{lem:scheme free-energy dissipation2} and \ref{it:energy-Lp} %
in \Cref{prop:Sobolev-type estimate2}. In part \ref{it:energy-translation}, the translation estimates in space is proved in  \Cref{coro:equispace1} using the dissipation of $\ell_h^p$ energies in \ref{it:energy-Lp}, while  the translation estimate in time is proved in \Cref{thm:time equicont Lp} using bounds on the fluxes obtained from the free energy dissipation in \ref{it:energy-free}.

\subsection{Convergence and identification of limits}

A main result of this paper, is compactness and convergence along subsequences in $L^1$, of piecewise constant interpolations of solutions of the scheme.

\begin{theorem}\label{thm:conv1}
  Let $s\in(0,1)$, $d>2s$, $\Omega \subset \R^d$ open and bounded, $\mob(t)=t^{m-1}$ for some $m>1$ and $0\leq \rho_0 \in  L^\infty(\R^d)$ with support in $\Omega$. Let $h,\tau>0$,
  $0\leq\bm P^{n}\in\ell^\infty_h(\Z^d)$ be a solution of \eqref{eq:scheneFull}, and $\rho_{h,\tau}=i_{h,\tau} \bm P$
  its piecewise constant time-space interpolation \eqref{interp}.

  Then for every sequence $(h_k,\tau_k)\to0$,
  there is a subsequence $(h_j,\tau_j)\to0$ and a function $\rho\in L^1(\R^d \times[0,T))$ such that $\rho_{h_j,\tau_j}\to \rho$ in $L^1(\R^d \times[0,T))$ as $j\to+\infty$.
\end{theorem}

The proof of this result is given in \Cref{sec:proof conv1}.
\begin{remark}\label{rem:conv}
  \begin{enumeratealpha}
    \item\label{rem_a} Since $(\rho_{h,\tau})$ is bounded in $L^\infty$ by \Cref{thm:existence}, \Cref{thm:conv1} implies convergenvce in any $L^p$ for $p\in[1,\infty)$, \
    $\|\rho_{h_j,\tau_j}-\rho\|_{L^p(\R^d \times[0,T))}\to 0\quad \text{as}\quad j\to \infty.$
    \item Any limit function $\rho$ inherits $L^\infty$-bounds, compact support, and space-time
    translation estimates in $L^q$ from the scheme. E.g. %
    for $y \in \mathbb R^d$ and $\sigma > 0$,
    \begin{align*}
      \int_0^T \int_\Rd |\rho(t,x + y) -\rho(t,x) |^q dx \, dt
       & \leq C |y|^\alpha, \qquad
      \int_0^T
      \int_\Rd  |\rho(t+\sigma, x) - \rho(t,x) |^q dx \, dt
      \le C
      \sigma^{\beta}.
    \end{align*}
  \end{enumeratealpha}
\end{remark}

Finally we identify the limit points obtained in the previous result for the full range of parameters.

\begin{theorem}\label{thm:conv2}
  Let the assumptions of \Cref{thm:conv1} hold.
  Assume in addition that $\mathcal L^d(\partial\Omega)=0$, where $\mathcal L^d$ denotes $d$-dimensional Lebesgue measure.
  Let $\rho$ be any limit function from \Cref{thm:conv1}. Then $\rho$ is a weak solution of \eqref{eq:pme} in the sense of \Cref{def:weak solution} for
  \[
    \{ s\in[\tfrac12,1) \ \textup{and} \ m>1 \},  \qquad \textup{or} \qquad  \left\{ s\in(0,\tfrac12) \ \textup{and} \ 1<m<m^\ast \coloneqq\frac{2(1-s)}{1-2s} \right\},
  \]
  and in the sense of \Cref{def:weak solution transposed} for  $s\in(0,\frac12)$ and $m\geq m^\ast$.
\end{theorem}

\begin{remark}
  For $s\in(0,\tfrac12)$, 
  $m^\ast>2$ and $m^\ast\to+\infty$ as $s\uparrow\tfrac12$.

  To see how this threshold enters the velocity estimate for $m\geq 2$,
  write $q=p+m-1$. The dissipation estimate
  \eqref{eq:dissipation of Lp} controls a
  discrete $H^{1-s}$ seminorm of $(\bm\Rho)^{q/2}$ provided $p>1$,
  or equivalently $q>m$.
  The velocity estimate requires
  $4(1-s)/q>2(1-2s)$, or equivalently $q<m^\ast$.
  Thus one can choose $m<q<m^\ast$ precisely when $m<m^\ast$.

  For $m\geq m^\ast$, choosing $p=m-1$ gives $q/2=m-1$.
  The same dissipation estimate then yields
  $\rho^{m-1}\in L^2(0,T;H^{1-s}(\R^d))$, which allows us to identify
  the flux by duality without a separate $L^2$ bound on the velocity.
  If, in addition, $\nabla(-\Delta)^{-s}\rho\in L^2(\R^d\times(0,T))^d$,
  then \eqref{eq:transposed flux} gives
  $\bm F=-\rho^{m-1}\nabla(-\Delta)^{-s}\rho$ almost everywhere in
  $\Omega\times(0,T)$.
\end{remark}

The proof of this result is given in \Cref{sec:proof characterisation limit}.

\section{Existence and a priori estimates of the scheme}\label{sec:apriori}

We will make crucial use of the following monotonicity property of the discrete fractional Laplacian follows directly from the formulation \eqref{eq:power discrete Laplacian} and the positivity of the weights in \Cref{lem:estweights}.
\begin{align}\label{eq:monodisfraclap}
  \textup{If $\bm P\in \ell^{\infty}_h(\Z^d)$ is such that $P_{\bm i_0}=\sup_{\bm i\in \Z^d} P_{\bm i}$ for some $\bm i_0\in \Z^d$, then $(-\Delta_h)^{1-s}[\bm P]_{\bm i_0} \geq0$.}
\end{align}
The reverse inequality $(-\Delta_h)^{1-s}[\bm P]_{\bm i_1} \leq0$ holds at minimum points ${\bm i_1}$.

\subsection{Existence and stability of solutions in $\ell^\infty$ and $\ell^1$}

To derive pointwise bounds on solutions $\rho$ of \eqref{eq:pme lifted}, we expand the divergence to see that
\[
  \partial_t \rho
  = -\mob(\rho)\,\nabla \cdot \bm v
  - \mob'(\rho)\,\nabla \rho \cdot \bm v.
\]
Assume \(M(t) := \sup_{x \in \R^d} \rho(x,t) \geq 0\) and the supremum is attained at \(\overline{x}(t) \in \Omega\). %
Then \(M(t)=\rho(\overline{x}(t),t)\) and \(\nabla \rho(\overline{x}(t),t)=0\), so formally  by
the properties of fractional Laplacians and $\mob\geq0$,
\[
  \begin{aligned}
    \frac{d}{dt}M(t)
     & = -\mob(M(t))\,(\nabla \cdot \bm v)(\overline{x}(t),t) = -\mob(M(t))\,(-\Delta)^{1-s}\rho(\overline{x}(t),t)
    \le 0,%
  \end{aligned}
\]
and hence  $M(t)\leq M(0)$. Here we have used compositional properties of the fractional Laplacian and the fact
that it is nonnegative at a global maximum point.

We now derive discrete estimates of this type and use them to proof $\ell^1_h$ and $\ell^\infty_h$ stability results for the scheme.

\begin{lemma}[Stability in $\ell^\infty_{h}$ and $\ell^1_{h}$]
  \label{step:pme discrete sup/inf decay}
  Assume $0\leq\mob \in C([0,\infty))$ is non-decreasing,
  $0\leq{\bm \Rho}^n \in \ell_h^1(\Z^d)$, and $0\leq{\bm \Rho}^{n+1}\in \ell_h^\infty(\Z^d)$ is a solution of \eqref{eq:scheneFull}.
  Then the following statements hold:\smallskip
  \begin{enumerateroman}
    \item\label{it:stab-max} If $P_{\bm i_0}^{n+1}=\sup_{\bm i\in \Z^d} P_{\bm i}^{n+1}$ for some $\bm i_0\in \mathcal I_h$, then
    \begin{align}\label{eq:estimateatmax}
      \Rho_{\bm i_0}^{n+1}\leq \Rho_{\bm i_0}^{n} - \tau \mob(\Rho_{\bm i_0}^{n+1} ) (-\Delta_h)^{1-s} [\bm \Rho^{n+1}]_{\bm i_0}.
    \end{align}
    \item\label{it:stab-min} If $P_{\bm i_0}^{n+1}=\inf_{\bm i\in \Z^d} P_{\bm i}^{n+1}$ for some $\bm i_0\in \mathcal I_h$, then
    \begin{align}\label{eq:estimateatmin}
      \Rho_{\bm i_0}^{n+1}\geq \Rho_{\bm i_0}^{n} - \tau \mob(\Rho_{\bm i_0}^{n+1} ) (-\Delta_h)^{1-s} [\bm \Rho^{n+1}]_{\bm i_0}.
    \end{align}
  \end{enumerateroman}
  In particular, the scheme is stable in $\ell^\infty_{h}$ and $\ell^1_{h}$, that is
  \begin{enumerateroman}[resume]
    \item\label{it:stab-linf}
    $\|\bm \Rho^{n+1}\|_{\ell^\infty_{h}(\mathcal I_h)} \leq \|\bm \Rho^{n}\|_{\ell^\infty_{h}(\mathcal I_h)}$.
    \medskip
    \item\label{it:stab-l1} If also
    $\mob(0)=0$, then
    \(
    \|\bm \Rho^{n+1}\|_{\ell^1_{h}(\mathcal I_h)}\le \|\bm \Rho^{n}\|_{\ell^1_{h}(\mathcal I_h)}.
    \)
  \end{enumerateroman}
\end{lemma}

In the proof we cuicially use both the positivity and compositional properties of positive and negative powers of the discrete fractional Laplacians.

\begin{proof} \ref{it:stab-max}, \ref{it:stab-min}: \ Since $P_{\bm i_0}^{n+1}$ is a max point and $\mob$ is non-decreasing, by \eqref{eq:FluxUW} we have that
  \begin{align*}
    F_{\bm i_0 + \frac 1 2 \bm e_k}^{n+1} & =
    \mob(\Rho_{\bm i_0}^{n+1} ) v_{\bm i_0 + \frac 1 2 \bm e_k}^{n+1}
    + \left[\mob(\Rho_{\bm i_0 + e_k}^{n+1})-\mob(\Rho_{\bm i_0}^{n+1})\right] (v_{\bm i_0 + \frac 1 2 \bm e_k}^{n+1})_- \geq \mob(\Rho_{\bm i_0}^{n+1} ) v_{\bm i_0 + \frac 1 2 \bm e_k}^{n+1}, \\[0.2cm]
    F_{\bm i_0 - \frac 1 2 \bm e_k}^{n+1} & =
    \left[\mob(\Rho_{\bm i_0-e_k}^{n+1} )-\mob(\Rho_{\bm i_0}^{n+1})\right] (v_{\bm i_0 - \frac 1 2 \bm e_k}^{n+1})_+
    + \mob(\Rho_{\bm i_0}^{n+1}) v_{\bm i_0 - \frac 1 2 \bm e_k}^{n+1} \leq \mob(\Rho_{\bm i_0}^{n+1} ) v_{\bm i_0 - \frac 1 2 \bm e_k}^{n+1}.
  \end{align*}
  By the scheme \eqref{eq:scheme}, \eqref{eq:pme xi}, and $(-\Delta_{h})(-\Delta_{h})^{-s} = (-\Delta_{h})^{1-s}$, we then find that
  \begin{align*}
    \Rho_{\bm i_0}^{n+1}
     & = \Rho_{\bm i_0}^{n} - \tau\frac{1}{h} \sum_{k=1}^d\left(F_{\bm i_0 + \frac 1 2 \bm e_k}^{n+1}-{F_{\bm i_0 - \frac 1 2 \bm e_k}^{n+1}}\right) %
    \leq \Rho_{\bm i_0}^{n} - \tau \mob(\Rho_{\bm i_0}^{n+1} ) \frac{1}{h}\sum_{k=1}^d\left(v_{\bm i_0 + \frac 1 2 \bm e_k}^{n+1}-{v_{\bm i_0 - \frac 1 2 \bm e_k}^{n+1}}\right)
    \\
     &
    =\Rho_{\bm i_0}^{n} - \tau \mob(\Rho_{\bm i_0}^{n+1} ) (-\Delta_h)[{\bm \xi^{n+1}}]_{\bm i_0}
    =  \Rho_{\bm i_0}^{n} - \tau \mob(\Rho_{\bm i_0}^{n+1} ) (-\Delta_h)^{1-s} [\bm \Rho^{n+1}]_{\bm i_0}.
  \end{align*}
  The proof of \ref{it:stab-max} is complete and the proof of \ref{it:stab-min} is similar.\smallskip

  \noindent\ref{it:stab-linf} Assume $\sup_{\bm i\in \Z^d} \Rho_{\bm i}^{n+1} >0$. Then since $\Rho^{n+1}_{\bm i} = 0$ for all $\bm i \in \mathbb{Z}^d \setminus \mathcal I_h$, there is $\bm i_0 \in \mathcal I_h$ such that
  \(
  \Rho^{n+1}_{\bm i_0} = \sup_{\bm i\in \Z^d} \Rho_{\bm i}^{n+1}.%
  \)
  Then by \eqref{eq:monodisfraclap}, $(-\Delta_{h})^{1-s} [\bm \Rho^{n+1}]_{\bm i_0} \geq 0$ , and by \ref{it:stab-max} we conclude that $\Rho_{\bm i_0}^{n+1}\leq \sup_{\bm i\in \Z^d}\Rho_{\bm i}^{n}.$ %
  We conclude that \ref{it:stab-linf} holds since $\bm P^{n+1}\geq0$ by assumption.\smallskip

  \noindent\ref{it:stab-l1} Since $\bm \Rho^{n+1}$ is nonnegative by \ref{it:stab-max}, we have
  \begin{align}\label{eq:l1estimate}
    \|\bm \Rho^{n+1}\|_{\ell^1_{h}(\mathcal I_h)} = h^d\sum_{\bm i \in \mathcal I_h} \Rho_{\bm i}^{n+1} & = h^d\sum_{\bm i \in \mathcal I_h} \Rho_{\bm i}^{n} - \tau h^d\sum_{k=1}^d \sum_{\bm i \in \mathcal I_h} \frac{F_{\bm i + \frac 1 2 \bm e_k}^{n+1}-F_{\bm i - \frac 1 2 \bm e_k}^{n+1}}{h}.
  \end{align}
  For $k$ fixed we have cancellations except at the ``boundary points'', i.e.
  \begin{align*}
    \sum_{\bm i \in  \mathcal I_h } \frac{F_{\bm i + \frac 1 2 \bm e_k}^{n+1}-F_{\bm i - \frac 1 2 \bm e_k}^{n+1}}{h} & = \frac{1}{h}\bigg(\sum_{\substack{\bm i \in \mathcal I_h \\ \bm i + \bm e_k \notin \mathcal I_h}} F_{\bm i + \frac 1 2 \bm e_k}^{n+1} - \sum_{\substack{\bm i \in \mathcal I_h \\ \bm i - \bm e_k \notin \mathcal I_h}} F_{\bm i - \frac 1 2 \bm e_k}^{n+1}\bigg).
  \end{align*}
  If $\bm i + \bm e_k \notin \mathcal I_h$ then $\Rho_{\bm i + \bm e_k} = 0$, and by upwinding \eqref{eq:FluxUW} and $\mob(0) = 0$,
  \begin{equation*}
    F_{\bm i + \frac 1 2 \bm e_k}^{n+1} = \mob(\Rho_{\bm i}^{n+1}) (v_{\bm i + \frac 1 2 \bm e_k})_+ \ge 0\qquad\text{and}\qquad
    F_{\bm i - \frac 1 2 \bm e_k}^{n+1} = \mob(\Rho_{\bm i}^{n+1}) (v_{\bm i - \frac 1 2 \bm e_k})_- \le 0.
  \end{equation*}
  The results then follows  from \eqref{eq:l1estimate}
  since $\bm \Rho^n$ is nonnegative.
\end{proof}

\begin{proposition}[Existence]
  \label{lem:existence}
  Assume $0\leq \mob \in C([0,\infty))$ is non-decreasing and $0\le{\bm \Rho}^n \in \ell_h^\infty(\Z^d)$ with support in $\mathcal I_h$. Then there exists a solution $0\leq {\bm \Rho}^{n+1}\in \ell_h^\infty(\Z^d)$ of \eqref{eq:scheneFull}  satisfying
  $$\|{\Rho}^{n+1}\|_{\ell^\infty(\mathcal I_h)}\leq \|{\Rho}^{n}\|_{\ell^\infty(\mathcal I_h)}.$$
\end{proposition}
\begin{remark}
  We do not know how to prove uniqueness of the scheme. This is a difficult problem also for the PDE where uniqueness is not known.
\end{remark}
We will use the a fixed-point argument to prove existence.
\begin{theorem}[Schauder-Schaefer's fixed point theorem]
  Let $\T$ be a continuous and compact mapping of a Banach space $X$ into itself, such that
  \begin{align}\label{S}
    \SSS:=\{f\in X\, : \, f=\lambda \T[f] \quad \textup{for some} \quad \lambda\in[0,1] \}
  \end{align}
  is bounded. Then $\T$ has a fixed point in $X$.
\end{theorem}

Take  $X=\ell^\infty_h(\mathcal I_h)$ and define for every ${\bm Q}\in X$ a map $\T_{\bm Q}:X \to X$ %
for $\bm i \in  \mathcal I_h$ as
\begin{align*}
   & \T_{\bm Q}[{\bm R}]_{\bm i}   =
  Q_{\bm i} - \tau\sum_{k=1}^d \frac{F_{\bm i + \frac 1 2 \bm e_k}  - F_{\bm i - \frac 1 2 \bm e_k}}{h},%
\end{align*}
where we redefine the numerical fluxes to be defined also for functions with negative values,
\begin{align}
  \begin{cases}
     & F_{\bm i + \frac 1 2 \bm e_k}
    =
    \mob((R_{\bm i}  )_{+}) (v_{\bm i + \frac 1 2 \bm e_k})_+ + \mob((R_{\bm i + e_k})_+) (v_{\bm i + \frac 1 2 \bm e_k})_- ,
    \\[0.3cm]
     & \qquad v_{\bm i + \frac 1 2 \bm e_k}
    =
    -\dfrac{\xi_{\bm i + \bm e_k}-\xi_{\bm i}}{h} ,\qquad\text{and}\qquad
    \bm \xi_{\bm i}
    = (-\Delta_h)^{-s} [\widetilde{\bm R} ]_{\bm i},
  \end{cases}\label{Fvxi}
\end{align}
and $\widetilde {\bm R}$ is the extension of ${\bm R}$ by $0$ outside $\mathcal I_h$.
The map is well-defined, and nonnegative fixed points of $\T_{\bf Q}$ are solutions of \eqref{eq:scheneFull} (including boundary conditions) when ${\bm Q}={\bm P}^n$.

To bound the set $\mathcal S$, we show that $\lambda$-fixed points of $\T_{\bf Q}$ satisfy the  discrete maximum principle:

\begin{lemma}\label{lem:fpmap} Assume $0\leq\mob \in C([0,\infty))$ is non-decreasing,
  ${\bm Q} \in X$, $\lambda\in[0,1]$, and ${\bm f}\in X$ solves
  \begin{align}\label{f-lambda}
    \bm f=\lambda \T_{\bf Q}[\bm f].
  \end{align}
  Then
  for all $\bm k\in \mathcal I_h$, \
  $\lambda\,(\min_{\bm i \in \mathcal I_h} Q_{\bm i})_-\ \leq \ f_{\bm k} \ \leq \ \lambda\,(\max_{\bm i \in \mathcal I_h} Q_{\bm i})_+.$

\end{lemma}
\begin{proof}
  Assume $\min_{\bm i\in \mathcal I_h} f_{\bm i} =f_{\bm i_1}<0$. Then $\bm i_1$ is a global minimum point also for $\widetilde {\bm f}$, the extension of $\bm f$ by $0$ outside $\mathcal I_h$. As in the proof of \Cref{step:pme discrete sup/inf decay}\ref{it:stab-max}, using that $\mob$ is non-decreasing and $(-\Delta_{h})(-\Delta_{h})^{-s} = (-\Delta_{h})^{1-s}$,
  we have $F_{\bm i_1 + \frac 1 2 \bm e_k}
    \leq \mob((f_{\bm i_1})_+) v_{\bm i_1 + \frac 1 2 \bm e_k}$, $F_{\bm i_1 - \frac 1 2 \bm e_1}
    \geq \mob((f_{\bm i_1})_+) v_{\bm i_1 - \frac 1 2 \bm e_k}$, and then
  $$f_{\bm i_1}\geq \lambda Q_{\bm i_1} - \lambda\tau \mob((\widetilde f_{\bm i_1})_{+} ) (-\Delta_h)^{1-s} [\widetilde {\bm f}]_{\bm i_1}.$$
  Since $(-\Delta_{h})^{1-s} [\bm f]_{\bm i_1} \leq 0$ at a minimum point, we conclude that
  \begin{equation*}
    \min_{\bm i\in \mathcal I_h}f_{\bm i}=f_{\bm i_1} \geq \lambda Q_{\bm i_1}\geq \lambda \min_{\bm i\in \mathcal I_h}Q_{\bm i}.
  \end{equation*}
  The upper bound is similar.
\end{proof}
\begin{proof}[Proof of \Cref{lem:existence}]
  Let $X$ and $\T_{\bm Q}$ be as defined above. Then $\T_{\bm Q}$ maps $X$ into itself trivially by definition, it is continuous by
  pointwise convergence in the terms $\bm F $, $\bm v$ and $\bm \xi$, and it is compact since $\T_{\bm Q}$ is a bounded operator on $X$, which is finite-dimensional. Moreover, the set $\SSS$ defined in \eqref{S} is bounded by Lemma \ref{lem:fpmap}:  For any $\bm f\in \SSS$,
  \[
    \|\bm f\|_{\ell^\infty_h(\mathcal I_h)}\leq \lambda  \|\bm Q\|_{\ell^\infty_h(\mathcal I_h)} \leq\|\bm Q\|_{\ell^\infty_h(\mathcal I_h)}. %
  \]
  Therefore, by the Schauder–Schaefer theorem, $\T_{\bm Q}$ has a fixed point  in $X$ for very $\bm Q \in X$. Taking $\bm Q = \bm \Rho^n$,
  we get existence of a fixed point $\bm P^{n+1}=\T_{\bm P^n}[\bm P^{n+1}]$. Finally, since $0\le{\bm \Rho}^n \in \ell_h^\infty(\Z^d)$, another application of Lemma \ref{lem:fpmap} (with $\lambda=1$) shows that $0\leq{\Rho}^{n+1}_{\bm k}\leq \sup_{\bm i \in \Z^d}{\Rho}^n_{\bm i}.$ We conclude that the fixed point $\bm P^{n+1}$ is nonnegative and thus it is a solution to   \eqref{eq:scheneFull}.
\end{proof}

\subsection{Dissipation of the free energy}\label{sec:disfreener}
We can formulate problems \eqref{eq:pme} and \eqref{eq:pme lifted} as Aggregation-Diffusion type of equations by writing
\begin{equation*}
  \mathcal \xi(x) = (-\Delta)^{-s} \rho(x)=\int_\Omega K(x,y) \rho(y) dy  \qquad \text{for}\qquad K(x,y) = c_{d,-s} |x-y|^{-d+2s}.
\end{equation*}
Formally they are then generalized %
Wasserstein gradient flows of the %
free energy functional
\begin{equation*}
  \mathcal E(\phi) = \frac 1 2 \int_\Omega \int_\Omega K(x,y) \phi(x) \phi(y) dx dy,
\end{equation*}
and a formal %
computation from \eqref{eq:pme lifted} gives the following free energy dissipation,
\begin{equation}\label{eq:freenergycont}
  \frac{d}{dt} \mathcal E (\rho(\cdot,t)) = - \int_\Omega \mob(\rho(x,t)) |\bm v(x,t)|^2 dx\qquad \text{where}\qquad \bm v=-\nabla \xi.
\end{equation}

We now prove analogous estimates for the scheme \eqref{eq:scheneFull} and
the discrete free energy functional \eqref{E1}.
We point out that the energy \eqref{E1} admits the equivalent representations
\[
  \E_h[\bm \Rho] = \frac{h^{d}}{2}\sum_{\bm i, \bm j\in \Z^d} \omega_{\bm i-\bm j}^{(-s,h)} \Rho_{\bm i} \Rho_{\bm j} = \frac{1}{2}\|(-\Delta_h)^{-\frac{s}{2}}[\bm \Rho]\|_{\ell^2_h(\Z^d)}^2.
\]

\begin{proposition}\label{lem:scheme free-energy dissipation2}
  Assume $0\leq\mob \in C([0,\infty))$ is non-decreasing with $\mob(0)=0$.
  If $0\leq \Rho^0 \in \ell^\infty_h(\Z^d)$  has  support in $\mathcal I_h$  and  $0\leq\bm P^k\in \ell^\infty_h(\Z^d)$ is a %
  solution of \eqref{eq:scheneFull} for $k=0,1,2,\dots,n$, then
  \begin{align*}%
    \E_{h}[\bm \Rho^{n}]+ \tau h^d\sum_{l=1}^n\sum_{\bm i\in \Z^d} \sum_{k=1}^d \theta_{\bm i + \frac 1 2 \bm e_k}^{l} |v_{\bm i + \frac 1 2 \bm e_k}^{l}|^2 \le \E_{h}[\bm \Rho^{0}].
  \end{align*}
\end{proposition}

\begin{remark}\label{rem:fluxcontrol}
  These estimates give uniform in $h$ and $\tau$ bounds for the flux  $\bm F$ in $\ell^2_h(\Z^d)$ for solutions satisfying
  $\displaystyle\max_{k=1,\dots,n}\|\bm P^{k}\|_{\ell^\infty_{h}(\Z^d)}\leq\|\bm P^{0}\|_{\ell^\infty_{h}(\Z^d)}$. Indeed,
  \[
    |F^{l}_{\bm i + \frac 1 2 \bm e_k}|^2=(\theta^{l}_{\bm i + \frac 1 2 \bm e_k})^2 |v^{l}_{\bm i + \frac 1 2 \bm e_k}|^2\leq \mob(\|\bm P^{0}\|_{\ell^\infty_{h}%
    })\,\theta_{\bm i + \frac 1 2 \bm e_k}^l |v^{l}_{\bm i + \frac 1 2 \bm e_k}|^2,\]
  and by Proposition \ref{lem:scheme free-energy dissipation2} and the definition of $\mathcal E_h$, for $n\geq 1$ we have
  \begin{align*}
    \tau h^d\sum_{l=1}^n\sum_{\bm i\in \Z^d} \sum_{k=1}^d |F^{l}_{\bm i + \frac 1 2 \bm e_k}|^2
    \leq \mob(\|\bm P^{0}\|_{\ell^\infty_{h}
                           }) \,\E_{h}[\bm \Rho^{0}].
  \end{align*}
  Since $\bm \Rho$ is uniformly bounded with compact support, we get the uniform for $\bm F$.
\end{remark}

\begin{proof}[Proof of \Cref{lem:scheme free-energy dissipation2}]
  A similar result was proven in \cite{BailoCarrilloHu2020} for linear mobility, and this proof also work in our setting.
  We reproduce it %
  here for completeness.\smallskip

  Multiplying the scheme \eqref{eq:scheme} by $\xi_{\bm i}^{n+1}$ and summing over $\bm i\in \mathcal I_h$ we get
  \[
    \sum_{\bm i \in \Z^d} \frac{\Rho_{\bm i}^{n+1} - \Rho_{\bm i}^{n}}{\tau} \xi_{\bm i}^{n+1} =\sum_{\bm i \in \mathcal I_h} \frac{\Rho_{\bm i}^{n+1} - \Rho_{\bm i}^{n}}{\tau} \xi_{\bm i}^{n+1}  = -\sum_{\bm i\in \mathcal I_h}\sum_{k=1}^d\frac{F^{n+1}_{\bm i + \frac 1 2 \bm e_k} - F_{\bm i -\frac 1 2 \bm e_k}^{n+1}}{h}  \xi_{\bm i}^{n+1},
  \]
  where we have used that $\bm \Rho^{n+1}$ and $\bm \Rho^n$ are supported in $\mathcal I_h$.
  Note that $\bm \xi^{n+1}\geq0$ by \eqref{eq:pme xi}, \eqref{eq:power discrete Laplacian}, and Lemma \ref{lem:estweights} since $\bm P^{n+1}\geq0$.
  If $ \bm i \notin \mathcal I_h$, it is straightforward to check from the definition of $\bm F^{n+1}$ in \eqref{eq:FluxUW} and $\mob(0)=0$ that $F_{\bm i + \frac 1 2 \bm e_k} \le 0 \le F_{\bm i - \frac 1 2 \bm e_k}$ for $k=1,\ldots,d$, and then
  \[
    -\sum_{\bm i\in \Z^d\setminus \mathcal I_h}\sum_{k=1}^d\frac{F^{n+1}_{\bm i + \frac 1 2 \bm e_k} - F_{\bm i -\frac 1 2 \bm e_k}^{n+1}}{h}  \xi_{\bm i}^{ n+1} \geq 0.
  \]
  From this inequality, summation by parts, and the definition of $\bm{F}^{n+1}$ in \eqref{eq:FluxUW} (cf.~\eqref{theta}), we get
  \begin{align*}
    \sum_{\bm i \in \Z^d} \frac{\Rho_{\bm i}^{n+1} - \Rho_{\bm i}^{n}}{\tau} \xi_{\bm i}^{n+1} & \leq  -\sum_{\bm i\in \Z^d}\sum_{k=1}^d\frac{F^{n+1}_{\bm i + \frac 1 2 \bm e_k} - F_{\bm i -\frac 1 2 \bm e_k}^{n+1}}{h}  \xi_{\bm i}^{ n+1}
    = \sum_{\bm i\in \Z^d}\sum_{k=1}^d F_{\bm i + \frac 1 2 \bm e_k}^{n+1} \frac{ \xi_{\bm i + \bm e_k}^{n+1} -  \xi_{\bm i}^{n+1}}{h}                                                                                                         \\
                                                                                               & = - \sum_{\bm i\in \Z^d}\sum_{k=1}^d \theta_{\bm i + \frac 1 2 \bm e_k}^{n+1} |v_{\bm i + \frac 1 2 \bm e_k}^{n+1}|^2 .
  \end{align*}
  We note that summation by part is fully justified here since all sums are finite because $\bm{\Rho}^{n}$, $\bm{\Rho}^{n+1}$, and hence also $\bm{F}^{n+1}$ ($\mob(0)=0$) has compact support.
  Symmetry of the weights and positivity of the quadratic form give
  \begin{align*}
    h^d\sum_{\bm i\in\Z^d}(\Rho_{\bm i}^{n+1}-\Rho_{\bm i}^n)\xi_{\bm i}^{n+1}
     & =\E_h[\bm\Rho^{n+1}]-\E_h[\bm\Rho^n]
    +\E_h[\bm\Rho^{n+1}-\bm\Rho^n]              \\
     & \geq\E_h[\bm\Rho^{n+1}]-\E_h[\bm\Rho^n].
  \end{align*}
  Combining the above estimates we get
  \begin{equation*}
    \label{eq:decay of free energy2}
    \E_{h}[\bm \Rho^{n+1}]+ \tau h^d\sum_{\bm i\in \Z^d} \sum_{k=1}^d \theta_{\bm i + \frac 1 2 \bm e_k}^{n+1} |v_{\bm i + \frac 1 2 \bm e_k}^{n+1}|^2 \le \E_{h}[\bm \Rho^{n}].
  \end{equation*}
  The proposition then follows by iteration.
\end{proof}

\subsection{Dissipation of $L^p$-energies }\label{sec:otherene}
Consider the PDE \eqref{eq:pme lifted} and functions $J$ and $\Lambda$ such that
$J'=\mob \Lambda''$ (precise assumptions below). %
After two integrations by parts, and the identity
$\nabla\cdot\bm v=-\Delta(-\Delta)^{-s}\rho=(-\Delta)^{1-s}\rho$, we obtain
\begin{equation*}
  \frac{d}{dt} \int_\Omega \Lambda(\rho) = - \int_\Omega  \Lambda'(\rho) \nabla \cdot(\mob(\rho) \bm v) =  \int_\Omega \nabla J(\rho)\cdot \bm v= -\mathcal{A}_{1-s}(J(\rho), \rho),
\end{equation*}
where $\mathcal{A}_{1-s}$ is the bilinear form of $(-\Delta)^{1-s}$ defined  by $\mathcal{A}_{1-s}(\rho_1, \rho_2)=\int_{\R^d}\rho_1(-\Delta)^{1-s}\rho_2$.

We introduce the following discrete bilinear form to obtain similar energy dissipation results  for the scheme \eqref{eq:pme lifted}, where we point out that
\[
  \mathcal{A}_{1-s}^{(h)}(\bm P, \bm Q) = \frac{h^d}{2} \sum_{\bm i\in \Z^d} {\sum_{\bm j\in \Z^d\setminus \{\bm i\}}} (P_{\bm i}-P_{\bm j})(Q_{\bm i}-Q_{\bm j}) \omega_{\bm i- \bm j}^{(1-s,h)}.
\]
\begin{lemma}
  \label{prop:Sobolev-type estimate2}
  Assume  $0\leq\mob \in C([0,\infty))$ is %
  non-decreasing with $\mob(0)=0$, %
  $\Lambda \in W^{2,1}_{\textup{loc}}([0,\infty))$ is strictly convex, $\Lambda(0)=\Lambda'(0) = 0$, and $J\in W^{1,1}_{\textup{loc}}([0,\infty))$ is such that $J'=\mob \Lambda''$ and $J(0)=0$.

  If $0\leq \Rho^0 \in \ell^\infty_h(\Z^d)$  has  support in $\mathcal I_h$  and  $0\leq\bm P^k\in \ell^\infty_h(\Z^d)$ is a %
  solution of \eqref{eq:scheneFull} for $k=0,1,2,\dots,n$, then
  \begin{equation}
    \label{eq:22}
    h^d \sum_{\bm i\in \Z^d} \Lambda(\Rho_{\bm i}^{n})
    + \tau \sum_{l=1}^n
    \mathcal{A}^{(h)}_{1-s}(J(\bm P^l), \bm P^l)
    \le
    h^d \sum_{\bm i\in \Z^d} \Lambda(\Rho_{\bm i}^{0}).
  \end{equation}
\end{lemma}
\begin{proof}
  \  First we define the generalized entropic average
  \begin{equation*}
    \mu(x,y) =
    \begin{dcases}
      \frac{J(x) - J(y)}{\Lambda'(x) - \Lambda'(y)}, & x \ne y , \\
      {\mob(x)},                                     & x = y.
    \end{dcases}
  \end{equation*}
  This function is continuous $x\not=y$ since $J$ and $\Lambda'$ are continuous and $\Lambda'$ is  strictly increasing.
  Continuity at $x=y$ follows from the bounds in \eqref{eq:generalised entropy is between max and min} and the continuity of $\mob$. Note that it is symmetric, i.e., $\mu(x,y) = \mu(y,x)$.
  Since $\mob$ is non-decreasing, when $x \le y$ we have that
  \begin{align*}
    \mob(x)(\Lambda'(y) - \Lambda'(x)) & = \mob(x)\int_x^y \Lambda''(s)d s \leq \int_x^y \mob(s)\Lambda''(s)d s  = \int_x^y  J'(s) ds = J(y)-J(x).
  \end{align*}
  Similarly, $\mob(x)(\Lambda'(y) - \Lambda'(x))\geq  J(y)-J(x)$ when $x\geq y$, and hence we conclude that %
  \begin{equation}
    \label{eq:generalised entropy is between max and min}
    \mob\Big(\min\{x,y\} \Big) \le \mu(x,y) \le \mob\Big( \max\{x,y\} \Big).
  \end{equation}
  By convexity of $\Lambda$  followed
  by \eqref{eq:scheme} and summation by parts (the exterior terms vanish since $\Lambda'(0)=0$),
  \begin{align*}
    \frac{1}{\tau} \Bigg( h^d \sum_{\bm i \in \Z^d} \Lambda(\Rho_{\bm i}^{n+1})
    -  h^d \sum_{\bm i\in \Z^d} \Lambda(\Rho_{\bm i}^{n})  \Bigg)
     & \le  h^d \sum_{\bm i\in \Z^d} \Lambda'(\Rho_{\bm i}^{n+1}) \frac{\Rho^{n+1}_{\bm i} - \Rho^{n}_{\bm i}}{\tau}
    \\
     & = -  h^d \sum_{\bm i\in \Z^d} \sum_{k=1}^d \Lambda'(\Rho_{\bm i}^{n+1}) \frac {F^{n+1}_{\bm i + \frac 1 2 \bm e_{k}} - F^{n+1}_{\bm i - \frac 1 2 \bm e_k}}{h}
    \\
     & = h^d \sum_{\bm i\in \Z^d} \sum_{k=1}^d \frac{\Lambda'(\Rho_{\bm i + \bm e_k}^{n+1}) - \Lambda'(\Rho_{\bm i }^{n+1})}{h}
    F^{n+1}_{\bm i + \frac 1 2 \bm e_{k}}.
  \end{align*}
  From the definition of $F$ in \eqref{eq:FluxUW}, by adding and subtacting terms we find that
  \begin{align*}%
    F^{n+1}_{\bm i + \frac 1 2 \bm e_{k}}
    = & \
    \mu\left(\Rho_{\bm i + \bm e_k}^{n+1},\Rho_{\bm i}^{n+1}\right) v^{n+1}_{\bm i + \frac 1 2 \bm e_{k}}                                                                     \\
      & +  \left( \mob(\Rho_{\bm i}^{n+1}) - \mu\left(\Rho_{\bm i + \bm e_k}^{n+1},\Rho_{\bm i}^{n+1}\right) \right) (v^{n+1}_{\bm i + \frac 1 2 \bm e_{k}})_+ \nonumber      \\
      & + \left(\mob(\Rho_{\bm i+\bm e_k}^{n+1})-\mu\left(\Rho_{\bm i + \bm e_k}^{n+1},\Rho_{\bm i}^{n+1}\right)\right)  (v^{n+1}_{\bm i + \frac 1 2 \bm e_{k}})_- .\nonumber
  \end{align*}
  If  $\Rho_{\bm i}^{n+1} \le \Rho_{\bm i + \bm e_k}^{n+1}$, then by convexity of $\Lambda$ and \eqref{eq:generalised entropy is between max and min},
  \begin{align*}
    \Lambda'(\Rho_{\bm i + \bm e_k}^{n+1}) - \Lambda'(\Rho_{\bm i}^{n+1}) \ge 0, \qquad%
    \mob(\Rho_{\bm i}^{n+1}) \leq \mu\Big(\Rho_{\bm i + \bm e_k}^{n+1},\Rho_{\bm i}^{n+1}\Big) \leq \mob(\Rho_{\bm i+\bm e_k}^{n+1}) ,
  \end{align*}
  and since  $a_- \le 0 \le a_+$, we  then  have that
  \begin{align}
    \left(\Lambda'(\Rho_{\bm i + \bm e_k}^{n+1}) - \Lambda'(\Rho_{\bm i}^{n+1})\right) F^{n+1}_{\bm i + \frac 1 2 \bm e_{k}}
     & \le
    \left(\Lambda'(\Rho_{\bm i + \bm e_k}^{n+1}) - \Lambda'(\Rho_{\bm i}^{n+1})\right) \mu\Big(\Rho_{\bm i + \bm e_k}^{n+1},{\Rho_{\bm i}^{n+1}}\Big) v^{n+1}_{\bm i + \frac 1 2 \bm e_{k}} +0+0 \nonumber \\
     & =
    \left(J(\Rho_{\bm i + \bm e_k}^{n+1}) - J(\Rho_{\bm i}^{n+1})\right) v^{n+1}_{\bm i + \frac 1 2 \bm e_{k}}.\label{ineq2}
  \end{align}
  If  $\Rho_{\bm i + \bm e_k}^{n+1} \le \Rho_{\bm i}^{n+1}$, then
  $\Lambda'(\Rho_{\bm i + \bm e_k}^{n+1}) - \Lambda'(\Rho_{\bm i}^{n+1}) \le 0$, %
  $\mob(\Rho_{\bm i+\bm e_k}^{n+1}) \leq  \mu\Big(\Rho_{\bm i + \bm e_k}^{n+1},\Rho_{\bm i}^{n+1}\Big) \leq  \mob(\Rho_{\bm i}^{n+1})$,
  and again inequality \eqref{ineq2} follows.
  Combining the estimates above, we conclude that
  \begin{align*}
    \frac{1}{\tau} \bigg(h^d \sum_{\bm i\in \Z^d} \Lambda(\Rho_{\bm i}^{n+1})
    -  h^d \sum_{\bm i\in \Z^d} \Lambda(\Rho_{\bm i}^{n}) \bigg)
    \le h^d \sum_{\bm i\in \Z^d} \sum_{k=1}^d\frac{J(\Rho_{\bm i + \bm e_k}^{n+1}) - J(\Rho_{\bm i}^{n+1})}{h}v^{n+1}_{\bm i + \frac 1 2 \bm e_{k}}.%
  \end{align*}

  The result now follows by an iteration in $n$, the following computation using  \eqref{eq:pme xi} and summation by parts (the exterior terms vanish since $J(0)=0$),
  \begin{align*}
    \sum_{\bm i\in \Z^d}
    \sum_{k=1}^d \frac{ J(\Rho_{\bm i + \bm e_k}^{l}) - J(\Rho_{\bm i}^{l})}{h}v^{l}_{\bm i + \frac 1 2 \bm e_{k}} & = -\sum_{\bm i\in \Z^d}
    J(\Rho_{\bm i}^{l}) \sum_{k=1}^d  \frac{v^{l}_{\bm i + \frac 1 2 \bm e_{k}}-v^{l}_{\bm i - \frac 1 2 \bm e_{k}}}{h}                      \\
                                                                                                                   & =
    -   \sum_{\bm i\in \Z^d}    J(\Rho_{\bm i}^{l}) (-\Delta_h) (-\Delta_h)^{-s}[P]_{\bm i},
  \end{align*}
  the semigroup property $(-\Delta_h) (-\Delta_h)^{-s}=(-\Delta_h)^{1-s}$, and the definition of $\mathcal{A}^{(h)}_{1-s}$.
\end{proof}

For mobilities that are powers, we obtain estimates of Stroock--Varopoulos type from the convex entropies.

\begin{proposition}\label{coro:Sobolev-type estimate2}
  Assume $\mob(t)=t^{m-1}$ for $m>1$, $0\leq\Rho^0\in\ell_h^\infty(\Z^d)$ has support in $\mathcal I_h$, and $0\leq\bm P^k\in\ell_h^\infty(\Z^d)$ solves \eqref{eq:scheneFull} for $k=0,1,\dots,n$.
  \begin{enumeratealpha}
    \item\label{it:sob-Lp} If $p>1$, then
    \[
      h^d\sum_{\bm i\in\Z^d}(\Rho_{\bm i}^n)^p
      +\frac{4p(p-1)}{(p+m-1)^2}\tau\sum_{l=1}^n
      \mathcal A_{1-s}^{(h)}\big((\bm\Rho^l)^{\frac{p+m-1}{2}},(\bm\Rho^l)^{\frac{p+m-1}{2}}\big)
      \leq h^d\sum_{\bm i\in\Z^d}(\Rho_{\bm i}^0)^p.
    \]
    \item\label{it:sob-A} If $1<m<2$, then
    \begin{equation}\label{eq:dacayother1}
      (3-m)(2-m)\tau\sum_{l=1}^n\mathcal A_{1-s}^{(h)}(\bm\Rho^l,\bm\Rho^l)
      \leq h^d\sum_{\bm i\in\Z^d}(\Rho_{\bm i}^0)^{3-m}.
    \end{equation}
  \end{enumeratealpha}
\end{proposition}
\begin{proof}
  \ref{it:sob-Lp} Take $\Lambda(t)=t^p$ and $J(t)=\frac{p(p-1)}{m+p-2}t^{m+p-2}$ in \Cref{prop:Sobolev-type estimate2}. For $b\geq a\geq0$ and $r=m+p-1>1$, the Cauchy--Schwarz inequality gives
  \[
    (b^{\frac r 2}-a^{\frac r 2})^2
    =\left(\frac r2\int_a^b t^{\frac{r-2}{2}}\,dt\right)^2
    \leq\frac{r^2}{4(r-1)}(b-a)(b^{r-1}-a^{r-1}).
  \]
  The case $a\geq b$ follows by symmetry. Summing against the nonnegative weights of $\mathcal A_{1-s}^{(h)}$ proves the estimate.
  Part \ref{it:sob-A} follows by taking $p=3-m>1$ in \ref{it:sob-Lp}.
\end{proof}
\begin{remark}\label{rem:ControlsofAP}
  By \eqref{eq:dacayother1}, the bounded support of the initial data and the maximum bound, we have
  \[
    \tau\sum_{l=1}^n\mathcal A_{1-s}^{(h)}(\bm\Rho^l,\bm\Rho^l)\leq C
    \qquad\text{for }1<m<2,
  \]
  where $C$ is independent of $h,\tau$. We use this estimate only in this range. In the proof of \Cref{thm:conv2}, the velocity estimate for $s<\frac12$ and $2\leq m<\frac{2(1-s)}{1-2s}$ uses convex powers with $p=q-m+1>1$ and $m<q<\frac{2(1-s)}{1-2s}$. The duality argument uses $p=m-1$.
\end{remark}

\section{Compactness results}\label{sec:compactness}

\subsection{Space equi-continuity in \texorpdfstring{$\ell^p(\Z^d)$}{lp(Zd)} from discrete Sobolev estimates.}

The classical Sobolev--Slobodeckii semi-norms are defined for $q\ge 1$ and $r\in(0,1)$ by
\begin{equation*}
  [u]_{W^{r,q}(\R^d)}^q
  :=
  C_{r,q,d}
  \int_{\R^d}\int_{\R^d}
  \frac{|u(x)-u(y)|^q}{|x-y|^{d+rq}}
  \,dx\,dy.
\end{equation*}
These semi-norms control translations in $L^q(\R^d)$ (see, e.g., \cite{TesoGomezCastroVazquez2020}) through the estimate
\[
  \|u(\cdot+y)-u\|_{L^q(\R^d)}
  \le
  C |y|^r [u]_{W^{r,q}(\R^d)}.
\]

We will now derive a %
translation estimate in terms of a discrete version of the semi-norm
\(
[u]_{W^{\frac{2s}{q},q}%
}^q=C_{\frac{2s}{q},q,d}\int_{\R^d}\int_{\R^d}
\frac{|u(x)-u(y)|^q}{|x-y|^{d+2s}}
\,dx\,dy
\)
defined for $q\geq 1$ and $\tfrac{2s}{q}\in(0,1)$ by
\begin{align}\label{def:S}
  (\mathcal{S}^{(h)}_{s,q}[\bm \Rho])^{ q}\coloneq h^d \sum_{\bm i\in \Z^d} \sum_{\bm j\in \Z^d\setminus \{\bm i\}} |P_{\bm i}-P_{\bm j}|^q\omega_{\bm i- \bm j}^{(s,h)}.
\end{align}

\begin{remark}\label{S-rem}
  \begin{enumeratealpha}
    \item\label{it:S-consistent}
    Consistent: \ $\mathcal{S}^{(h)}_{s,q}[\bm \Phi] \to [\phi]_{W^{\frac{2s}{q},q}}$ as $h\to0$ for $\phi\in C^1_c(\R^d)$ where
    $\bm \Phi:\mathcal \Z^d\to \R$ is defined by
    $\bm\Phi_{\bm i}=\phi(x_{\bm i})$. %
    Due to the singularity,
    $\mathcal{S}^{(h)}_{s,q}[\bm \Phi] \to \infty$ as $h\to0$ if $2s/q\geq1$ and %
    $\phi\neq$ constant.\smallskip
    \item\label{it:S-bound} Bound for $q\geq2$: \ By subadditivity
    $|\Rho_{\bm i}^{l} - \Rho_{\bm j}^{l}|^{q}  = |(\Rho_{\bm i}^{l})^{\frac{q}{2}\frac{2}{q}} - (\Rho_{\bm j}^{l})^{\frac{q}{2}\frac{2}{q}}|^{q}\leq |(\Rho_{\bm i}^{l})^{\frac{q}{2}} - (\Rho_{\bm j}^{l})^{\frac{q}{2}}|^2$, so
    $$(\mathcal{S}^{(h)}_{1-s,q}[\bm \Rho^l])^q \leq 2\mathcal{A}_{1-s}^{(h)}((\bm \Rho^{l})^\frac{q}{2},(\bm \Rho^{l})^\frac{q}{2}).$$
    This can be bounded by \Cref{coro:Sobolev-type estimate2}.
  \end{enumeratealpha}
\end{remark}

\begin{lemma}\label{lem:equicontolSob}
  Let $\bm \Rho \in \ell^\infty(\Z^d)$ with support in $\mathcal I_h$. If
  \(
  \mathcal{S}^{(h)}_{s,q}[\bm \Rho] <+\infty
  \)
  for $q\geq 1$ and $\frac{2s}q\in (0,1)$, then for any $\bm l \in \mathbb Z^d$,
  \[
    \|P_{\cdot+ \bm l}-P\|^q_{\ell_h^q(\Z^d)} %
    \leq C(d,s,q)| x_{\bm l}|^{2s} (\mathcal{S}^{(h)}_{s,q}[\bm \Rho])^{ q} .
  \]
\end{lemma}
\begin{proof}
  By convexity and $a,b,c\in \R$ and $q\geq 1$, we have
  \(
  |a-b|^q \leq 2^{q-1}(|a-c|^{q}%
  +|c-b|^{q})
  \)
  and
  \[
    |P_{\bm i+ \bm l}-P_{\bm i}|^q\leq 2^{q-1}(|P_{\bm i+ \bm l}-P_{\bm i+\bm j}|^q
    +|P_{\bm i+\bm j}-P_{\bm i}|^q).
  \]
  Summing over $\bm j\in{\bm B}_{|\bm l|}\coloneq \{\bm j\in \Z^d \, : \, |\bm j|\leq |\bm l|\} $ and $\bm i\in \Z^d$, we find that
  \[
    h^d \sum_{\bm i\in \Z^d} |P_{\bm i+ \bm l}-P_{\bm i}|^q\leq \frac{2^{q-1}}{\#\{{\bm B}_{|\bm l|}\}}\bigg(h^d \sum_{\bm i\in \Z^d} \sum_{\bm j\in {\bm B}_{|\bm l|}}|P_{\bm i+ \bm l}-P_{\bm i+\bm j}|^q+ h^d\sum_{\bm i\in \Z^d} \sum_{\bm j\in {\bm B}_{|\bm l|}}|P_{\bm i+\bm j}-P_{\bm i}|^q\bigg).
  \]
  When $\bm j\in {\bm B}_{|\bm l|}$, then $\bm l-\bm j\in {\bm B}_{2|\bm l|}$ and
  \[
    \sum_{\bm i\in \Z^d} \sum_{\bm j\in  {\bm B}_{|\bm l|}}|P_{\bm i+ \bm l}-P_{\bm i+\bm j}|^q=\sum_{\bm i\in \Z^d} \sum_{\bm j\in {\bm B}_{|\bm l|}}|P_{\bm i-\bm j+ \bm l}-P_{\bm i}|^q \leq \sum_{\bm i\in \Z^d} \sum_{\bm j\in {\bm B}_{2|\bm l|}}|P_{\bm i+\bm j}-P_{\bm i}|^q.
  \]
  Summarizing, we have obtained
  \[
    h^d \sum_{\bm i\in \Z^d} |P_{\bm i+ \bm l}-P_{\bm i}|^q\leq \frac{2^{q}h^d}{\#\{{\bm B}_{|\bm l|}\}}\sum_{\bm i\in \Z^d} \sum_{\bm j\in {\bm B}_{2|\bm l|}\setminus \{\bm 0\}}|P_{\bm i+\bm j}-P_{\bm i}|^q.
  \]
  From here, we use that $ \omega_{\bm j}^{(s,h)}\geq \frac{c(d,s)h^d}{|\bm x_{\bm j}|^{d + 2s}} $ for $\bm j \not= \bm 0$ by \Cref{lem:estweights}, to obtain
  \begin{align*}
    h^d \sum_{\bm i\in \Z^d} |P_{\bm i+ \bm l}-P_{\bm i}|^q & \leq \frac{2^{q}h^d}{\#\{{\bm B}_{|\bm l|}\}}\sum_{\bm i\in \Z^d} \sum_{\bm j\in {\bm B}_{2|\bm l|}\setminus \{\bm 0\}}|P_{\bm i+\bm j}-P_{\bm i}|^q\frac{\omega_{\bm j}^{(s,h)}}{\omega_{\bm j}^{(s,h)}} \\
                                                            & \leq \frac{2^{q}}{\#\{{\bm B}_{|\bm l|}\}}\frac{|2x_{\bm l}|^{d+2s}}{c(d,s)}
    \sum_{\bm i\in \Z^d} \sum_{\bm j\in {\bm B}_{2|\bm l|}\setminus \{\bm 0\}}|P_{\bm i+\bm j}-P_{\bm i}|^q\omega_{\bm j}^{(s,h)}                                                                                                                                       \\
                                                            &                                                                                                                                                                                                           %
    \leq \frac{2^{q+d+2s}}{c(d,s)} \frac{|x_{\bm l}|^{d+2s}}{\#\{{\bm B}_{|\bm l|}\}h^d}\,(\mathcal{S}^{(h)}_{s,q}[\bm \Rho])^{q}.
  \end{align*}
  Finally note that $\#\{{\bm B}_{|\bm l|}\}h^d \geq C(d) |x_l|^d$, and the result follows.
\end{proof}

As a consequence, under the assumptions of \Cref{coro:Sobolev-type estimate2} we are able to obtain space equi-continuity in $\ell^q_h(\Z^d)$ for the solutions of the finite volume scheme.

\begin{proposition}
  \label{coro:equispace1}
  Assume $\mob(t)=t^{m-1}$ for $m>1$, $0\leq \Rho^0 \in  \ell^\infty_h(\Z^d)$ has support in $\mathcal I_h$, and  $0\leq\bm P^k\in \ell^\infty_h(\Z^d)$ solve \eqref{eq:scheneFull} for $k=0,1,2,\dots,n$.
  \begin{enumeratealpha}
    \item\label{it:equispace-q} If either  $\{1<m<2$ and $q\geq2\}$ or $\{m\geq2$ and $q>m\}$, \ then there is a constant $C=C(q,d,s,\Omega,m,T,\|\bm\Rho^0\|_{\ell^\infty_h(\Z^d)})$ such that  for any $\bm k \in \mathbb Z^d$,  \begin{align}\label{eq:equispaceresult}
      \tau \sum_{l=1}^n\|P_{\cdot+ \bm k}^l-P^l\|^q_{\ell_h^q(\Z^d)}
      \leq C| x_{\bm k}|^{2(1-s)}.
    \end{align}

    \item\label{it:equispace-all} For every $q\in[1,\infty)$ there is a constant $C>0$ and an exponent $\alpha>0$ depending only on $q,d,s, \Omega, m,T$ and $\|\bm\Rho^0\|_{\ell^\infty(\Z^d)}$ such  that for any $\bm k \in \mathbb Z^d$,   \begin{align}\label{eq:equispaceresult-final}
      \tau \sum_{l=1}^n\|P_{\cdot+ \bm k}^l-P^l\|^q_{\ell_h^q(\Z^d)} %
      \leq C |\bm x_{\bm k}|^\alpha.
    \end{align}
  \end{enumeratealpha}
\end{proposition}
\begin{proof}
  \ref{it:equispace-q} \ Assume first $1<m<2$ and $q=2$. Then $2(1-s)/q<1$ since $s\in(0,1)$.
  By the $\ell^q_h(\Z^d)$ translation \Cref{lem:equicontolSob} with $q=2$, the fact that  $2\mathcal{A}_{1-s}^{(h)}(\bm \Rho^l,\bm \Rho^l)=(\mathcal{S}^{(h)}_{1-s,2}[\bm \Rho^l])^2$, and the discrete Sobolev estimate from \Cref{coro:Sobolev-type estimate2}\ref{it:sob-A} and \Cref{rem:ControlsofAP},
  \begin{align*}
    \tau h^d\sum_{l=1}^n \sum_{\bm i \in \Z^d}|P_{\bm i+ \bm k}^l-P_{\bm i}^l|^2
    \lesssim  | x_{\bm k}|^{2(1-s)}\tau  \sum_{l=1}^n \mathcal{A}_{1-s}^{(h)}(\bm \Rho^{l},\bm \Rho^{l})
    \lesssim C |x_{\bm k}|^{2(1-s)}.
  \end{align*}
  For $1<m<2$ and $q>2$, the result also follows from the $q=2$ estimate and the $\ell^\infty_h(\Z^d)$ bound of the solution. Then assume $m>1$ and $q>\max\{2,m\}$. Again $\tfrac{2(1-s)}q<1$.  By \Cref{lem:equicontolSob},
  \begin{align*}
    \tau h^d\sum_{l=1}^n \sum_{\bm i \in \Z^d}|P_{\bm i+ \bm k}^l-P_{\bm i}^l|^q & \lesssim
    | x_{\bm k}|^{2(1-s)}\tau  \sum_{l=1}^n (\mathcal{S}^{(h)}_{1-s,q}[\bm \Rho^l])^q.%
  \end{align*}
  But $(\mathcal{S}^{(h)}_{1-s,q}[\bm \Rho^l])^q \leq 2\mathcal{A}_{1-s}^{(h)}((\bm \Rho^{l})^\frac{q}{2},(\bm \Rho^{l})^\frac{q}{2})$ by \Cref{S-rem}\ref{it:S-bound},
  and hence it is finite by \Cref{coro:Sobolev-type estimate2}\ref{it:sob-Lp} with $p=q-m+1$. %
  \smallskip

  \noindent\ref{it:equispace-all} \ For any $r\ge 1$,
  by two applications of the H\"older inequality, $$\|Q\|^r_{\ell_h^r(\mathcal I_h)}\leq \|Q\|^{r-1}_{\ell_h^\infty(\mathcal I_h)}\|Q\|_{\ell_h^{m+1}(\mathcal I_h)}\|1\|_{\ell_h^{(m+1)'}(\mathcal I_h)},$$ so by the compact support and  $\ell^\infty_h(\Z^d)$ stability of the solutions, and part \ref{it:equispace-q} with $q=m+1$,
  \begin{align*}
    \tau h^d\sum_{l=1}^n \sum_{\bm i \in \Z^d}|P_{\bm i+ \bm k}^l-P_{\bm i}^l|^r & \lesssim
    \Big( \tau h^d\sum_{l=1}^n \sum_{\bm i \in \Z^d}|P_{\bm i+ \bm k}^l-P_{\bm i}^l|^{m+1} \Big)^{\frac1{m+1}} \lesssim
    | x_{\bm k}|^{\frac{2(1-s)}{m+1}}.\qedhere
  \end{align*}
\end{proof}

\subsection{Time equicontinuity}

Equicontinuity in time can be obtained from the equation, which
by dissipation of free energy controls the time derivative of the solution in a weak sense, and then upgraded to $L^p$ translation bounds by a regularisation argument. For %
the PDE \eqref{eq:pme lifted}, we formally have
\begin{align*}
  \|\rho(\cdot, t+\sigma) - \rho(\cdot, t)\|_{W^{-1,1}(\R^d)} & =
  \left\| \int_t^{t+\sigma} \nabla \cdot \bm F(\cdot, r) \right\|_{W^{-1,1}(\R^d)} dr \le \int_t^{t+\sigma} \left\|\bm  F(\cdot,r) \right\|_{L^1(\R^d)} dr
  \\
                                                              & =\int_t^{t+\sigma} \int_{\Omega}\mob(\rho(x,r)) \bm  |v(x,r)| d x dr                                                                                                          \\
                                                              & \le \Big(\sigma |\Omega|\mob(\|\rho_0\|_{L^\infty(\Omega)}) \Big)^{\frac 1 2}\left( \int_{t}^{t+\sigma} \int_{\Omega} \mob(\rho(x,r)) |\bm v(x,r)|^2 dx dr\right)^{ \frac12},
\end{align*}
where the last factor is controlled by the free-energy dissipation.
This estimate implies an $L^p$ translation bound on the regularisation of $\rho$ by mollification, $\rho^{(\varepsilon)}(x,t) = (\rho(\cdot,t)*\eta_\varepsilon)(x)$,
\begin{equation*}
  \| \rho^{(\varepsilon)}(\cdot,t+\sigma) - \rho^{(\varepsilon)}(\cdot,t) \|_{L^p(\R^d)} \le %
  \|\eta_\varepsilon\|_{W^{1,p}}\| \rho(\cdot,t+\sigma) - \rho(\cdot,t) \|_{W^{-1,1}(\R^d)}  \le C \|\eta_\varepsilon\|_{W^{1,p}} \sigma^{\frac 1 2}.
\end{equation*}
By standard estimates for mollifiers and $W^{r,p}$ regularity of $\rho$,
\begin{align}\label{mol-est}
  \|\eta_\varepsilon\|_{W^{1,p}}\leq \varepsilon^{-d-1+\frac{d}p}\|\eta\|_{W^{1,p}} \qquad\text{and}\qquad
  \| \rho(\cdot,t)*\eta_{\varepsilon} - \rho(\cdot,t) \|_{L^p(\R^d)} \le C\varepsilon^{ r}[\rho]_{W^{r,p}} .
\end{align}
Taking
$\varepsilon = \sigma^{\alpha}$ for $\alpha=\frac{1}{2}\frac1{r+d+1-\frac{d}p}$ and using the triangle inequality
we then get a time-regularity/$L^p$-translation estimate:
\begin{equation*}
  \|\rho(\cdot,t+\sigma) - \rho(\cdot,t)\|_{L^p(\R^d)} \le  C (\varepsilon^{ -d-1+\frac{d}p} \sigma^{\frac 1 2} + \varepsilon^r) \le C \sigma^{ r\alpha}.
\end{equation*}

We will reproduce these ideas in our discrete setting. Let
\(
|\bm x|_\infty = \max_{i=1,\cdots,d} |x_i|
\)
and $\eta$ be a standard mollifier satifying
\begin{align}\label{def:mol}
  0\leq \eta \in C_c^\infty(\R^d), \quad \int_{\R^d} \eta %
  =1,\quad\eta(\bm x) = 0 \ \text{for} \ |\bm x|_\infty \geq 2 , \quad  \text{and}\quad \eta(\bm x) > 0 \ \text{for}\ |\bm x|_\infty < 1.
\end{align}
For $\varepsilon > 0$
we define the (discrete) mollification of $\bm P$ as
\begin{equation}\label{d-mol}
  \Rho_{\bm i}^{\varepsilon} = h^d \sum_{\bm j\in \Z^d} \frac{\eta_\varepsilon (\bm x_{\bm j}^{(h)})}{m_{\varepsilon,h}}  \Rho_{\bm i - \bm j}, \quad \textup{with} \quad \eta_{\varepsilon}(x_{\bm i})=\frac{1}{\varepsilon^d} \eta\left(\frac{\bm x_{\bm i}}{\varepsilon}\right)\quad \textup{and} \quad  m_{\varepsilon,h} = h^d \sum_{\bm i\in \Z^d} \eta_\varepsilon (\bm x_{\bm i}).
\end{equation}
We give discrete versions of %
estimates \eqref{mol-est}
when $r=\frac{2s}q$.%
\begin{lemma}[Properties of mollifiers]\label{lem:mollifiers}
  Assume $p,q\geq 1$, $s,\frac{2s}q
    \in(0,1)$,  $h\in(0,1)$, $\varepsilon>0$
  and $\eta$ and $\eta_\varepsilon$ are defined in \eqref{def:mol} and \eqref{d-mol}.
  \begin{enumeratealpha}
    \item\label{it:moll-grad}
    For $k=1,\ldots, d$, \quad
    $
      \big\|\dfrac{\eta_\varepsilon(\bm x_{\bm \cdot+\bm e_{k}})-\eta_\varepsilon(\bm x_{\bm \cdot})}{h}\big\|_{\ell_h^p(\Z^d)} \leq
      C(\eta)\max(h^{\frac dp},\varepsilon^{\frac dp})\,\varepsilon^{-d-1}.
    $
    \item\label{it:moll-approx} If $\bm\Rho^{\varepsilon}$ is given by \eqref{d-mol} for $\bm \Rho \in \ell^1_h(\Z^d)$ with support in $\mathcal I_h$ and $\mathcal{S}^{(h)}_{s,q}[\bm \Rho]<+\infty$, then
    \[
      \|P^\varepsilon-P\|_{\ell^q_h(\Z^d)} %
      \leq
      C(\eta,d,s) \varepsilon^{\frac{2s}q} \mathcal{S}^{(h)}_{s,q}[\bm \Rho].
    \]
  \end{enumeratealpha}
\end{lemma}
\begin{proof}
  \ref{it:moll-grad}  Since $\eta$ is bounded and Lipschitz with support in $\{|\bm x|_\infty \leq 2\}$  by \eqref{def:mol} and $\{\bm i\in\Z^d:|\bm x_{\bm i}|_\infty\leq a\}$ has $(1+2\lfloor \frac a h \rfloor)^d$ points,
  we have that
  \begin{align*}
    (I_p)^p & :=
    h^d \sum_{\bm i\in \Z^d}  \left|\eta_\varepsilon (\bm x_{\bm i+\bm e_{k}})-\eta_\varepsilon (\bm x_{\bm i})\right|^p
    =
    h^d\sum_{\bm i\in \Z^d}  \frac{1}{\varepsilon^{dp}}\Big|\eta \Big(\frac{\bm x_{\bm i+\bm e_{k}}}{\varepsilon}\Big)-\eta \Big(\frac{\bm x_{\bm i}}{\varepsilon}\Big)\Big|^p
    \\&
    \lesssim \
    \frac{1}{\varepsilon^{dp}} \Big(h^d\sum_{\bm i:
                                         |\bm x_{\bm i}|_\infty \le 2\varepsilon
                                       } 1 \Big)
    \begin{cases} 2^p,                         & \text{if } \varepsilon<h,     \\[0.4cm]
                  \dfrac{h^p}{\varepsilon^p} , & \text{if } \varepsilon\geq h,
    \end{cases}
    \ \lesssim \
    \begin{cases}
      \bigg(\dfrac{h^{\frac{d}{p}}}{\varepsilon^{d}}\bigg)^p,
                                                              & \text{if } \varepsilon < h,
      \\[0.4cm]
      \bigg(\dfrac{h}{\varepsilon^{d+1-\frac{d}{p}}}\bigg)^p, & \text{if } \varepsilon \ge  %
      h.
    \end{cases}
  \end{align*}
  When $\varepsilon<h$, then
  $\dfrac{h^{\frac{d}{p}}}{\varepsilon^{d}}\leq \dfrac h\varepsilon\dfrac{h^{\frac{d}{p}}}{\varepsilon^{d}}$, and hence $\frac1h I_p\lesssim \max(h^{\frac dp},\varepsilon^{\frac dp})\varepsilon^{-d-1}$ and we are done. %
  \smallskip

  \noindent\ref{it:moll-approx} By Jensen's inequality, multiplying and dividing by $\omega_{\bm j}^{(s,h)}$, and the definition \eqref{def:S} of $\mathcal{S}^{(h)}_{s,q}[\bm \Rho]$,
  \begin{align*}
     & h^d \sum_{\bm i\in \Z^d}  | \Rho_{\bm i}^{\varepsilon}- \Rho_{\bm i} |^q
    =
    h^{d} \sum_{\bm i\in \Z^d} \Big|  h^{d}\sum_{\bm j\in \Z^d} \frac{\eta_\varepsilon (\bm x_{\bm j})}{m_{\varepsilon,h}} \big(\Rho_{\bm i - \bm j} - \Rho_{\bm i} \big)\Big|^q \\
     & \le
    h^{2d} \sum_{\bm i\in \Z^d} \sum_{\bm j\in \Z^d\setminus\{\bm 0\}} \frac{\eta_\varepsilon (\bm x_{\bm j})}{m_{\varepsilon,h}}
    \big|\Rho_{\bm i - \bm j} - \Rho_{\bm i} \big|^q\, \cdot\, \frac{\omega_{\bm j}^{(s,h)}}{\omega_{\bm j}^{(s,h)}}
    \le \sup_{\bm j \ne \bm 0}\bigg(
    \frac{\eta_\varepsilon (\bm x_{\bm j})}{m_{\varepsilon,h} } \frac{h^d }{\omega_{\bm j}^{(s,h)}}\bigg)\,
    (\mathcal{S}^{(h)}_{s,q}[\bm \Rho])^q.
  \end{align*}
  Set $\eta_*=\min_{|\bm x|_\infty\leq1/2}\eta(\bm x)>0$.
  Counting the grid points in the cube $|\bm x_{\bm i}|_\infty\leq\varepsilon/2$ gives
  \begin{align*}
    m_{\varepsilon,h}
     & \geq \frac{\eta_*}{\varepsilon^d}\,h^d
    \sum_{|\bm x_{\bm i}|_\infty\leq\varepsilon/2}1
    = \eta_*\left(\frac{h}{\varepsilon}\right)^d
    \left(1+2\left\lfloor\frac{\varepsilon}{2h}\right\rfloor\right)^d\geq 2^{-d}\eta_* =: C(d,\eta)>0,
  \end{align*}
  where we used $1+2\lfloor t\rfloor\geq t$ for $t\geq0$.
  Then since $\omega_{\bm j}^{(s,h)}\geq \frac{c(d,s)h^d}{|\bm x_{\bm j}|^{d + 2s}} $ for $\bm j \not= \bm 0$ by \Cref{lem:estweights}, we have
  \begin{align*}
    \sup_{\bm j \ne \bm 0}\bigg(
    \frac{\eta_\varepsilon (\bm x_{\bm j})}{m_{\varepsilon,h} } \frac{h^d }{\omega_{\bm j}^{(s,h)}} \bigg)
     & \leq
    \frac{\sup_{\bm j \in \mathbb Z^d}\Big(
      \frac{1}{\varepsilon^d}\eta \big(\frac{\bm x_{\bm j}}{\varepsilon}\big) |\bm x_{\bm j}|^{d+2s}\Big)}{C(d,\eta)c(d,s)}
    \leq
    \frac{\sup_{y \in \R^d} \eta(y) |y|^{d+2s}}{C(d,\eta)c(d,s)}\,  \varepsilon^{2s}.\qedhere
  \end{align*}
\end{proof}

We are now ready to prove the time-regularity estimate for the solution of our scheme \eqref{eq:scheneFull}.

\begin{theorem}\label{thm:time equicont Lp}
  Assume $\mob(t)=t^{m-1}$ for $m>1$, $h\in(0,1)$, $0\leq\Rho^0\in\ell_h^\infty(\Z^d)$ has support in $\mathcal I_h$, and $0\leq\bm P^k\in\ell_h^\infty(\Z^d)$ solves \eqref{eq:scheneFull} for $k=0,1,\dots,N$, with $T=N\tau$.
  \begin{enumeratealpha}
    \item\label{it:time-q} If either $\{1<m<2$ and $q\geq2\}$ or $\{m\geq2$ and $q>m\}$, then
    \[
      \tau\sum_{n=1}^{N-r}\|\Rho^{n+r}-\Rho^n\|_{\ell_h^q(\Z^d)}^q
      \leq C|r\tau|^\alpha,\qquad
      \alpha=\frac{2(1-s)}{q(d+1)+2(1-s)},
    \]
    for $r=1,\dots,N-1$, where $C$ depends only on $q,d,s,\Omega,m,T$ and $\|\bm\Rho^0\|_{\ell_h^\infty(\Z^d)}$.
    \item\label{it:time-all} For every $q\in[1,\infty)$ there exist $C>0$ and $\alpha>0$, with the same dependencies, such that
    \[
      \tau\sum_{n=1}^{N-r}\|\Rho^{n+r}-\Rho^n\|_{\ell_h^q(\Z^d)}^q
      \leq C|r\tau|^\alpha,\qquad r=1,\dots,N-1.
    \]
  \end{enumeratealpha}
\end{theorem}
\begin{proof}
  \emph{Step 1: Time continuity of regularized solutions.}
  Let $\varepsilon\in(0,1)$. First note that \eqref{eq:scheneFull} holds only on $\mathcal I_h$. Since $\Rho_{\bm i}^{k}=0$ for $i\in \Z^d\setminus \mathcal I_h$ for all $k\in \N$, we can extend the equation to the whole $\Z^d$ in the following way
  \[
    \frac{\Rho_{\bm i}^{n+1}-\Rho_{\bm i}^n}{\tau}
    =-\sum_{k=1}^d\frac{F_{\bm i+\frac12\bm e_k}^{n+1}-F_{\bm i-\frac12\bm e_k}^{n+1}}h
    +\mathbf1_{\Z^d\setminus\mathcal I_h}(\bm i)
    \sum_{k=1}^d\frac{F_{\bm i+\frac12\bm e_k}^{n+1}-F_{\bm i-\frac12\bm e_k}^{n+1}}h, \quad \bm i \in \Z^d.
  \]
  For $\bm j\notin\mathcal I_h$, upwinding and $\mob(0)=0$ give
  $F_{\bm j+\frac12\bm e_k}^{n+1}\leq0\leq F_{\bm j-\frac12\bm e_k}^{n+1}$ and thus, the exterior term is nonpositive. Summing the extended equation over the whole lattice, the flux differences cancel and we obtain
  \[
    h^d\sum_{\bm j\notin\mathcal I_h}
    \left|\sum_{k=1}^d\frac{F_{\bm j+\frac12\bm e_k}^{n+1}-F_{\bm j-\frac12\bm e_k}^{n+1}}h\right|
    =\frac{\|\bm\Rho^n\|_{\ell_h^1(\Z^d)}-\|\bm\Rho^{n+1}\|_{\ell_h^1(\Z^d)}}\tau.
  \]
  We now apply the discrete mollification \eqref{d-mol}. Changing the summation index  gives
  \begin{align*}
    \frac{\Rho_{\bm i}^{n+1,\varepsilon}-\Rho_{\bm i}^{n,\varepsilon}}\tau
     & =\frac{h^d}{m_{\varepsilon,h}}\sum_{k=1}^d\sum_{\bm j\in\Z^d}
    \frac{\eta_\varepsilon(\bm x_{\bm i}-\bm x_{\bm j+\bm e_k})-
      \eta_\varepsilon(\bm x_{\bm i}-\bm x_{\bm j})}h
    F_{\bm j+\frac12\bm e_k}^{n+1}                                       \\
     & \quad+\frac{h^d}{m_{\varepsilon,h}}\sum_{\bm j\notin\mathcal I_h}
    \eta_\varepsilon(\bm x_{\bm i}-\bm x_{\bm j})
    \sum_{k=1}^d\frac{F_{\bm j+\frac12\bm e_k}^{n+1}-F_{\bm j-\frac12\bm e_k}^{n+1}}h.
  \end{align*}
  Let $q\geq2$ and $p=\frac{2q}{q+2}$, so that $1+\frac1q=\frac1p+\frac12$.
  By \Cref{lem:mollifiers}\ref{it:moll-grad},
  \[
    \left\|\frac{\eta_\varepsilon(\bm x_{\cdot-\bm e_k})-
      \eta_\varepsilon(\bm x_\cdot)}{h\,m_{\varepsilon,h}}\right\|_{\ell_h^p(\Z^d)}
    \leq C\max\{h^{\frac d p},\varepsilon^{\frac d p}\}\varepsilon^{-d-1}
    \leq C\varepsilon^{-d-1}.
  \]
  The mollifier also satisfies
  \[
    \left\|\frac{\eta_\varepsilon(\bm x_\cdot)}{m_{\varepsilon,h}}\right\|_{\ell_h^q(\Z^d)} \leq C\varepsilon^{-d(1-1/q)}\leq C\varepsilon^{-d-1}.
  \]
  We apply discrete Young's inequality with $\ell_h^p*\ell_h^2\to\ell_h^q$
  to each flux term and with $\ell_h^q*\ell_h^1\to\ell_h^q$ to the exterior term. Hence
  \begin{align*}
    \left\|\frac{\bm\Rho^{n+1,\varepsilon}-\bm\Rho^{n,\varepsilon}}\tau\right\|_{\ell_h^q(\Z^d)}
     & \leq \sum_{k=1}^d
    \left\|\frac{\eta_\varepsilon(\bm x_{\cdot-\bm e_k})-\eta_\varepsilon(\bm x_\cdot)}
           {h\,m_{\varepsilon,h}}\right\|_{\ell_h^p(\Z^d)}
    \|F_{\cdot+\frac12\bm e_k}^{n+1}\|_{\ell_h^2(\Z^d)}                            \\
     & \quad+
    \left\|\frac{\eta_\varepsilon(\bm x_\cdot)}{m_{\varepsilon,h}}\right\|_{\ell_h^q(\Z^d)}
    h^d\sum_{\bm j\notin\mathcal I_h}
    \left|\sum_{k=1}^d
    \frac{F_{\bm j+\frac12\bm e_k}^{n+1}-F_{\bm j-\frac12\bm e_k}^{n+1}}{h}\right| \\
     & \leq C\varepsilon^{-d-1}\sum_{k=1}^d
    \|F_{\cdot+\frac12\bm e_k}^{n+1}\|_{\ell_h^2(\Z^d)}+C\varepsilon^{-d-1}
    \frac{\|\bm\Rho^n\|_{\ell_h^1(\Z^d)}-\|\bm\Rho^{n+1}\|_{\ell_h^1(\Z^d)}}\tau.
  \end{align*}

  Summing the increments from $n$ to $n+r$ and using Cauchy--Schwarz in time, we find
  \begin{align*}
    \|\bm\Rho^{n+r,\varepsilon}-\bm\Rho^{n,\varepsilon}\|_{\ell_h^q(\Z^d)}
     & \leq C\varepsilon^{-d-1}|r\tau|^{1/2}
    \left(\tau\sum_{l=n+1}^{n+r}\sum_{k=1}^d
    \|F_{\cdot+\frac12\bm e_k}^l\|_{\ell_h^2(\Z^d)}^2\right)^{1/2} \\
     & \quad+C\varepsilon^{-d-1}
    \big(\|\bm\Rho^n\|_{\ell_h^1(\Z^d)}-\|\bm\Rho^{n+r}\|_{\ell_h^1(\Z^d)}\big).
  \end{align*}
  The flux bound in \Cref{rem:fluxcontrol} now gives
  \begin{equation}\label{eq:timecontreg}
    \begin{aligned}
      \|\bm\Rho^{n+r,\varepsilon}-\bm\Rho^{n,\varepsilon}\|_{\ell_h^q(\Z^d)}
       & \leq C\varepsilon^{-d-1}|r\tau|^{1/2}+C\varepsilon^{-d-1}
      \big(\|\bm\Rho^n\|_{\ell_h^1(\Z^d)}-\|\bm\Rho^{n+r}\|_{\ell_h^1(\Z^d)}\big).
    \end{aligned}
  \end{equation}

  To sum this estimate in $n$, we use monotonicity of the mass and the identity
  \begin{align*}
    \sum_{n=1}^{N-r}
    \big(\|\bm\Rho^n\|_{\ell_h^1(\Z^d)}-\|\bm\Rho^{n+r}\|_{\ell_h^1(\Z^d)}\big)
     & =\sum_{l=1}^r
    \big(\|\bm\Rho^l\|_{\ell_h^1(\Z^d)}-\|\bm\Rho^{N-r+l}\|_{\ell_h^1(\Z^d)}\big)\leq r\|\bm\Rho^0\|_{\ell_h^1(\Z^d)}.
  \end{align*}
  Since mass difference is bounded by $\|\bm\Rho^0\|_{\ell_h^1(\Z^d)}$, we get
  \begin{align*}
    \sum_{n=1}^{N-r}
    \big(\|\bm\Rho^n\|_{\ell_h^1(\Z^d)}-\|\bm\Rho^{n+r}\|_{\ell_h^1(\Z^d)}\big)^q
     & \leq \|\bm\Rho^0\|_{\ell_h^1(\Z^d)}^{q-1}\,
    \sum_{n=1}^{N-r}
    \big(\|\bm\Rho^n\|_{\ell_h^1(\Z^d)}-\|\bm\Rho^{n+r}\|_{\ell_h^1(\Z^d)}\big) \\
     & \leq r\|\bm\Rho^0\|_{\ell_h^1(\Z^d)}^q.
  \end{align*}
  Thus, we get from \eqref{eq:timecontreg} applying the triangle inequality that
  \begin{align*}
    \left(\tau\sum_{n=1}^{N-r}
    \|\bm\Rho^{n+r,\varepsilon}-\bm\Rho^{n,\varepsilon}\|_{\ell_h^q(\Z^d)}^q\right)^{1/q}
     & \leq C\varepsilon^{-d-1}\big(\tau(N-r)\big)^{1/q}|r\tau|^{1/2}+C\varepsilon^{-d-1}
    \left(\tau r\|\bm\Rho^0\|_{\ell_h^1(\Z^d)} ^q
    \right)^{1/q}                                                                         \\
     & \leq C\varepsilon^{-d-1}
    \left(T^{1/q}|r\tau|^{1/2}+|r\tau|^{1/q}\|\bm\Rho^0\|_{\ell_h^1(\Z^d)}\right)         \\
     & \leq C\varepsilon^{-d-1}|r\tau|^{1/q},\qquad r\tau<1.
  \end{align*}
  In the last inequality we used $q\geq2$.

  \noindent\emph{Step 2: Time continuity of solutions.}
  In the ranges of  \ref{it:time-q}, \Cref{coro:Sobolev-type estimate2} and \Cref{S-rem}\ref{it:S-bound} give
  \[
    \tau\sum_{n=1}^N(\mathcal S_{1-s,q}^{(h)}[\bm\Rho^n])^q\leq C.
  \]
  Indeed, for $1<m<2$, $q=2$ follows from \Cref{coro:Sobolev-type estimate2}\ref{it:sob-A}, and $q>2$ follows from the maximum bound. For $m\geq2$, use \Cref{coro:Sobolev-type estimate2}\ref{it:sob-Lp} with $p=q-m+1>1$.
  The triangle inequality in the discrete space-time $L^q$ norm gives
  \begin{align*}
    \bigg(\tau\sum_{n=1}^{N-r}
    \|\bm\Rho^{n+r}- & \bm\Rho^n\|_{\ell_h^q(\Z^d)}^q\bigg)^{1/q}\leq\bigg(\tau\sum_{n=1}^{N-r}
    \|\bm\Rho^{n+r,\varepsilon}-\bm\Rho^{n,\varepsilon}\|_{\ell_h^q(\Z^d)}^q\bigg)^{1/q}        \\
                     & \qquad+\bigg(\tau\sum_{n=1}^{N-r}
    \|\bm\Rho^{n+r,\varepsilon}-\bm\Rho^{n+r}\|_{\ell_h^q(\Z^d)}^q\bigg)^{1/q}
    +\bigg(\tau\sum_{n=1}^{N-r}
    \|\bm\Rho^{n,\varepsilon}-\bm\Rho^n\|_{\ell_h^q(\Z^d)}^q\bigg)^{1/q}.
  \end{align*}
  By \Cref{lem:mollifiers}\ref{it:moll-approx}, each of the last two terms is bounded by
  \[
    C\varepsilon^{2(1-s)/q}
    \left(\tau\sum_{n=1}^N(\mathcal S_{1-s,q}^{(h)}[\bm\Rho^n])^q\right)^{1/q}
    \leq C\varepsilon^{2(1-s)/q}.
  \]
  Combining this with Step 1 yields
  \[
    \left(\tau\sum_{n=1}^{N-r}
    \|\bm\Rho^{n+r}-\bm\Rho^n\|_{\ell_h^q(\Z^d)}^q\right)^{1/q}
    \leq C\left(\varepsilon^{-d-1}|r\tau|^{1/q}
    +\varepsilon^{2(1-s)/q}\right).
  \]
  Taking $\varepsilon=|r\tau|^{1/(q(d+1)+2(1-s))}$ proves part \ref{it:time-q} for $r\tau<1$.
  For $r\tau\geq1$, stability and bounded support give
  \[
    \tau\sum_{n=1}^{N-r}\|\bm\Rho^{n+r}-\bm\Rho^n\|_{\ell_h^q(\Z^d)}^q
    \leq T h^d\#\mathcal I_h\,\|\bm\Rho^0\|_{\ell_h^\infty(\Z^d)}^q
    \leq C\leq C|r\tau|^\alpha.
  \]
  Part \ref{it:time-all} follows by H\"older's inequality and the maximum bound, using any exponent in part \ref{it:time-q} larger than both $q$ and $m$.
\end{proof}

\subsection{Strong compactness and convergence along subsequences in $L^1$}
\label{sec:proof conv1}

\begin{proof}[Proof of \Cref{thm:conv1}]

  After extending $\rho_{h,\tau}$ by zero to all times $t\in\R$, the goal is to apply a version of Riesz-Frechet-Kolmogorov compactness theorem %
  to conclude that  $\{\rho_{h,\tau}\}_{h,\tau}$ is precompact in $L^1(\R^{d+1})$ (the extensions) and hence also in $L^1(\R^d\times [0,T])$ (the original functions). Since $\{\rho_{h,\tau}\}_{\tau,h>0}$ has (compact) support in $\Omega_h\times[0,T]$ and is bounded in $L^1(\R^{d+1})$, it only remains to check that the family of extensions have space-time translation estimates in $L^1(\R^{d+1})$ up to an error which is $o(1)$ as $\tau,h\to 0$, see \cite[Theorem 5 and Remark 6(II)]{HaHo2010}.

  We only prove the space translation estimates, since the proof for time translations is similar up to boundary terms that are controlled since since $\rho_{h,\tau}=i_{\tau,h}\bm P$ is uniformly bounded in $L^\infty(\R^{d+1})$ by \Cref{thm:existence}\ref{it:existence-bounds}.
  For $y\in\R^d$, take $\bm k=\lfloor y/h\rfloor$ componentwise and
  $z=y-\bm x_{\bm k}^{(h)}\in[0,h)^d$. Then, for almost every $x\in Q^{(h)}_{\bm i}$,
  we have $x+y\in Q^{(h)}_{\bm i+\bm k+\bm e}$ for some $\bm e\in\{0,1\}^d$.
  By the definition of $\rho_{\tau,h}$,
  \begin{align*}
    \rho_{\tau,h}(x+y,t)-\rho_{\tau,h}(x,t)
     & =\sum_{\ell=1}^N \sum_{\bm j\in\Z^d} P^{\ell}_{\bm j}\chi_{(t_{\ell-1},t_\ell]}(t)(\chi_{Q^{(h)}_{\bm j}}(x+y)-\chi_{Q^{(h)}_{\bm j}}(x))= P^n_{\bm i+\bm k+\bm e}-P^n_{\bm i},
  \end{align*}
  for all $t\in(t_{n-1},t_n]$,
  and then
  \begin{align*}
    \operatorname*{ess\,sup}_{x\in Q_{\bm i}^{(h)}}\big|\rho_{\tau,h}(x+y,t)-\rho_{\tau,h}(x,t)\big|\leq\sum_{\bm e\in \{0,1\}^d} \big| P^n_{\bm i+\bm k+\bm e}-P^n_{\bm i}\big|.
  \end{align*}
  We now compute the translation estimate, using \Cref{coro:equispace1}\ref{it:equispace-all} with $q=1$ and $\alpha\in(0,1)$,
  \begin{align*}
    \int_0^T\int_{\R^d}\big|\rho_{\tau,h}(x+y,t)-\rho_{\tau,h}(x,t)\big| & \,dx\,dt=\sum_{n=1}^N\sum_{\bm i\in\Z^d}{\int_{t_{n-1}}^{t_n}}\int_{Q_{\bm i}^{(h)}} \big|\rho_{\tau,h}(x+y,t)-\rho_{\tau,h}(x,t)\big|\,dx\,dt \\
                                                                         & \leq\sum_{n=1}^N\sum_{\bm i\in\Z^d}\sum_{\bm e\in \{0,1\}^d} \big| P^n_{\bm i+\bm k+\bm e}-P^n_{\bm i}\big| \tau h^d
    \leq C\sum_{\bm e\in\{0,1\}^d}|(\bm k+\bm e)h|^\alpha \\  & \leq 2^d C((|\bm k|+\sqrt{d})h)^\alpha
    \lesssim (|y|+2\sqrt d h)^\alpha \lesssim |y|^\alpha+ h^\alpha.\qedhere
  \end{align*}
\end{proof}

\section{Characterization of the limit}
\label{sec:proof characterisation limit}
By the results of the previous sections (cf. \Cref{rem:conv}), we have found that a piecewise constant interpolation $\rho_{h,\tau}$ of the solution of the scheme  $\Rho_{\bm i}^{n}$ has a limit, up to subsequences, in $L^p(\mathbb{R}^d\times(0,T))$ for all $p\in[1,\infty)$. Let $(\rho_{h_j,\tau_j})_j$ be such a convergent subsequence.
For each $j$, the interpolant $\rho_{h_j,\tau_j}$ vanishes outside
$\Omega_{h_j}$. Since every active cell has diameter $\sqrt d\,h_j$
and its closure intersects $\Omega$, we have
\[
  \Omega_{h_j}\subseteq
  \{x\in\R^d : \operatorname{dist}(x,\Omega)\leq \sqrt d\,h_j\}.
\]  Strong $L^1$ convergence thus gives $\rho=0$ a.e. on $(\R^d\setminus\overline{\Omega})\times(0,T)$, and $\mathcal L^d(\partial\Omega)=0$
  gives $\rho=0$ a.e. on $(\R^d\setminus\Omega)\times(0,T)$.
We identify the limit $\rho$ using two notions of weak solution of \eqref{eq:pme}.
We use the standard weak formulation for $s\in[\frac12,1)$ and every $m>1$, and for $s\in(0,\frac12)$ and $1<m<2(1-s)/(1-2s)$. For $s\in(0,\frac12)$ and $m\geq2(1-s)/(1-2s)$, we use the dual formulation.

\begin{definition}\label{def:weak solution}
  Assume $s\in(0,1)$, $m\in(1,\infty)$, $T>0$, $\Omega \subset \R^d$ is open and bounded, and $0\leq
    \rho_0 \in L^1_{\mathrm{loc}}(\R^d)$ is such that $\rho_0 = 0$ a.e. in $\R^d \setminus \Omega$. A %
  function $\rho:\R^d\times(0,T)\to \R$ is a weak solution to problem \eqref{eq:pme} if:
  \begin{enumerateroman}
    \item $0\leq\rho \in L^1_{\mathrm{loc}}(\R^d\times[0,T))$ and $\rho = 0$ a.e. in $(\R^d\setminus\Omega)\times[0,T)$.

    \item $\bm v \coloneqq -\nabla (-\Delta)^{-s} \rho
      \in L^1_{\mathrm{loc}}(\R^d\times [0,T))$.

    \item $\bm F \coloneqq \rho^{m-1}\bm v %
      \in L^1_{\mathrm{loc}}(\R^d\times[0,T))$.

    \item %
    For any %
    $\phi \in C_{\mathrm{c}}^\infty(\Omega\times[0,T))$,
    \begin{align*}
      \int_0^T \int_{\Omega} \rho(x,t)\, \partial_t \phi(x,t)\, dx\, dt
      + \int_0^T \int_{\Omega} \bm F(x,t) \cdot \nabla \phi(x,t)\, dx\, dt
      + \int_{\Omega} \rho_0(x)\, \phi(x,0)\, dx = 0.
    \end{align*}
  \end{enumerateroman}
\end{definition}

\begin{definition}\label{def:weak solution transposed}
  Assume $s\in(0,\frac12)$, $m\in(2,\infty)$, $d>2s$, and let $T,\Omega,\rho_0$ be as in \Cref{def:weak solution}.
  A function $\rho:\R^d\times(0,T)\to\R$ is a weak solution to problem \eqref{eq:pme} in the dual sense if:
  \begin{enumerateroman}
    \item $0\leq\rho \in L^\infty(\R^d\times(0,T))$ and $\rho = 0$ a.e. in $(\R^d\setminus\Omega)\times(0,T)$.

    \item $\rho^{m-1}\in L^2((0,T);H^{1-2s}(\R^d))$.

    \item There exists $\bm F\in L^2(\Omega\times(0,T))^d$ such that, for any $\bm\phi\in C_{\mathrm{c}}^\infty(\Omega\times(0,T))^d$,
    \begin{equation}\label{eq:transposed flux}
      \int_0^T \int_{\Omega} \bm F(x,t) \cdot \bm\phi(x,t)\, dx\, dt
      = \int_0^T \int_{\R^d} \rho(x,t)\, \big[\nabla\cdot(-\Delta)^{-s}(\rho^{m-1}\bm\phi)\big](x,t)\, dx\, dt.
    \end{equation}

    \item For any $\phi \in C_{\mathrm{c}}^\infty(\Omega\times[0,T))$,
    \begin{align*}
      \int_0^T \int_{\Omega} \rho(x,t)\, \partial_t \phi(x,t)\, dx\, dt
      + \int_0^T \int_{\Omega} \bm F(x,t) \cdot \nabla \phi(x,t)\, dx\, dt
      + \int_{\Omega} \rho_0(x)\, \phi(x,0)\, dx = 0.
    \end{align*}
  \end{enumerateroman}
\end{definition}
\begin{remark}
In the second definition, $\rho^{m-1}$ has enough regularity that we can use duality to put the fractional gradient on a test function $\bm\phi$ times $\rho^{m-1}$:  Multiplication by a smooth test function in (iii) preserves $H^{1-2s}$ regularity, and
  $\nabla\cdot(-\Delta)^{-s}$ maps $H^{1-2s}(\R^d)^d$ continuously into $L^2(\R^d)$
  (see~\cite[Appendix~7.3]{stan2019ExistenceWeakSolutions}).
  The dual term in (iii) therefore belongs to $L^2(\R^d\times(0,T))$, and the right-hand side of \eqref{eq:transposed flux} is well defined since $\rho\in L^2(\R^d\times(0,T))$.
  For smooth enough solutions, integration by parts gives $\bm F=-\rho^{m-1}\nabla(-\Delta)^{-s}\rho$.
\end{remark}

To continue we derive a (discrete) weak form of the scheme. Let $\phi\in C_c^\infty(\Omega\times[0,T))$, take a compact set $K_\phi\subset \Omega$ such that $\supp \phi \subset K_\phi \times [0,T)$, and let
\(
\Phi_{\bm i}^{n} \coloneqq \phi(\bm x_{\bm i}, \tau n).
\)
Multiplying the scheme \eqref{eq:scheme} by $\Phi_{\bm i}^{n+1} $ and summing in space and time with $\tau N = T$, we find that
\begin{align*}
  \tau h^d \sum_{n=0}^{N-1} \sum_{\bm i \in \mathcal I_h}\bigg(\frac{\Rho_{\bm i}^{n+1} - \Rho_{\bm i}^{n}}{\tau} \Phi_{\bm i}^{n+1}\
  +
  \sum_{k=1}^d
  \frac{F_{\bm i + \frac{1}{2} \bm e_k}^{n+1}
    - F_{\bm i - \frac{1}{2} \bm e_k}^{n+1}}{h}\Phi_{\bm i}^{n+1}\bigg)=0.
\end{align*}
Summing by parts in space and time and using that $\Phi_{\bm i}^N = 0$, we obtain
\begin{align*}
  \tau h^d \sum_{n=1}^{N-1} \sum_{\bm i \in \mathcal I_h}
  \Rho_{\bm i}^{n} \frac{\Phi_{\bm i}^{n+1} - \Phi_{\bm i}^{n}}{\tau}
  +
  \tau h^d \sum_{n=0}^{N-1} \sum_{\bm i \in \mathcal I_h}
  \sum_{k=1}^d
  F_{\bm i + \frac{1}{2} \bm e_k}^{n+1}
  \frac{\Phi_{\bm i+\bm e_k}^{n+1} - \Phi_{\bm i}^{n+1}}{h} &
  + h^d \sum_{\bm i \in \mathcal I_h} \Rho_{\bm i}^0 \Phi_{\bm i}^1
  =  E_h[\Phi], %
\end{align*}
where $ E_h$ contains the spatial boundary terms,
\begin{align*}
  E_h[\Phi]= \tau h^{d-1} \sum_{n=0}^{N-1}  \sum_{k=1}^d \sum_{\substack{\bm i \in \mathcal I_h \\ \bm i + \bm e_k \notin \mathcal I_h}} F_{\bm i + \frac{1}{2} \bm e_k}^{n+1} \Phi_{\bm i+ \bm e_k}^{n+1}
  -\tau h^{d-1} \sum_{n=0}^{N-1}  \sum_{k=1}^d \sum_{\substack{\bm i \in \mathcal I_h \\ \bm i - \bm e_k \notin \mathcal I_h}} F_{\bm i - \frac{1}{2} \bm e_k}^{n+1} \Phi_{\bm i}^{n+1}.
\end{align*}
Note that $ E_h[\Phi] = 0$ when $ h %
  < \frac 1 2 \operatorname{dist}(K_\phi, \partial \Omega)$.

\subsection{Convergence of the initial conditions}
Since the components of $P^0$ are averages on cubes of $\rho_0$, see
\eqref{eq:scheme}, we have that
\begin{align*}
  h^d \sum_{\bm i \in \mathcal I_h} \Rho_{\bm i}^0 \Phi_{\bm i}^1  = \sum_{\bm i \in \mathcal I_h}  \Phi_{\bm i}^1 \int_{ Q^{(h)}_{\bm i}}  \rho_0(x)dx
   & = \sum_{\bm i \in \mathcal I_h}\int_{ Q^{(h)}_{\bm i}}  \rho_0(x)\phi(x,\tau)dx + E_1(\rho_0,\phi,h) \\
   & =\int_{\Omega_h}  \rho_0(x)\phi(x,\tau)dx + E_1(\rho_0,\phi,h),
\end{align*}
where $\Omega_h=\bigcup_{\bm i \in \mathcal I_h} Q^{(h)}_{\bm i}$ and
\(|E_1(\rho_0,\phi,h)|\lesssim
\|\nabla \phi\|_{L^\infty(\R^d\times[0,T))}\|\rho_0\|_{L^1(\Omega)}h.
\)
Since $\rho_0$ has support in $\Omega$, the integral above equals the integral over $\Omega$. It follows that
\[
  h^d \sum_{\bm i \in \mathcal I_h} \Rho_{\bm i}^0 \Phi_{\bm i}^1 \stackrel{j\to\infty}{\longrightarrow}\int_{\Omega}  \rho_0(x)\phi(x,0)dx.
\]

\subsection{Convergence of the time derivative term}
Recalling that  $\rho_{h,\tau}=i_{h,\tau} \bm P$, the piecewise constant interpolation \eqref{interp} of $\bm P$,
we have that
\begin{align*}
  \tau h^d \sum_{n=1}^{N-1} \sum_{\bm i \in \mathcal I_h} \Rho_{\bm i}^{n} \frac{\Phi_{\bm i}^{n+1} - \Phi_{\bm i}^{n}}{\tau} & =    \sum_{n=1}^{N-1} \int_{t_{n-1}}^{t_{n}}\sum_{\bm i \in \mathcal I_h} \int_{Q^{(h)}_{\bm i}}\rho_{h,\tau}(x,t) \frac{\Phi_{\bm i}^{n+1} - \Phi_{\bm i}^{n}}{\tau} dx dt \\
                                                                                                                              & = \int_{0}^{T-\tau} \int_{\Omega_h}\rho_{h,\tau}(x,t) \partial_t\phi(x,t) dx dt +E_2(\rho_{h,\tau},\phi,h,\tau),
\end{align*}
where $
  |E_2(\rho_{h,\tau},\phi,h,\tau)|\leq C \, T\|\phi\|_{C_b^2(\R^d\times[0,T))}\|\rho_0\|_{L^1(\Omega)}(\tau+h)$. Note that by compact support of $\phi$ on $[0,T)$, the last integral equals the integral over $[0,T]$ when $\tau$ is small enough.
At this point we recall that there exists a sequence $(h_j,\tau_j)\to0$ such that $\rho_{h_j,\tau_j}\to \rho$ in $%
  L^1(\Omega \times[0,T))$ as $j\to+\infty$ to conclude that
\begin{align*}
  \tau h^d \sum_{n=1}^{N-1} \sum_{\bm i \in \mathcal I_h} \Rho_{\bm i}^{n} \frac{\Phi_{\bm i}^{n+1} - \Phi_{\bm i}^{n}}{\tau} \stackrel{j\to+\infty} {\longrightarrow} \int_0^T\int_{\Omega} \rho(x,t) \partial_t\phi(x,t) dx dt.
\end{align*}

\subsection{Convergence of flux term.} Let us define the piece-wise constant interpolation \eqref{interp} of the fluxes
\begin{equation}
  \bm F_{h,\tau}(x,t)=(i_{h,\tau} \bm F)(x,t)\coloneqq \sum_{n=1}^{N}{\sum_{i\in\Z^d}}( F_{\bm i+\frac{1}{2}\bm e_1}^n, \ldots F_{\bm i+\frac{1}{2}\bm e_d}^n )\,%
  \chi_{\bm i}^n(x,t), %
\end{equation}
where the piecewise constant basis functions $\chi_{\bm i}^n$ are defined below \eqref{interp}. By \Cref{rem:fluxcontrol},
\begin{align*}
  \int_{0}^T \int_{\Omega} \bm |\bm F_{h,\tau}(x,t)|^2 dx dt\leq  \tau h^d\sum_{l=1}^{N}\sum_{\bm i\in \Z^d} \sum_{k=1}^d |F^{l}_{\bm i + \frac 1 2 \bm e_k}|^2 \leq \mob(\|\bm P^{0}\|_{\ell^\infty_{h}(\mathcal I_h)}) \E_{h}[\bm \Rho^{0}].
\end{align*}
Hence there exists a further sub-sequence $(h_j,\tau_j)\to0$ as $j\to+\infty$ and limit function $\overline{\bm F}\in L^2(\Omega\times(0,T))^d$ such that
\[
  \bm F_{h_j,{\tau_j}} \stackrel{j\to+\infty}{\rightharpoonup}\overline{\bm F} \quad \textup{in} \quad L^2(\Omega\times(0,T))^d,
\]
and similar arguments as before the show that
\[
  \tau h^d \sum_{n=0}^{N-1} \sum_{\bm i \in \mathcal I_h} \sum_{k=1}^d
  F_{\bm i + \frac{1}{2} \bm e_k}^{n+1}
  \frac{\Phi_{\bm i+\bm e_k}^{n+1} - \Phi_{\bm i}^{n+1}}{h}
  \stackrel{j\to+\infty}{\longrightarrow} \int_0^T \int_\Omega \overline{\bm F}(x,t) \cdot\nabla \phi(x,t) dx dt.
\]
It remains to identify $\overline{\bm F}$.

\noindent\textbf{Identification using the velocity.}
We first consider $s\in[\frac12,1)$ with any $m>1$, and $s\in(0,\frac12)$ with $1<m<\frac{2(1-s)}{1-2s}$.
In these ranges we identify $\overline{\bm F}$ with $\rho^{m-1}\bm v$, where $\bm v=-\nabla(-\Delta)^{-s}\rho$.

Define the velocity interpolation on the whole lattice by
\[
  \bm v_{h,\tau}(x,t)=\sum_{n=0}^N\sum_{\bm i\in\Z^d}
  (v_{\bm i+\frac12\bm e_1}^n,\ldots,v_{\bm i+\frac12\bm e_d}^n)\chi_{\bm i}^n(x,t).
\]
Using the definitions and compact support of $\bm P$, summation by parts, and the semigroup properties of the discrete Laplacian (see \Cref{sec:defdiscFL}), we get
\allowdisplaybreaks
\begin{align}
  \int_0^T\int_{\R^d} & |\bm v_{h,\tau}(x,t)|^2\,dx\,dt
  = \tau h^d\sum_{n=1}^N\sum_{k=1}^d\sum_{\bm i\in\Z^d}|v_{\bm i+\frac12\bm e_k}^n|^2
  = \tau h^d\sum_{n=1}^N\sum_{k=1}^d\sum_{\bm i\in\Z^d}
  \frac{\xi_{\bm i+\bm e_k}^n-\xi_{\bm i}^n}{h}
  \frac{\xi_{\bm i+\bm e_k}^n-\xi_{\bm i}^n}{h} \nonumber                                                                                                                                                 \\
                      & = -\tau h^d\sum_{n=1}^N\sum_{\bm i\in\Z^d}\sum_{k=1}^d
  \frac{\xi_{\bm i+\bm e_k}^n-2\xi_{\bm i}^n+\xi_{\bm i-\bm e_k}^n}{h^2}\xi_{\bm i}^n
  = \tau h^d\sum_{n=1}^N\sum_{\bm i\in\Z^d}(-\Delta_h)[\bm\xi^n]_{\bm i}\xi_{\bm i}^n \nonumber                                                                                                           \\
                      & = \tau h^d\sum_{n=1}^N\sum_{\bm i\in\Z^d}
                                              (-\Delta_h)^{1-s}[\bm P^n]_{\bm i}(-\Delta_h)^{-s}[\bm P^n]_{\bm i} = \tau\sum_{n=1}^N\|(-\Delta_h)^{\frac12-s}[\bm P^n]\|_{\ell_h^2(\Z^d)}^2. \label{v-id}
\end{align}
We distinguish four cases.

\noindent\textbf{Case 1:} $s\in (\frac12,1)$. Then $-\tilde s:=\frac{1}{2}-s<0$, and hence the discrete Hardy-Littlewood-Sobolev inequality in  \Cref{eq:discrete HLS} with $q=2$ and $s=\tilde s$ gives
\[
  \|(-\Delta_h)^{\frac 1 2-s} [\bm P^{n}]\|_{\ell^2_h(\Z^d)} \lesssim \| \bm P^{n}\|_{\ell^p_h(\Z^d)}\quad  \textup{with} \quad p=\frac{2d}{d+4s-2}.
\]
Note that $p\in(1,\frac d{2\tilde s})=(1,\frac d{2s-1})$ as required by Lemma \ref{eq:discrete HLS} %
since $d\geq 2$ and and $s\in(\frac12,1)$ (by assumption $d>2s$).
By the decay of the $\ell^\infty_h(\Z^d)$ norm and the compact support of $\bm P$, $\| \bm P^{n}\|_{\ell^p_h(\Z^d)}$ is bounded and we have from \eqref{v-id} that
\begin{align*}
  \int_0^T \int_{\R^d} |\bm v_{h,\tau}(x,t)|^2dx dt \leq C,
\end{align*}
for a constant $C$ depending on $s, \Omega, T$ and $\| \bm P^{0}\|_{\ell^\infty_h(\Z^d)}$ but independent of $h$ and $\tau$.\medskip

\noindent \textbf{Case 2: }$s=\frac12$. The result follows similarly since $\|(-\Delta_h)^{\frac 1 2-s} [\bm P^{n}]\|_{\ell^2_h(\Z^d)}= \| \bm P^{n}\|_{\ell^2_h(\Z^d)}$.\medskip

\noindent\textbf{Case 3:} $s\in(0,\frac12)$ and $1<m<2$.
By \Cref{lem:spectral powers discrete Lap interpolation lemma},
\[
  \|(-\Delta_h)^{\frac12-s}[\bm\Rho^n]\|_{\ell_h^2(\Z^d)}
  \leq\|(-\Delta_h)^{\frac{1-s}{2}}[\bm\Rho^n]\|_{\ell_h^2(\Z^d)}^{\frac{1-2s}{1-s}}
  \|\bm\Rho^n\|_{\ell_h^2(\Z^d)}^{\frac{s}{1-s}}.
\]
Using \eqref{v-id}, stability, H\"older's inequality in time, and \Cref{rem:ControlsofAP}, we obtain
\begin{align*}
  \int_0^T\int_{\R^d}|\bm v_{h,\tau}(x,t)|^2\,dx\,dt
   & \lesssim \tau\sum_{n=1}^N
  \left(\mathcal A_{1-s}^{(h)}(\bm\Rho^n,\bm\Rho^n)\right)^{\frac{1-2s}{1-s}}\leq T^{\frac{s}{1-s}}
  \left(\tau\sum_{n=1}^N\mathcal A_{1-s}^{(h)}(\bm\Rho^n,\bm\Rho^n)\right)^{\frac{1-2s}{1-s}}
  \leq C.
\end{align*}

\noindent\textbf{Case 4:} $s\in(0,\frac12)$ and $2\leq m<\frac{2(1-s)}{1-2s}$.
  Choose $q=\frac{m}{2}+\frac{1-s}{1-2s}$, which satisfies $m<q<\frac{2(1-s)}{1-2s}$. By \Cref{coro:equispace1}\ref{it:equispace-q}, H\"older's inequality, and stability,
\begin{align*}
  \tau\sum_{n=1}^N\|\Rho_{\cdot+\bm k}^n-\Rho^n\|_{\ell_h^2(\Z^d)}^2
   & \leq C\left(\tau\sum_{n=1}^N\|\Rho_{\cdot+\bm k}^n-\Rho^n\|_{\ell_h^q(\Z^d)}^q\right)^{2/q}\leq C\min\{|\bm x_{\bm k}^{(h)}|^{\frac{4(1-s)}q},1\}.
\end{align*}
The representation by weights and \Cref{lem:estweights} imply
\begin{align*}
  \tau\sum_{n=1}^N\|(-\Delta_h)^{\frac12-s}[\bm\Rho^n]\|_{\ell_h^2(\Z^d)}^2
   & = \tau h^d\sum_{n=1}^N\sum_{\bm i\in\Z^d}
  \Rho_{\bm i}^n(-\Delta_h)^{1-2s}[\bm\Rho^n]_{\bm i}                                                \\
   & = \tau h^d\sum_{n=1}^N\sum_{\bm i\in\Z^d}\sum_{\bm k\neq\bm0}
  \omega_{\bm k}^{(1-2s,h)}\Rho_{\bm i}^n\big(\Rho_{\bm i}^n-\Rho_{\bm i+\bm k}^n\big)               \\
   & = \frac{\tau h^d}{2}\sum_{n=1}^N\sum_{\bm i\in\Z^d}\sum_{\bm k\neq\bm0}
  \omega_{\bm k}^{(1-2s,h)}\Big[\Rho_{\bm i}^n\big(\Rho_{\bm i}^n-\Rho_{\bm i+\bm k}^n\big)
                             +\Rho_{\bm i+\bm k}^n\big(\Rho_{\bm i+\bm k}^n-\Rho_{\bm i}^n\big)\Big] \\
   & =\frac12\sum_{\bm k\neq\bm0}\omega_{\bm k}^{(1-2s,h)}
  \tau\sum_{n=1}^N\|\Rho_{\cdot+\bm k}^n-\Rho^n\|_{\ell_h^2(\Z^d)}^2                                 \\
   & \leq C\sum_{\bm k\neq\bm0}
  \frac{h^d\min\{|\bm x_{\bm k}^{(h)}|^{\frac{4(1-s)}q},1\}}{|\bm x_{\bm k}^{(h)}|^{d+2(1-2s)}}\leq C.
\end{align*}
Note that the last bound is uniform in $h$ since near zero we use $\frac{4(1-s)}q>2(1-2s)$, and at infinity we use $1-2s>0$.

Thus, for $s\in[\frac12,1)$ and $m>1$, or for $s\in(0,\frac12)$ and $1<m<\frac{2(1-s)}{1-2s}$, there exist a further subsequence and $\overline{\bm v}\in L^2(\R^d\times(0,T))^d$ such that
\[
  \bm v_{h_j,\tau_j}\rightharpoonup\overline{\bm v}
  \quad\text{in }L^2(\R^d\times(0,T))^d.
\]
To identify the limit, let $\phi\in C_c^\infty(\R^d\times(0,T))$ and $\Phi_{\bm i}^n=\phi(\bm x_{\bm i}^{(h)},t_n)$. Summation by parts and symmetry of $(-\Delta_h)^{-s}$ give
\[
  \tau h^d\sum_{n=1}^N\sum_{\bm i\in\Z^d}v_{\bm i+\frac12\bm e_k}^n\Phi_{\bm i}^n
  =\tau h^d\sum_{n=1}^N\sum_{\bm i\in\Z^d}\Rho_{\bm i}^n
  \frac{(-\Delta_h)^{-s}[\bm\Phi^n]_{\bm i}-(-\Delta_h)^{-s}[\bm\Phi^n]_{\bm i-\bm e_k}}h.
\]
Since $\rho_{h_j,\tau_j}\to \rho$ in $L^1(\Omega\times(0,T))$ and we use \Cref{lem:consisFraGra}, to show that the this converges to
$\int_0^T\int_{\R^d}\rho(x,t)\,\partial_{x_k}(-\Delta)^{-s}\phi(x,t)\,{dx\,dt}$.
Thus $\overline{\bm v}=-\nabla(-\Delta)^{-s}\rho$ in the sense of distributions. From here, by weak-strong convergence of the products of the upwind mobilities and the corresponding velocity components and uniqueness of limits
(see also \cite{GC-fv-saturation}) we get that $\overline{\bm F}=-\rho^{m-1}\nabla(-\Delta)^{-s}\rho$ and the proof is completed.

\medskip
\noindent\textbf{Identification by duality: $s\in(0,\frac12)$ and $m\geq\frac{2(1-s)}{1-2s}$.}
Taking $p=m-1>1$ in \Cref{coro:Sobolev-type estimate2}\ref{it:sob-Lp} gives the discrete Sobolev estimate for the mobility
\begin{equation}\label{eq:mobility Sobolev}
  \tau\sum_{n=1}^N
  \mathcal A_{1-s}^{(h)}((\bm\Rho^n)^{m-1},(\bm\Rho^n)^{m-1})\leq C.
\end{equation}
For $x\in Q_{\bm i}^{(h)}$ and $y\in Q_{\bm j}^{(h)}$ we have
$|\bm x_{\bm i}-\bm x_{\bm j}|\leq |x-y|+\sqrt d\,h$. Hence, for $\bm i\neq\bm j$, the lower bound on the weights in \Cref{lem:estweights} gives
\[
  \frac{1}{(|x-y|+\sqrt d\,h)^{d+2(1-s)}}
  \leq \frac{1}{|\bm x_{\bm i}-\bm x_{\bm j}|^{d+2(1-s)}}
  \leq C h^{-d}\omega_{\bm i-\bm j}^{(1-s,h)}.
\]
For $t\in (t_{n-1},t_n]$ and $x\in Q_{\bm i}^{(h)}$, we have $\mob(\rho_{h,\tau}(x,t))=\mob(\Rho_{\bm i}^n)$, with $\Rho_{\bm i}^n=0$ outside $\mathcal I_h$.
  The numerator below is constant on each cell pair and vanishes when $\bm i=\bm j$. For $\bm i\neq\bm j$, the factor $h^{-d}$ in the kernel bound combines with the volume $h^{2d}$ of the cell pair to give $h^d$. Summing over the cell pairs and time intervals, we obtain
\begin{align*}
  \int_0^T\iint_{\R^d\times\R^d}
  \frac{|\mob(\rho_{h,\tau}(x,t))-\mob(\rho_{h,\tau}(y,t))|^2}
  {(|x-y|+\sqrt d\,h)^{d+2(1-s)}}\,dx\,dy\,dt & \leq C\tau \sum_{n=1}^N h^d
  \sum_{\bm i\neq\bm j}
  |\mob(\Rho_{\bm i}^n)-\mob(\Rho_{\bm j}^n)|^2\,\omega_{\bm i-\bm j}^{(1-s,h)}         \\
                                                               & \leq C\tau\sum_{n=1}^N
  \mathcal A_{1-s}^{(h)}((\bm\Rho^n)^{m-1},(\bm\Rho^n)^{m-1})\leq C .
\end{align*}
By strong convergence of the density, we may take a further subsequence converging to $\rho$ almost everywhere in space and time. By Fubini's theorem, for almost every $(x,y,t)$ with $x\neq y$ the two mobility values in the numerator converge to $\rho(x,t)^{m-1}$ and $\rho(y,t)^{m-1}$, respectively. Fatou's lemma therefore gives
\[
  \int_0^T\iint_{\R^d\times\R^d}
  \frac{|\rho(x,t)^{m-1}-\rho(y,t)^{m-1}|^2}{|x-y|^{d+2(1-s)}}\,dx\,dy\,dt
  \leq C .
\]
This bounds the squared Gagliardo seminorm in space integrated over time. The maximum bound and bounded support also give $\rho^{m-1}\in L^2(\R^d\times(0,T))$. Together these estimates yield $\rho^{m-1}\in L^2(0,T;H^{1-s}(\R^d))$.
  Since $1-2s<1-s$, this gives the regularity for $\rho^{m-1}$ required in \Cref{def:weak solution transposed}.

  The same discrete estimate \eqref{eq:mobility Sobolev} controls the difference $F_{\bm i+\frac12\bm e_k}^n-\mob(\Rho_{\bm i}^n)v_{\bm i+\frac12\bm e_k}^n$.
Fix $k\in\{1,\ldots,d\}$.  Indeed, all terms in the sum defining $\mathcal A_{1-s}^{(h)}$ are nonnegative. Keeping only $\bm j=\bm i\pm\bm e_k$ gives
\begin{align*}
  \mathcal A_{1-s}^{(h)}(\mob(\bm\Rho^n),\mob(\bm\Rho^n))
   & \geq \frac{h^d}{2}\sum_{\bm i\in\Z^d}\sum_{\bm j=\bm i\pm\bm e_k}
  \big|\mob(\Rho_{\bm j}^n)-\mob(\Rho_{\bm i}^n)\big|^2\omega_{\bm i-\bm j}^{(1-s,h)} \\
   & =\omega_{\bm e_k}^{(1-s,h)}
  \|\mob(\Rho_{\cdot+\bm e_k}^n)-\mob(\Rho^n)\|_{\ell_h^2(\Z^d)}^2.
\end{align*}
By \Cref{lem:estweights},
$\omega_{\bm e_k}^{(1-s,h)}=h^{-2(1-s)}\omega_{\bm e_k}^{(1-s,1)}$ with $\omega_{\bm e_k}^{(1-s,1)}>0$. Thus, we obtain from \eqref{eq:mobility Sobolev}
\begin{equation}\label{eq:mobility one cell}
  \tau\sum_{n=1}^N\|\mob(\Rho_{\cdot+\bm e_k}^n)-\mob(\Rho^n)\|_{\ell_h^2(\Z^d)}^2
  \leq Ch^{2(1-s)}\tau\sum_{n=1}^N
  \mathcal A_{1-s}^{(h)}((\bm\Rho^n)^{m-1},(\bm\Rho^n)^{m-1})
  \leq Ch^{2(1-s)}.
\end{equation}
For the velocity, the symbol of $-\Delta_h$ is bounded above by $4d/h^2$. Since $1-2s>0$, \eqref{v-id} and stability in $\ell_h^2(\Z^d)$ give
\begin{equation}\label{eq:velocity inverse bound}
  \begin{aligned}
    \tau h^d\sum_{n=1}^N\sum_{\bm i\in\Z^d}\sum_{k=1}^d|v_{\bm i+\frac12\bm e_k}^n|^2
     & =\tau\sum_{n=1}^N\|(-\Delta_h)^{\frac12-s}[\bm\Rho^n]\|_{\ell_h^2(\Z^d)}^2 \\
     & \leq \left(\frac{4d}{h^2}\right)^{1-2s}
    \tau\sum_{n=1}^N\|\bm\Rho^n\|_{\ell_h^2(\Z^d)}^2
    \leq Ch^{-2(1-2s)}.
  \end{aligned}
\end{equation}
Since $F_{\bm i+\frac12\bm e_k}^n-\mob(\Rho_{\bm i}^n)v_{\bm i+\frac12\bm e_k}^n
  =\big(\mob(\Rho_{\bm i+\bm e_k}^n)-\mob(\Rho_{\bm i}^n)\big)
  (v_{\bm i+\frac12\bm e_k}^n)_-$,
Cauchy--Schwarz, \eqref{eq:mobility one cell} and \eqref{eq:velocity inverse bound} yield
\begin{equation}\label{eq:upwind error transposition}
  \tau h^d\sum_{n=1}^N\sum_{\bm i\in\Z^d}\sum_{k=1}^d
  \left|F_{\bm i+\frac12\bm e_k}^n-\mob(\Rho_{\bm i}^n)v_{\bm i+\frac12\bm e_k}^n\right|
  \leq Ch^{1-s}h^{-(1-2s)}=Ch^s\stackrel{h\to0}{\longrightarrow}0.
\end{equation}

By \eqref{eq:upwind error transposition}, the flux has the same limit against smooth test functions as the product of the cell mobility and the discrete velocity. We identify this product by adapting the duality argument of \cite[Section 4.5.2 and Appendix 7.3]{stan2019ExistenceWeakSolutions}.
Let now $\bm\phi\in C_c^\infty(\Omega\times(0,T))^d$ and $\bm\Phi_{\bm i}^n=\bm\phi(\bm x_{\bm i},t_n)$.
  For the first equality below, substitute $v_{\bm i+\frac12\bm e_k}^n=-(\xi_{\bm i+\bm e_k}^n-\xi_{\bm i}^n)/h$ and set $\bm j=\bm i+\bm e_k$ in the term containing $\xi_{\bm i+\bm e_k}^n$.
\begin{align}\label{eq:discrete transposed flux}
  \tau h^d\sum_{n=1}^N\sum_{\bm i\in\Z^d}\sum_{k=1}^d
   & \mob(\Rho_{\bm i}^n)v_{\bm i+\frac12\bm e_k}^n\Phi_{k,\bm i}^n\nonumber =\tau h^d\sum_{n=1}^N\sum_{\bm j\in\Z^d}\xi_{\bm j}^n
  \sum_{k=1}^d\frac{\mob(\Rho_{\bm j}^n)\Phi_{k,\bm j}^n-
                \mob(\Rho_{\bm j-\bm e_k}^n)\Phi_{k,\bm j-\bm e_k}^n}{h}\nonumber                                                             \\
   & \qquad=\tau h^d\sum_{n=1}^N\sum_{\bm i\in\Z^d}\Rho_{\bm i}^n
                                                                  (-\Delta_h)^{-s}\left[
                                                                                    \sum_{k=1}^d\frac{\mob(\Rho_{\cdot}^n)\Phi_{k,\cdot}^n-
                                                                                      \mob(\Rho_{\cdot-\bm e_k}^n)\Phi_{k,\cdot-\bm e_k}^n}{h}
                                                                                    \right]_{\bm i}.
\end{align}
Let $\lambda_h$ be the Fourier symbol of $-\Delta_h$. Since $0<1-2s<1-s$, we have $\lambda_h^{1-2s}\leq 1+\lambda_h^{1-s}$. The term $1$ bounds the contribution at frequencies where $\lambda_h\leq1$ and gives the squared $\ell_h^2(\Z^d)$ norm of $\bm Q_k$ by Plancherel. The Fourier multipliers then give, for any sequences $\bm Q_k$,
\begin{align*}
  \left\|(-\Delta_h)^{-s}\left[\sum_{k=1}^d\frac{Q_{k,\cdot}-Q_{k,\cdot-\bm e_k}}h\right]\right\|_{\ell_h^2(\Z^d)}^2
   & \leq\sum_{k=1}^d\|(-\Delta_h)^{\frac12-s}[\bm Q_k]\|_{\ell_h^2(\Z^d)}^2       \\
   & \leq C\sum_{k=1}^d\left(\|\bm Q_k\|_{\ell_h^2(\Z^d)}^2+
       \|(-\Delta_h)^{\frac{1-s}{2}}[\bm Q_k]\|_{\ell_h^2(\Z^d)}^2\right) \\
   & = C\sum_{k=1}^d\left(\|\bm Q_k\|_{\ell_h^2(\Z^d)}^2+
  \mathcal A_{1-s}^{(h)}(\bm Q_k,\bm Q_k)\right).
\end{align*}
At each time level $n$, apply the Fourier estimate with $Q_{k,\bm i}=\mob(\Rho_{\bm i}^n)\Phi_{k,\bm i}^n$. The representation by weights gives
\[
  \mathcal A_{1-s}^{(h)}(\mob(\bm\Rho^n)\Phi_k^n,\mob(\bm\Rho^n)\Phi_k^n)
    \leq C_{\bm\phi}\left(\mathcal A_{1-s}^{(h)}(\mob(\bm\Rho^n),\mob(\bm\Rho^n))
    +\|\mob(\bm\Rho^n)\|_{\ell_h^2(\Z^d)}^2\right).
\]
To see this, expand the difference of a product and use
$|\Phi_{k,\bm i}^n-\Phi_{k,\bm j}^n|\leq C_{\bm\phi}\min\{|\bm x_{\bm i}-\bm x_{\bm j}|,1\}$; the corresponding weighted sum is uniformly bounded by \Cref{lem:estweights}.
The $\ell_h^2(\Z^d)$ norm of $\mob(\bm\Rho^n)\Phi_k^n$ is also controlled by that of $\mob(\bm\Rho^n)$ since $\bm\phi$ is bounded. Multiplying the estimates by $\tau$ and summing over $n$, the uniform bound follows from \eqref{eq:mobility Sobolev} and stability.

For the fixed vector test function $\bm\phi$, set
\[
  G_{\bm i}^n\coloneqq(-\Delta_h)^{-s}\left[
    \sum_{k=1}^d\frac{\mob(\Rho_{\cdot}^n)\Phi_{k,\cdot}^n-
      \mob(\Rho_{\cdot-\bm e_k}^n)\Phi_{k,\cdot-\bm e_k}^n}{h}
    \right]_{\bm i}.
\]
Set $G_{h,\tau}(x,t)=G_{\bm i}^n$ on $Q_{\bm i}^{(h)}\times(t_{n-1},t_n]$, for $\bm i\in\Z^d$ and $1\leq n\leq N$. Each such space-time cell has measure $\tau h^d$, so the preceding estimate gives
\[
  \|G_{h,\tau}\|_{L^2(\R^d\times(0,T))}^2
  =\tau h^d\sum_{n=1}^N\sum_{\bm i\in\Z^d}|G_{\bm i}^n|^2\leq C_{\bm\phi}.
\]
Along a further subsequence of the one for which $\rho_{h,\tau}\to\rho$, we therefore have $G_{h,\tau}\rightharpoonup G$ in $L^2(\R^d\times(0,T))$.

Take a scalar test function $\psi\in C_c^\infty(\R^d\times(0,T))$ and set $\Psi_{\bm i}^n=\psi(\bm x_{\bm i},t_n)$. Its piecewise constant interpolation on the whole lattice converges strongly to $\psi$ in $L^2$, by smoothness and compact support. Along the subsequence defining $G$, the sum $\tau h^d\sum_{n,\bm i}G_{\bm i}^n\Psi_{\bm i}^n$ therefore converges to $\int_0^T\int_{\R^d}G(x,t)\psi(x,t)\,dx\,dt$.  Summation by parts gives
\[
  \tau h^d\sum_{n=1}^N\sum_{\bm i\in\Z^d}G_{\bm i}^n\Psi_{\bm i}^n
  =-\tau h^d\sum_{n=1}^N\sum_{\bm i\in\Z^d}\sum_{k=1}^d
  \mob(\Rho_{\bm i}^n)\Phi_{k,\bm i}^n
  \frac{(-\Delta_h)^{-s}[\bm\Psi^n]_{\bm i+\bm e_k}
    -(-\Delta_h)^{-s}[\bm\Psi^n]_{\bm i}}{h}.
\]
By \Cref{lem:consisFraGra}, the quotient converges uniformly to $\partial_{x_k}(-\Delta)^{-s}\psi$. The strong $L^1$ convergence of the interpolated products $\mob(\Rho_{\bm i}^n)\Phi_{k,\bm i}^n$ to $\rho^{m-1}\phi_k$ then gives
\begin{align*}
  \int_0^T\int_{\R^d}G(x,t)\psi(x,t)\,dx\,dt
   & =-\int_0^T\int_{\R^d}\rho(x,t)^{m-1}\bm\phi(x,t)\cdot\nabla(-\Delta)^{-s}\psi(x,t)\,dx\,dt
\end{align*}
This identifies every weak limit. Hence $G_{h,\tau}\rightharpoonup\nabla\cdot(-\Delta)^{-s}(\rho^{m-1}\bm\phi)$ in $L^2(\R^d\times(0,T))$.
Since $\rho_{h,\tau}\to\rho$ strongly in $L^2(\R^d\times(0,T))$, weak--strong convergence in \eqref{eq:discrete transposed flux}, followed by \eqref{eq:upwind error transposition}, gives
\[
  \int_0^T\int_\Omega\overline{\bm F}(x,t)\cdot\bm\phi(x,t)\,dx\,dt
  =\int_0^T\int_{\R^d}\rho(x,t)\,\nabla\cdot(-\Delta)^{-s}(\rho^{m-1}\bm\phi)(x,t)\,dx\,dt.
\]
This is \eqref{eq:transposed flux}. The previously obtained limit equation and the $L^2$ bound on $\overline{\bm F}$ complete the proof of \Cref{thm:conv2} in the sense of \Cref{def:weak solution transposed}.

\section{Numerical experiments}\label{sec:numerics}
In this section we discuss some details of the implementation of our scheme, and present several numerical experiments that show the performance of the scheme from both a qualitative and a quantitative point of view.
The source code used to generate the numerical results is publicly available
in the GitHub repository \cite{FVPMEnonlocalpressure.jl}.

The first challenge is to compute the weights $\omega_{\bm k}^{(-s,h)}$ corresponding to the discretization of the inverse fractional Laplacian $(-\Delta_h)^{-s}$.
These computations are implemented in the GitHub repository \cite{DiscreteLaplacianPowers.jl}  along with
some lecture notes about properties of these weights and how to compute them  efficiently.
The computation of the convolution defining $\bm \xi$ is performed efficiently using FFT, implemented in the \texttt{FFTW.jl} library.
In order to solve the non-linear non-differentiable  (upwinding introduces positive and negative part functions)  implicit scheme  in a fast and reliable way, we have used the derivative-free \texttt{SimpleDFSane} method (see \cite{LaCruzMartinezRaydan2006}) in the \texttt{NonlinearSolve.jl} library.

\subsection{Convergence  tests%
}\label{sec:ex1}

\begin{figure}[hbt!]
  \centering
  \begin{subfigure}[t]{0.45\textwidth}
    \centering
    \includegraphics[width=\textwidth]{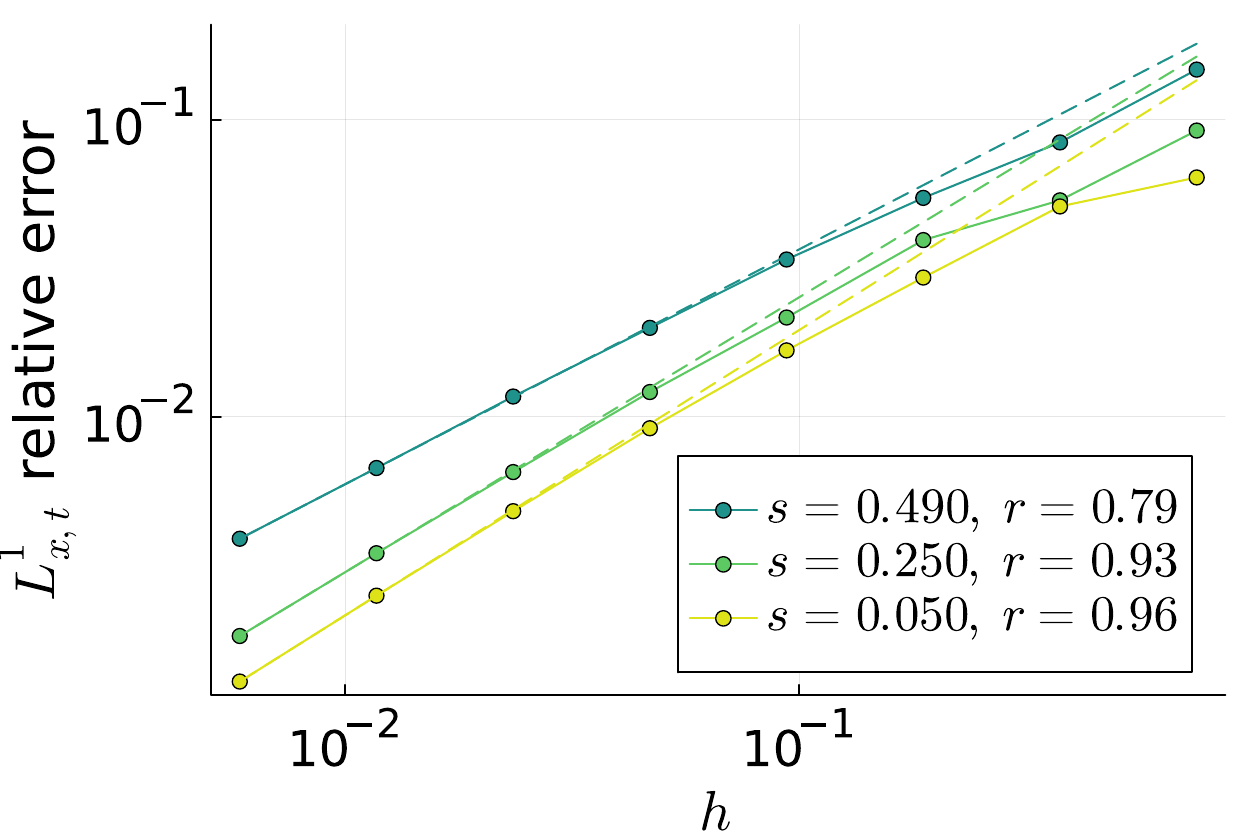}

    \includegraphics[width=\textwidth]{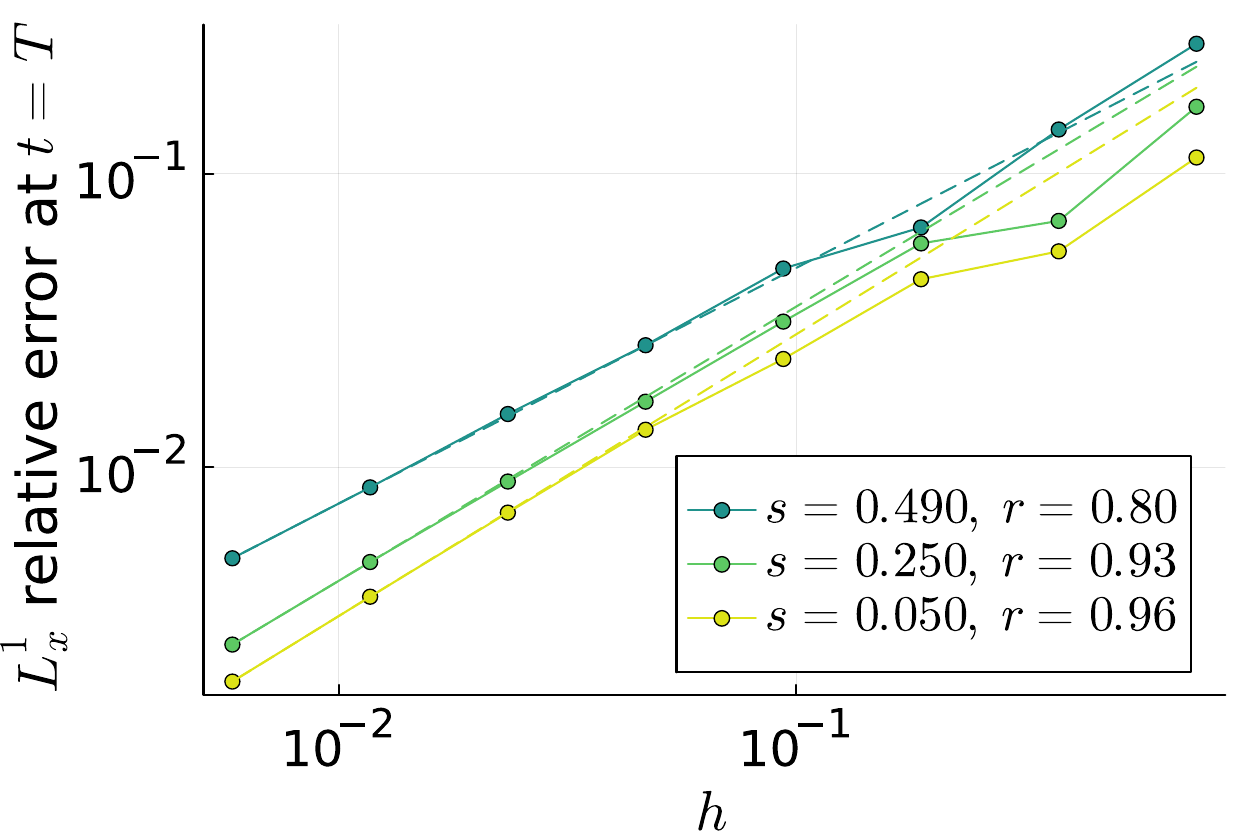}
    \caption{$d = 1$, $\Omega=(-3.0, 3.0)$, $\tau = 5.86\cdot 10^{-4}$}
  \end{subfigure}
  \hfill
  \begin{subfigure}[t]{0.45\textwidth}
    \centering
    \includegraphics[width=\textwidth]{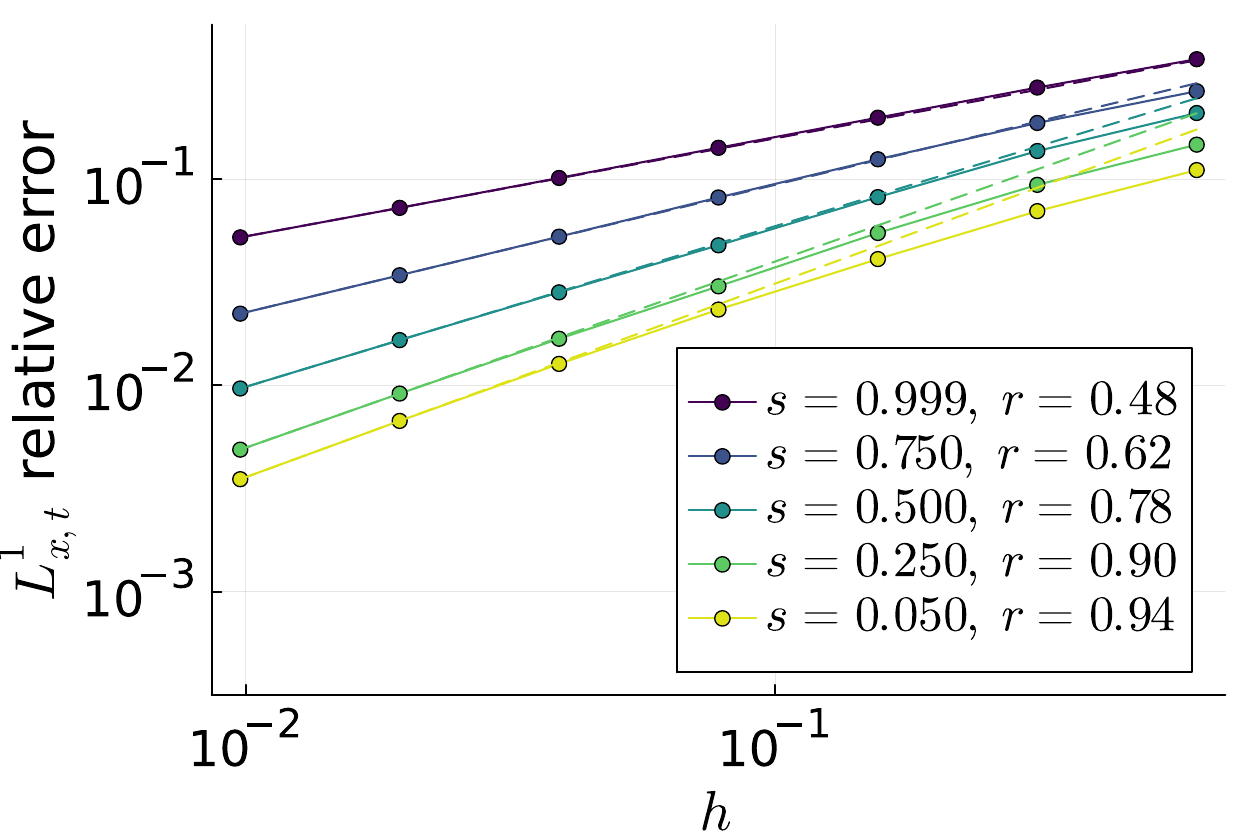}

    \includegraphics[width=\textwidth]{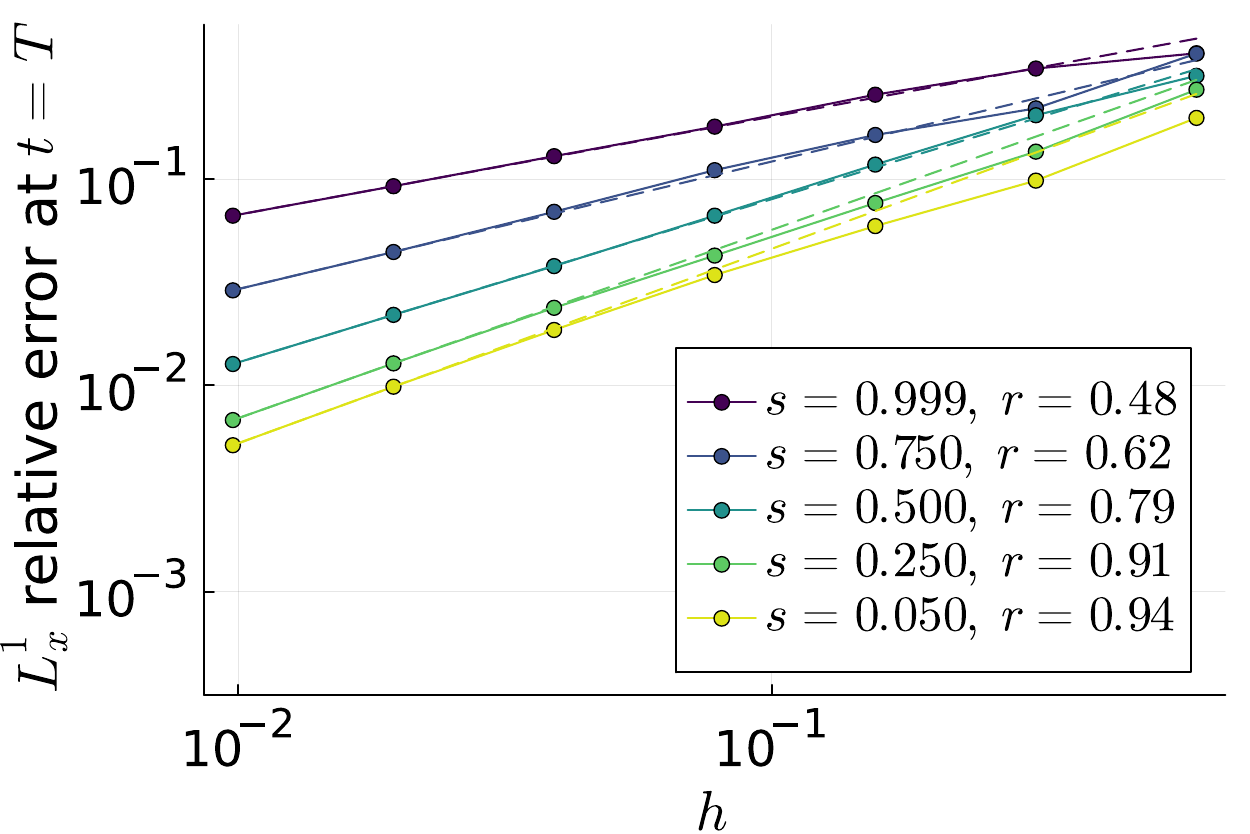}
    \caption{$d = 2$, $\Omega=(-2.5, 2.5)^2$, $\tau = 9.77\cdot 10^{-4}$}
  \end{subfigure}

  \caption{Convergence  plots for  \Cref{sec:ex1}: $m = 2$, $T = 1$, and $\rho_0(x) = U_1(x,1)$. %
    Dashed lines show $\textup{Error}(h)=C h^r$ where the rate $r$ is given by the text in the plots.}

  \label{fig:convergence}
\end{figure}

We check the convergence of scheme in $d=1$ and $d=2$ and provide convergence plots in \Cref{fig:convergence} for the case $m=2$.
We compare the numerical solution to  the %
explicit self-similar solution constructed in \cite{bilerNonlocalPorousMedium2015} for $s \in (0,1)$,
\begin{gather}
  \label{eq:Barenblatt m=2}
  U_R(x,t) = t^{-\lambda d} \Phi_R(x t^{-\lambda}), \qquad \lambda = \frac{1}{d + 2(1-s) }
  , \qquad
  \Phi_R(y) =  k_{s,d} (R^2 - |y|^2)_+^{1-s}.
\end{gather}
The constant is provided in \cite{bilerNonlocalPorousMedium2015} in $\mathbb R^d$ but it is not relevant for us.
The mass can be adjusted by moving $R$.
For our numerical experiments we use
$\rho_0(x) = U_1(x, 1)$  which means  that
the exact solution is $\rho (x,t) = U_1(x, t + 1)$.
Since these functions are compactly supported, they are exact solutions of our problem with $0$ Dirichlet condition if $\supp \rho_t \subset \Omega$.

Note that the rate of convergence gets worse as $s \to 1$.
This is natural since %
the self-similar solution \eqref{eq:Barenblatt m=2}  then converges to  %
a characteristic function.
This ``degeneration'' of the self-similar solutions is also known for $s = 1$ if $m \ge 2$: see \cite{SerfatyVazquez2014} for $m=2$ and \cite{CarrilloGomezCastroVazquez2022ANONA} for $m > 2$.
For $m \in (1,2)$ and $s = 1$ the self-similar solution has a smooth explicit profile that is not compactly supported  \cite{CarrilloGomezCastroVazquez2022AIHP}.

\subsection{Failure of the comparison principle}\label{sec:failure}

\begin{figure}[hbt!]
  \centering
  \begin{subfigure}{0.49\textwidth}
    \centering
    \includegraphics[width=\textwidth]{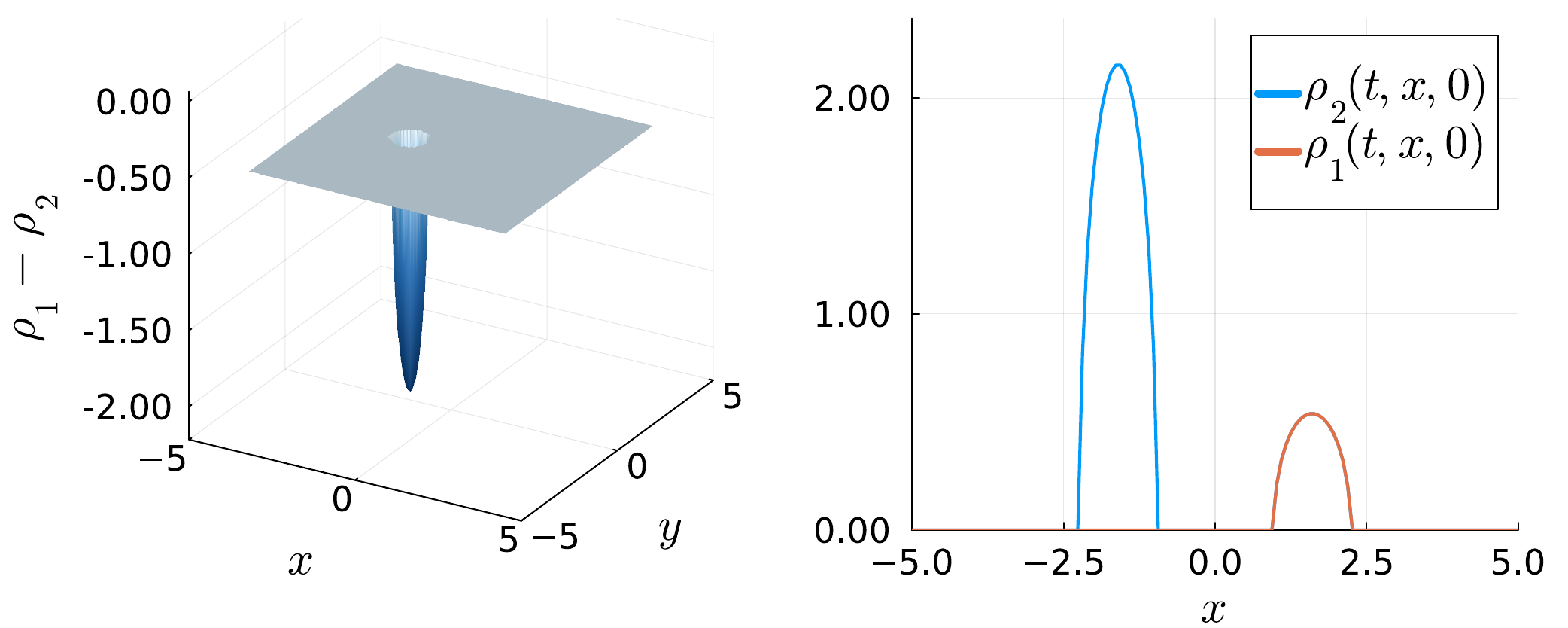}
    \caption{$t=0.0$}
  \end{subfigure}
  \hfill
  \begin{subfigure}{0.49\textwidth}
    \centering
    \includegraphics[width=\textwidth]{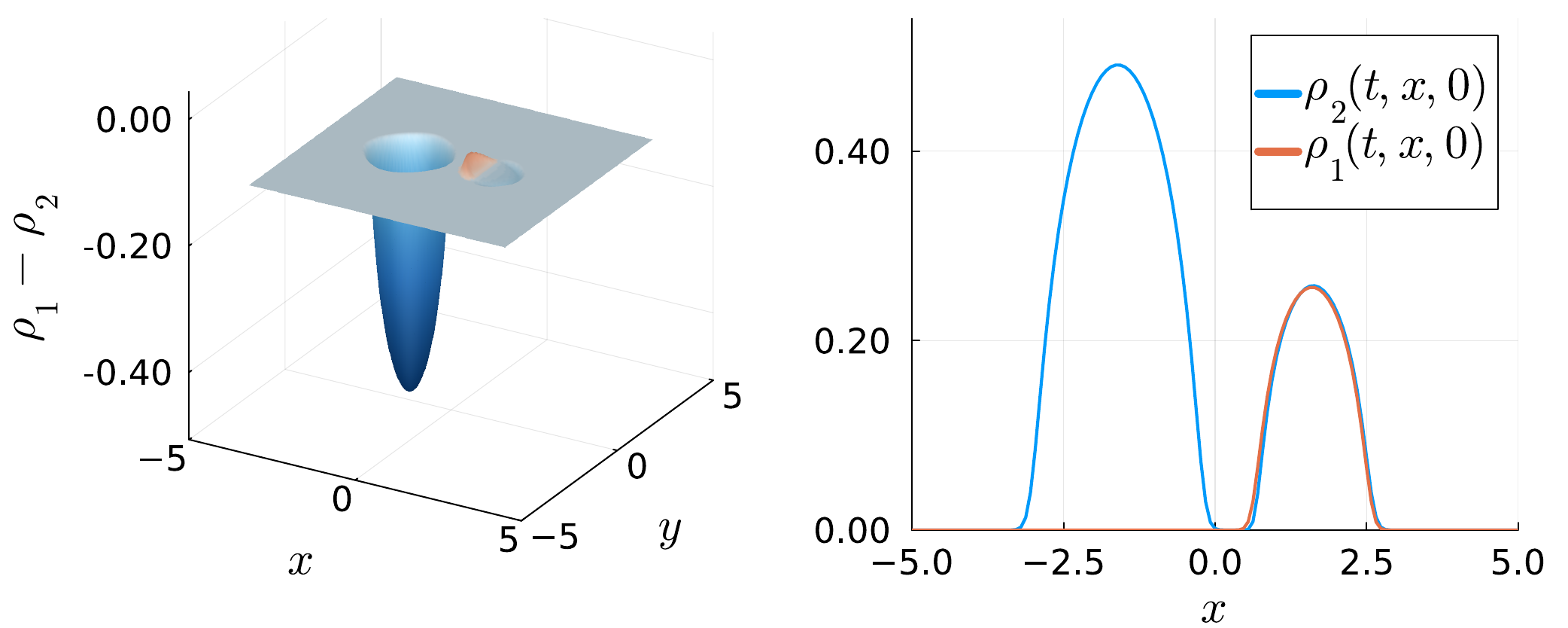}
    \caption{$t=1.0$}
  \end{subfigure}

  \begin{subfigure}{0.49\textwidth}
    \centering
    \includegraphics[width=\textwidth]{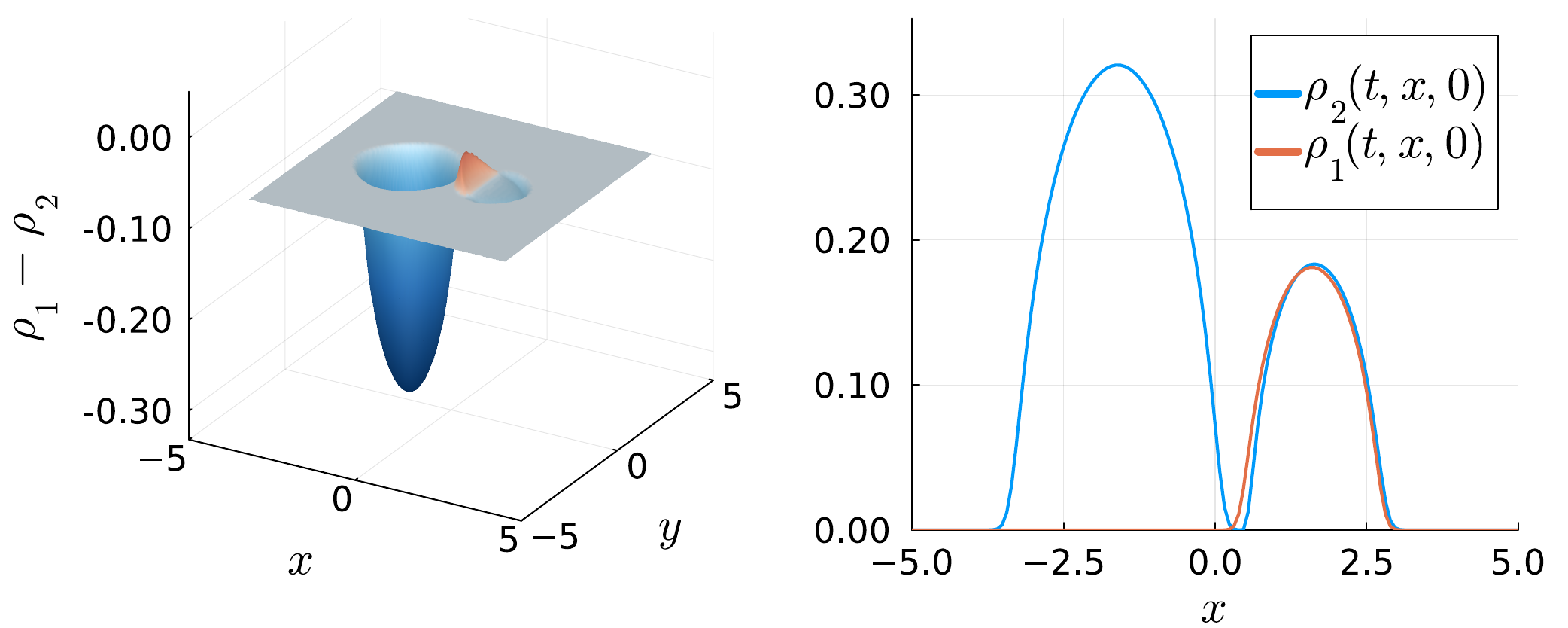}
    \caption{$t=2.0$}
  \end{subfigure}
  \hfill
  \begin{subfigure}{0.49\textwidth}
    \centering
    \includegraphics[width=\textwidth]{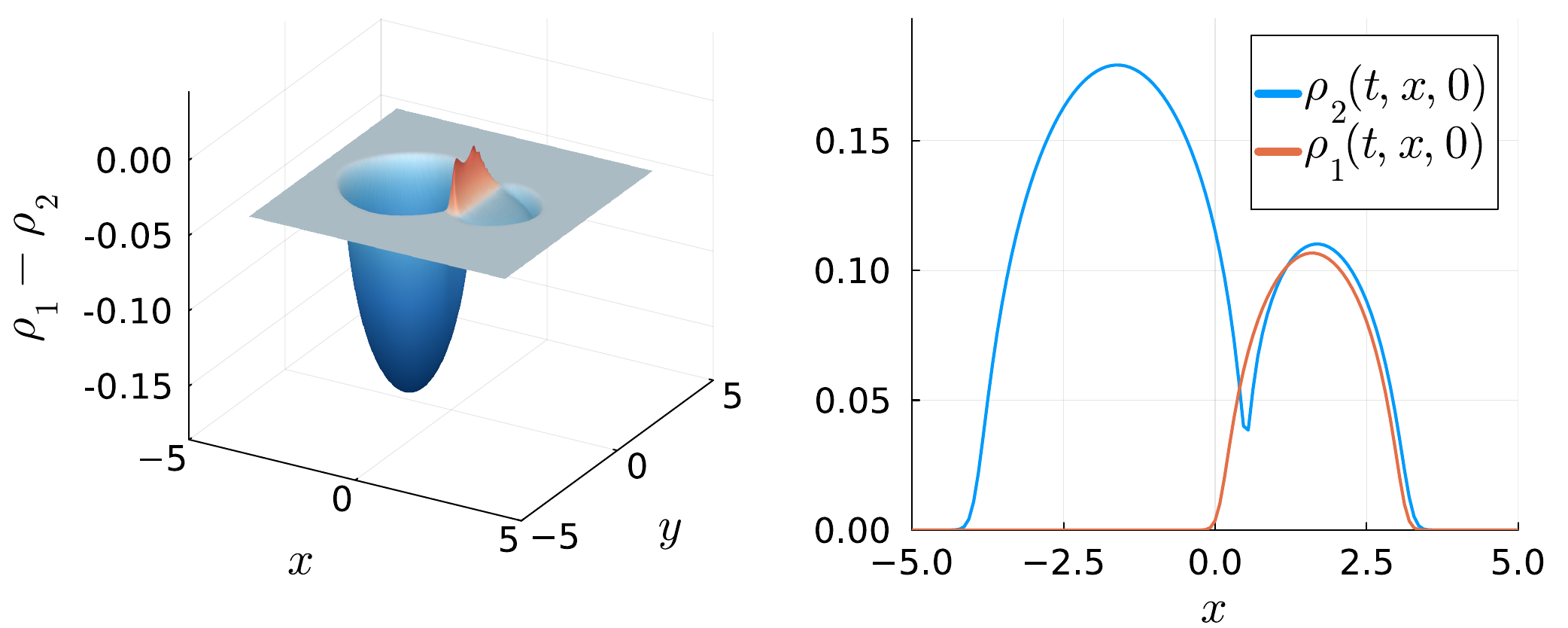}
    \caption{$t=5.0$}
  \end{subfigure}

  \caption{Failure of the comparison principle in a $d=2$ simulation in  \Cref{sec:failure}.\\ Parameters:  \protect\input{figures/no-comparison.tex}.}
  \label{fig:no comparison}
\end{figure}

It is well known that \eqref{eq:pme} does not satisfy a comparison principle; see \cite{CaffarelliVazquez2011}.
We reproduce the classical counterexample  in two dimensions,  in the spirit of the one-dimensional experiment in \cite{delteso2023ConvergentFiniteDifferencequadrature}.
Let $m=2$, $U_R$ be the self-similar solution \eqref{eq:Barenblatt m=2}, and $\bm e_1 = (1,0)$, and $t_0 = \frac12$.
We take ordered initial data,
\[
  \rho_0^{(1)}(x) = U_R(x - 2R\bm e_1, t_0),
  \qquad
  \rho_0^{(2)}(x) = U_R(x - 2R\bm e_1, t_0) + 4\, U_R(x + 2R\bm e_1, t_0),
\]
where $\rho_0^{(1)} \le \rho_0^{(2)}$.
Since $\supp U_R(\cdot, t_0) = \overline{B_{R t_0^{\lambda}}}$ with $R t_0^\lambda < R$, the two bumps in $\rho_0^{(2)}$ have disjoint supports,  and initially the small bump of $\rho^{(2)}$ coincide with single bump of $\rho^{(1)}$.
In \Cref{fig:no comparison} we see that the corresponding numerical solutions $\rho^{(1)}$ and $\rho^{(2)}$ overlap as time evolves: In $\rho^{(2)}$, the nonlocal pressure generated by the larger bump pushes the mass of the smaller bump of to the right so  it no longer coincides with the small bump of $\rho^{(1)}$  and the solutions $\rho^{(1)}$ and $\rho^{(2)}$ are no longer ordered.

\subsection{Long time asymptotics}\label{sec:long}

\begin{figure}[hbt!]
  \centering
  \begin{subfigure}{0.3\textwidth}
    \centering
    \includegraphics[width=\textwidth]{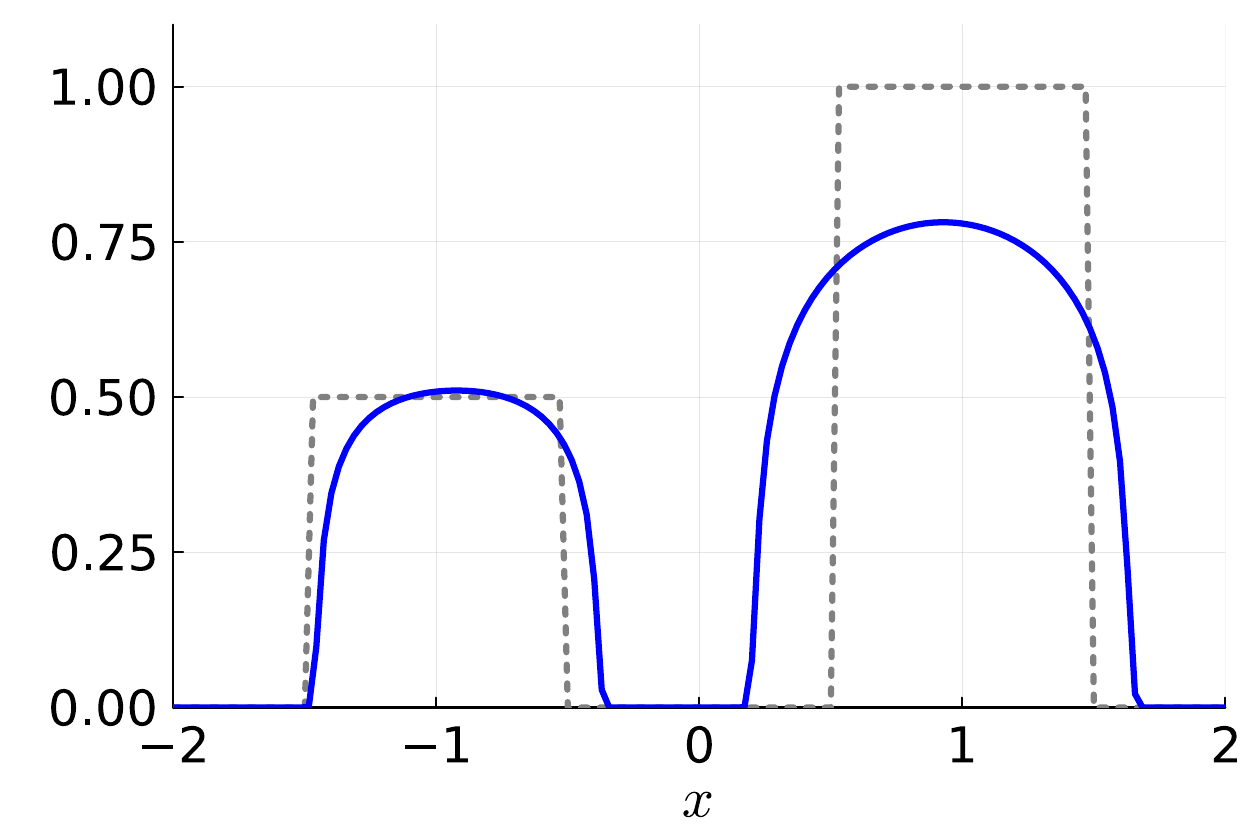}
    \caption{$t=0.5$}
  \end{subfigure}
  \hfill
  \begin{subfigure}{0.3\textwidth}
    \centering
    \includegraphics[width=\textwidth]{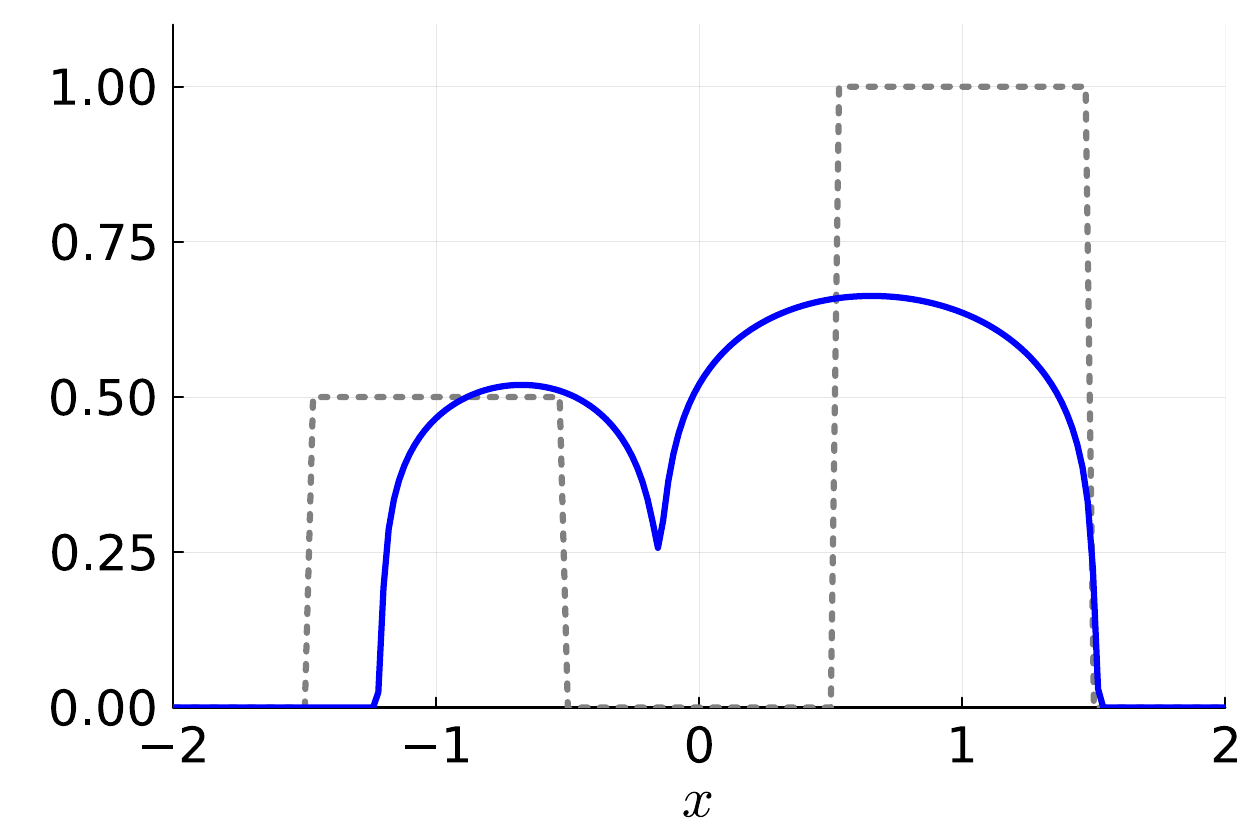}
    \caption{$t=7$}
  \end{subfigure}
  \hfill
  \begin{subfigure}{0.3\textwidth}
    \centering
    \includegraphics[width=\textwidth]{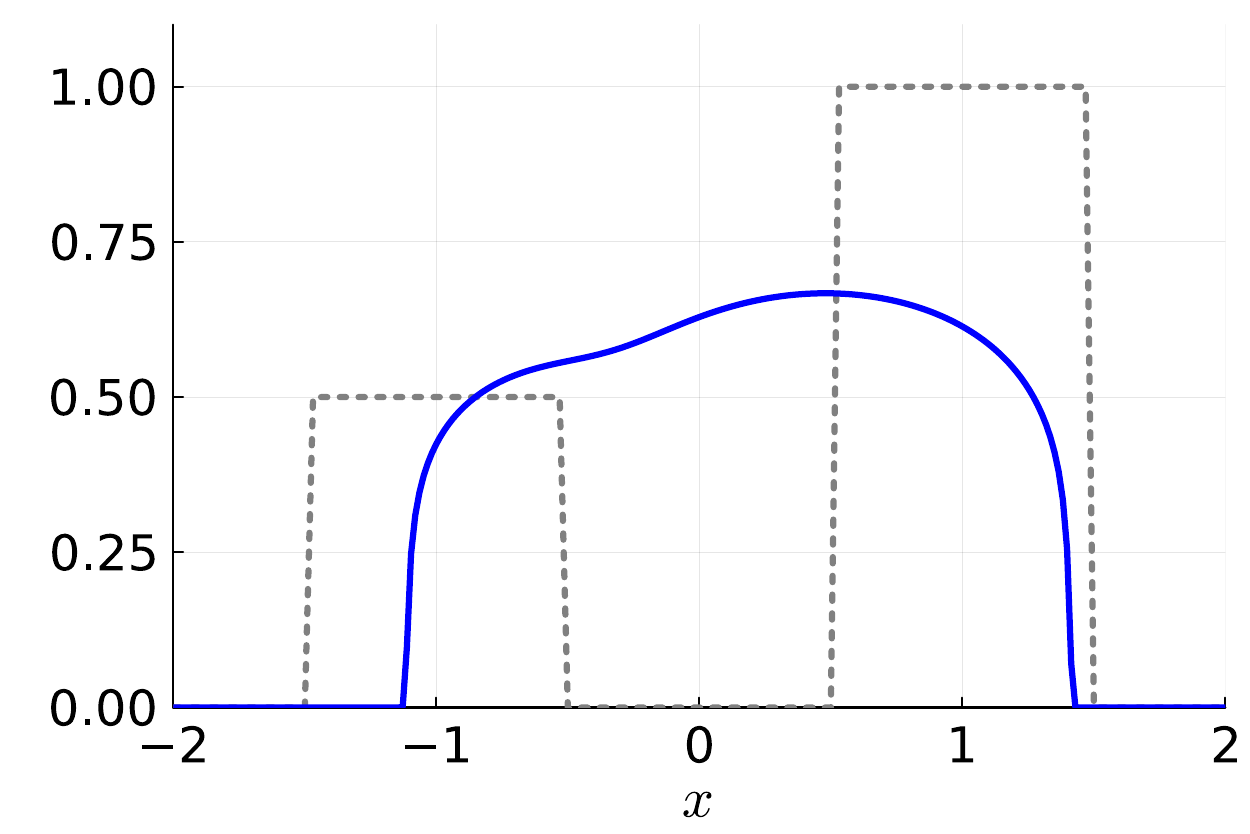}
    \caption{$t=20$}
  \end{subfigure}

  \begin{subfigure}{0.3\textwidth}
    \centering
    \includegraphics[width=\textwidth]{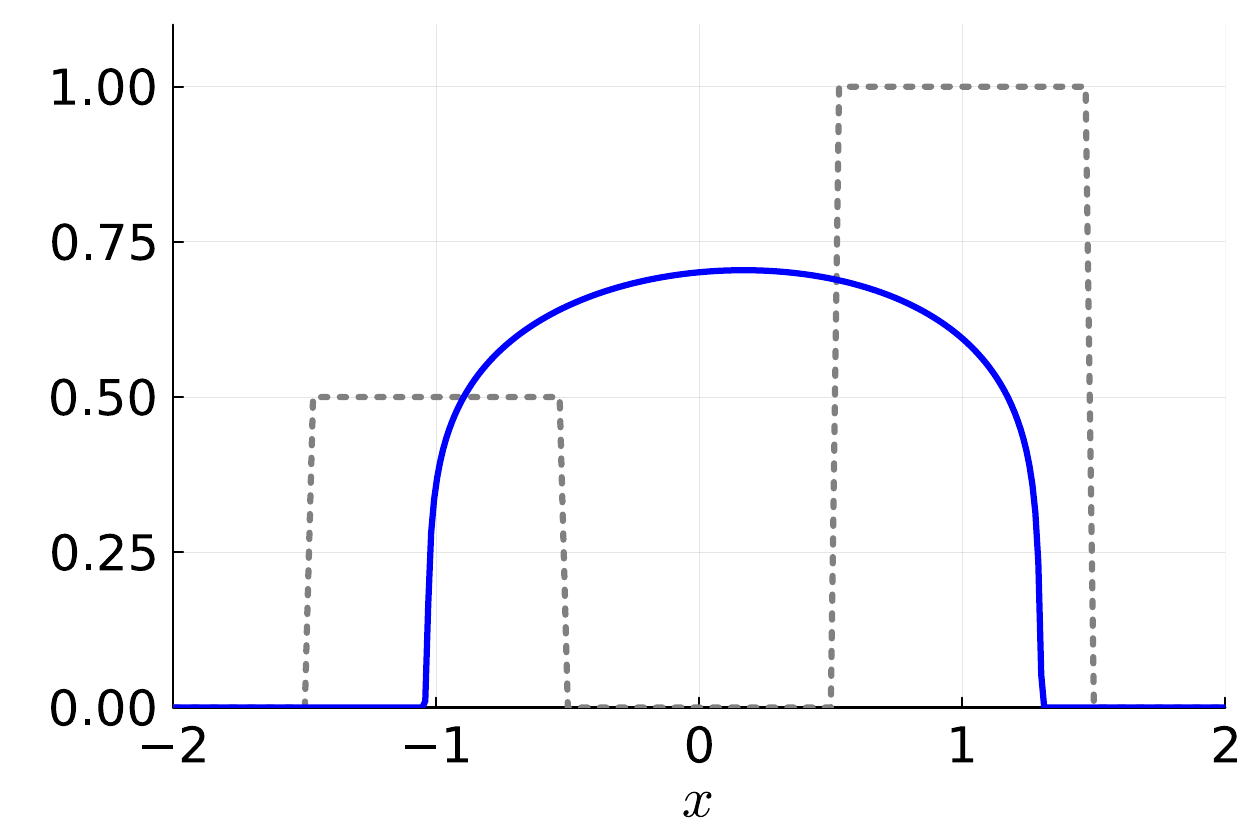}
    \caption{$t=100$}
  \end{subfigure}
  \hfill
  \begin{subfigure}{0.3\textwidth}
    \centering
    \includegraphics[width=\textwidth]{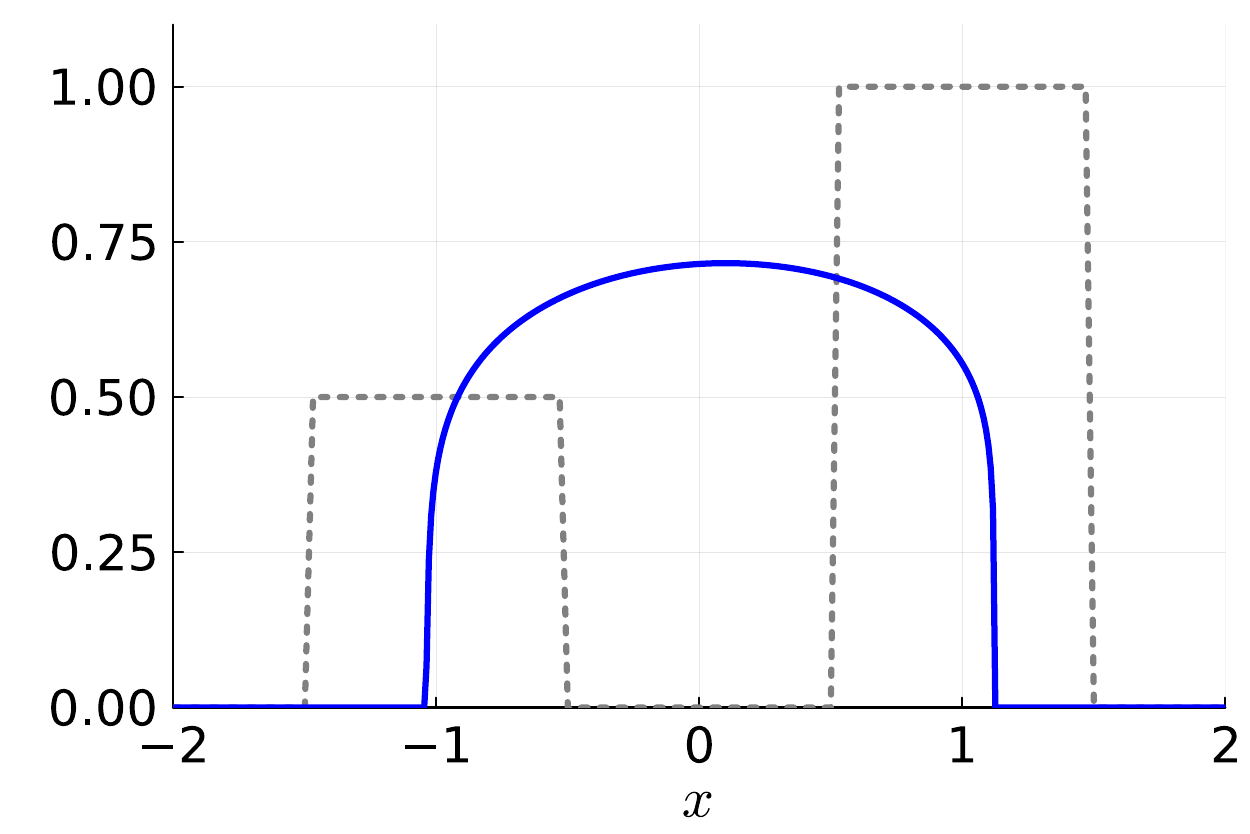}
    \caption{$t=300$}
  \end{subfigure}
  \hfill
  \begin{subfigure}{0.3\textwidth}
    \centering
    \includegraphics[width=\textwidth]{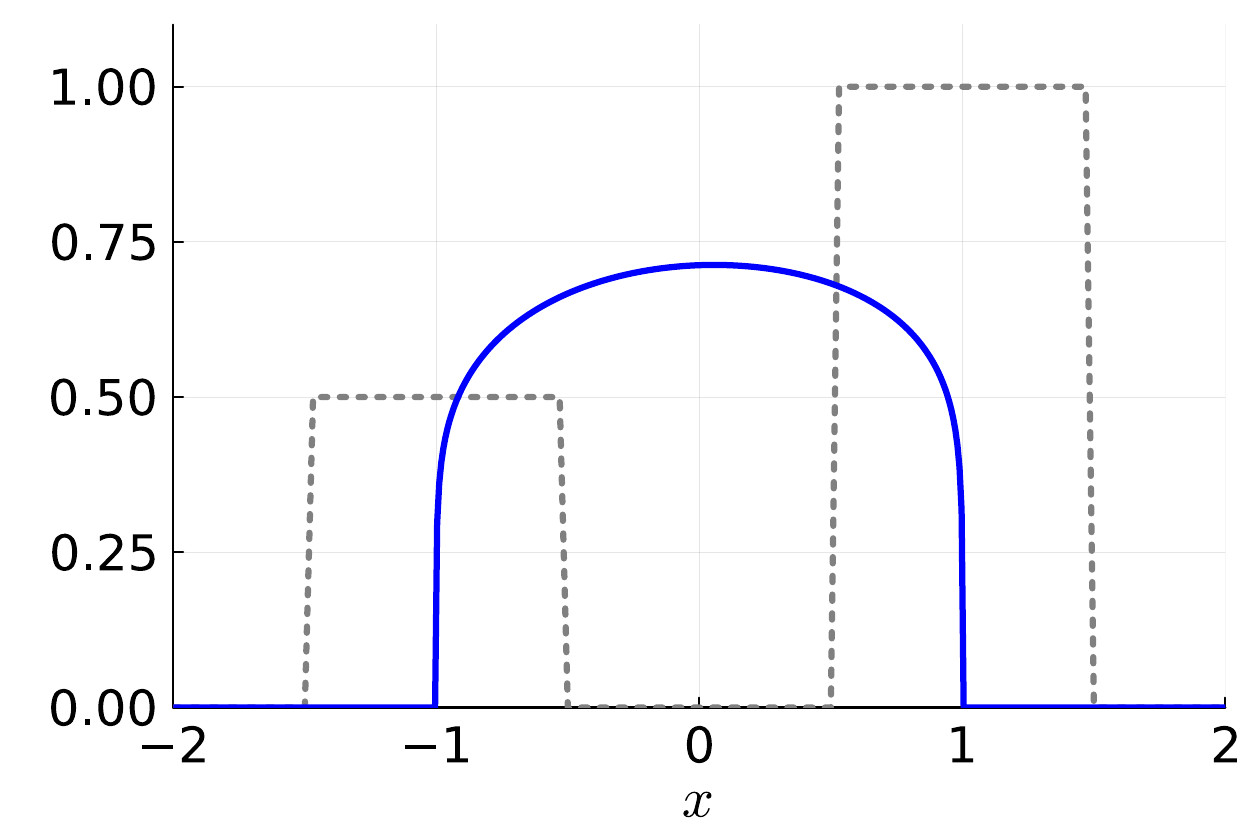}
    \caption{$t=500$}
  \end{subfigure}

  \caption{Existence of compactly supported self-similar profile for $m > 2$  in Section \ref{sec:long}.
    The vertical axis shows the rescaled density $(1+t)^{\beta}\rho(t,x(1+t)^{\beta})$. Dashed lines represent the initial datum and blue lines the numerical solution at current time.\\
    Parameters:  %
    \protect\input{figures/newBarenblatt-m=4.0.tex}.}
  \label{fig:Barenblatt m > 2}
\end{figure}

Using standard scaling arguments we formally expect that the re-scaled function
$$
  v(t,x) = (1+t)^{d \beta} u(t, x (1+t)^{\beta}), \qquad \beta = \frac{1}{d(m-1) + 2(1-s)}
$$
converges to a non-trivial profile as $t \to \infty$. When $m = 2$ and $s < 1$ this is the Barenblatt solution found by \cite{bilerNonlocalPorousMedium2015}.
For $s=1$ this result also  holds  for $m \ge 2$ due to \cite{SerfatyVazquez2014,CarrilloGomezCastroVazquez2022ANONA}.
Our numerical experiments suggest compactly-supported self-similar solutions exist also for $m > 2$ and $s \in (0, \min \{1,\frac{d}{2}\})$, see \Cref{fig:Barenblatt m > 2}.

\subsection{Complicated  domain geometry}\label{complex_geom}

\begin{figure}[hbt!]
  \centering
  \begin{subfigure}{0.41\textwidth}
    \centering
    \includegraphics[width=\textwidth]{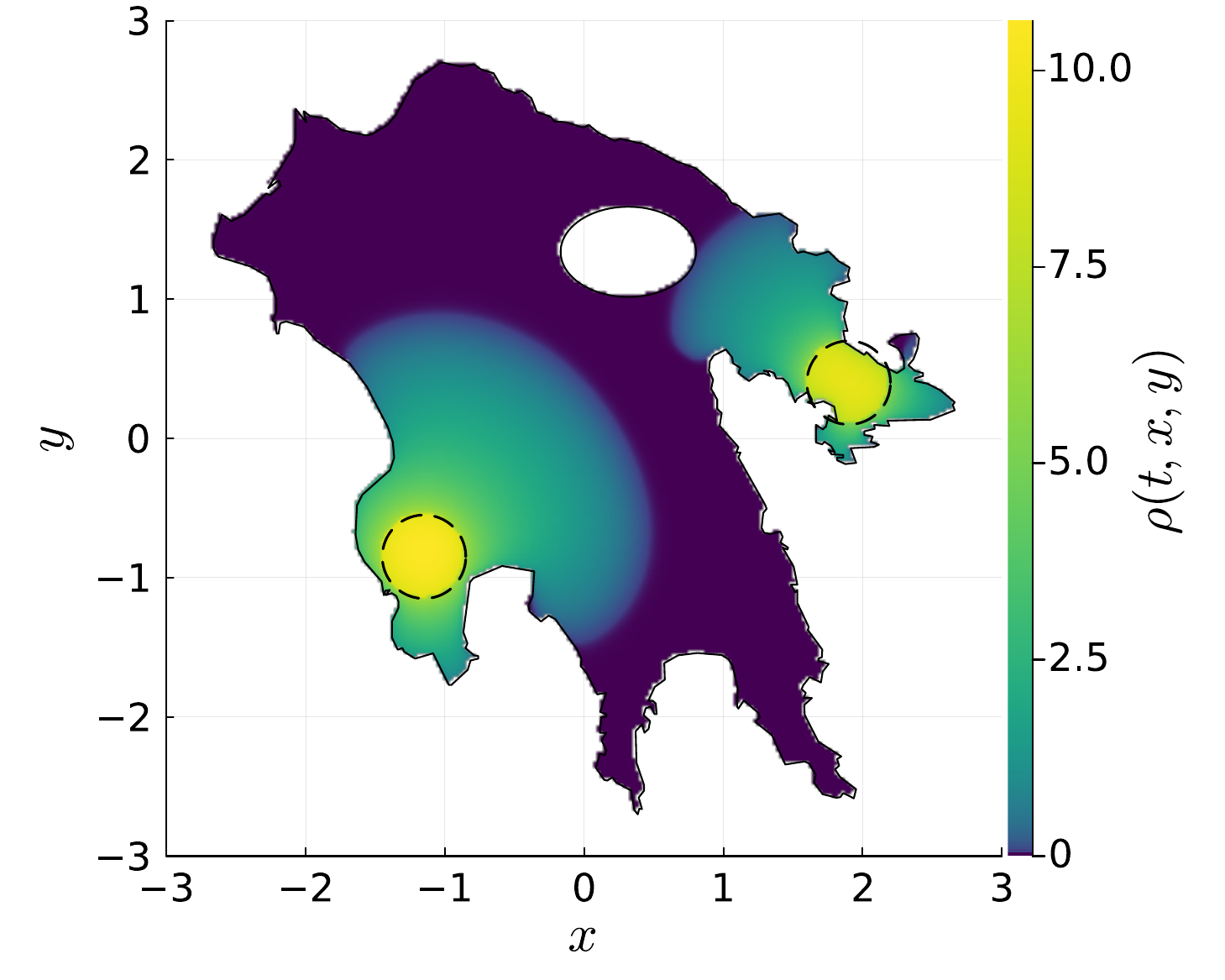}
    \caption{$t=0.5$}
  \end{subfigure}
  \hfill
  \begin{subfigure}{0.41\textwidth}
    \centering
    \includegraphics[width=\textwidth]{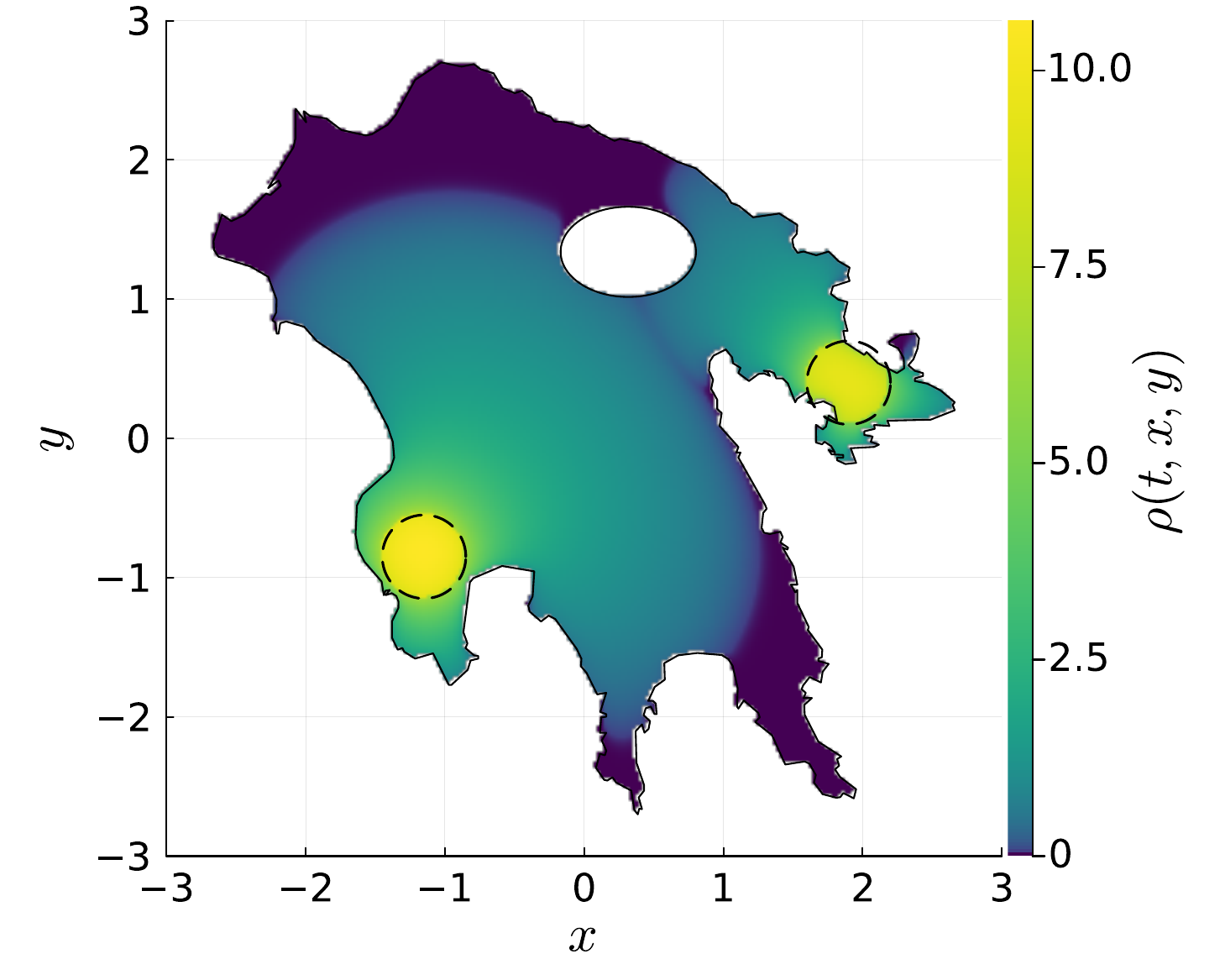}
    \caption{$t=1.25$}
  \end{subfigure}

  \caption{A domain with complicated geometry, Section \ref{complex_geom}.  \protect\input{figures/complicated-example.tex}}
  \label{fig:complicated geometry}
\end{figure}

As a final example we provide a simulation in $d=2$ where $\Omega$
is a complicated non-convex and not simply connected domain.  We give it
the shape of the Peloponnese  peninsula in Greece  with a hole. We start from $\rho_0 = 0$ and include a source  term $f$ in the equation, %
\[
  \partial_t \rho = \nabla \cdot (\rho^{m-1} \nabla (-\Delta)^{-s} \rho)+f.
\]
We take $f$ to be a multiple of the characteristic function of a disjoint union of two balls. To solve this equation numerically,  %
we use our scheme and Strang splitting.  The results are given in  \Cref{fig:complicated geometry}.

\appendix

\section{Definition and properties of the powers of the discrete Laplacian}\label{ap:proppowersdisclap}

The aim of this section is to introduce the discretizations of the spatial operators, namely the inverse fractional Laplacian $(-\Delta)^{-s}$ and the fractional Laplacian $(-\Delta)^s$.

Consider the heat semigroup associated with the Laplace operator. Given a sufficiently regular function $f:\R^d\to \R$, we define $e^{-t(-\Delta)}f \coloneqq w(\cdot,t)$, where $w$ solves
\begin{equation*}
  \left\{
  \begin{aligned}
    \partial_t w(\bm x,t) & = \Delta w(\bm x,t),
                          & \textup{if }         & \bm x \in \R^d,\; t\in(0,\infty), \\
    w(\bm x,0)            & = f(\bm x),
                          & \textup{if }         & \bm x \in \R^d.
  \end{aligned}
  \right.
\end{equation*}
The \textbf{inverse fractional Laplacian} is defined for $s\in(0,1)$ and $d>2s$ as the power $-s$ of the operator $-\Delta$, namely
\begin{align*}
  (-\Delta)^{-s} f(\bm x)
  \coloneqq
  \frac{1}{\Gamma(s)}
  \int_0^\infty e^{-t(-\Delta)}f(\bm x)\,\frac{dt}{t^{1-s}}
  =
  c_{d,-s}
  \int_{\R^d}
  \frac{f(\bm y)}{|\bm x-\bm y|^{d-2s}}\,dy,
\end{align*}
where $c_{d,-s} = \frac{\Gamma\left(\frac{d}{2} - s\right)}{4^s \pi^{d/2} \Gamma(s)}$.
Similarly, the \textbf{fractional Laplacian} is defined for $s\in(0,1)$ as the power $s$ of the operator $-\Delta$, namely
\begin{align*}
  (-\Delta)^{s} f(\bm x)
  \coloneqq
  \frac{1}{\Gamma(-s)}
  \int_0^\infty
  \left(
  e^{-t(-\Delta)}f(\bm x) - f(\bm x)
  \right)
  \frac{dt}{t^{1+s}}
  =
  c_{d,s}\,\mathrm{P.V.}
  \int_{\R^d}
  \frac{f(\bm x)-f(\bm y)}
  {|\bm x-\bm y|^{d+2s}}
  \,dy,
\end{align*}
where $c_{d,s}= s(1-s)\frac{4^{s}\Gamma\left(\frac{d}{2}+s\right)}{\pi^{d/2} \Gamma(2-s)}$.

Finally, let us recall the composition properties of these operators, where we adopt the convention that $-\Delta = (-\Delta)^1$. If $s_1,s_2\in(-1,1]$ with $s_1+s_2\in(-1,1]$ and $d+2a>0$ for every negative $a\in\{s_1,s_2,s_1+s_2\}$, then
\[
  (-\Delta)^{s_1}(-\Delta)^{s_2}
  =
  (-\Delta)^{s_1+s_2}.
\]
In particular, if $d>2s$ (so that the operator $(-\Delta)^{-s}$ is well-defined), the following identity holds
  \[
  (-\Delta)(-\Delta)^{-s}
  =
  (-\Delta)^{1-s}.
\]
\subsection{Definition of the fractional powers of the discrete Laplacian}\label{sec:defdiscFL}

The discretizations used in the paper are the so-called \emph{fractional powers of the discrete Laplacian}, studied in \cite{CiaurriRoncalStingaTorreaVarona2018} for $d=1$ and in \cite{DelTesoEndalJakobsen2018} for $ d \ge 1$. To define them, fix $h>0$ and consider the discrete Laplace operator $-\Delta_h$, defined for $\bm \Rho: \Z^d \to \R$ by
\begin{equation*}
  -\Delta_{h} [\bm \Rho]_{\bm i} \defeq \sum_{k=1}^d \frac{2 \Rho_{\bm i} - \Rho_{\bm i + \bm e_k} - \Rho_{\bm i - \bm e_k}}{h^2}, \quad \textup{for all} \quad \bm i \in \Z^d.
\end{equation*}
In analogy with the continuous case, we consider the heat semigroup associated with the discrete Laplace operator. We define $e^{-t(-\Delta_h)}[\bm \Rho]_{\bm i}\coloneqq W_{\bm i}(t)$ where $\bm W:\Z^d\times[0,\infty)\to \R$ solves
\begin{equation*}
  \left\{
  \begin{aligned}
    \partial_t W_{\bm i}(t) & = \Delta_h[\bm W(t)]_{\bm i},
                            & \textup{if }                  & \bm i \in \Z^d,\; t\in(0,\infty), \\
    W_{\bm i}(0)            & = \Rho_{\bm i},
                            & \textup{if }                  & \bm i \in \Z^d.
  \end{aligned}
  \right.
\end{equation*}
The \textbf{inverse fractional discrete Laplacian} is defined for $s\in(0,1)$ and $d>2s$ as the power $-s$ of the operator $-\Delta_h$, namely
\begin{align}\label{inv-fLap}
  (-\Delta_h)^{-s} [\bm \Rho]_{\bm i}
  \coloneqq
  \frac{1}{\Gamma(s)}
  \int_0^\infty e^{-t(-\Delta_h)}[\bm \Rho]_{\bm i}\,\frac{dt}{t^{1-s}}.
\end{align}
Similarly, the \textbf{fractional discrete Laplacian} is defined for $s\in(0,1)$ as the power $s$ of the operator $-\Delta_h$, namely
\begin{align*}
  (-\Delta_h)^{s} [\bm \Rho]_{\bm i}
  \coloneqq
  \frac{1}{\Gamma(-s)}
  \int_0^\infty
  \left(
  e^{-t(-\Delta_h)}[\bm \Rho]_{\bm i} -  \Rho_{\bm i}
  \right)
  \frac{dt}{t^{1+s}}.
\end{align*}

As in the continuous case, the following composition properties follow: we adopt the convention that $-\Delta_h = (-\Delta_h)^1$. If $s_1,s_2\in(-1,1]$ with $s_1+s_2\in(-1,1]$ and $d+2a>0$ for every negative $a\in\{s_1,s_2,s_1+s_2\}$, then
\[
  (-\Delta_h)^{s_1}(-\Delta_h)^{s_2}
  =
  (-\Delta_h)^{s_1+s_2}.
\]
In particular, if $d>2s$ (so that the operator $(-\Delta_h)^{-s}$ is well-defined), the following identity holds
  \[
  (-\Delta_h)(-\Delta_h)^{-s}
  =
  (-\Delta_h)^{1-s}.
\]

\subsection{Monotonicity properties of the discretization}
A key result is that fractional powers of the discrete Laplacian defined in the previous section can be expressed as monotone discrete operators of finite-difference type. To do so, we rely on the following explicit expressions of the heat kernel and the heat semigroup associated with the discrete Laplacian,
\[
  e^{-t(-\Delta_h)}[\bm \Rho]_{\bm i} = \sum_{\bm m \in \mathbb Z^d} \Rho_{\bm i - \bm m}G_d(\bm m,\tfrac{t}{h^2}) ,
  \quad G_d(\bm m,t) = \prod_{k=1}^d G_1(m_k, t),
  \quad G_1(m,t) = e^{-2t} I_{|m|}(2t),
\]
where $I_n$ denotes the modified Bessel function of the first kind and order $n\in \N$.
Using this expression, in \cite{CiaurriRoncalStingaTorreaVarona2018, DelTesoEndalJakobsen2018} we can find that for $s\in(0,1)$,
\begin{align}
  \label{eq:power discrete Laplacian}
  (-\Delta_h)^{s}  [\bm \Rho]_ {\bm i} = \sum_{\bm j \ne \bm i}  (\Rho_{\bm i} - \Rho_{\bm j}) \omega^{(s,h)}_{\bm i - \bm j}\qquad{and}\qquad                                 (-\Delta_h)^{-s} [\bm \Rho]_{\bm i} = \sum_{\bm j\in \Z^d}\Rho_{\bm j} \omega^{(-s,h)}_{\bm i - \bm j} ,
\end{align}
with weights given by
\begin{equation}
  \tag{PDL}
  \label{eq:power discrete laplacian weights}
  \begin{aligned}
    \omega_{\bm m}^{(-s,h)} & = \frac{1}{\Gamma(s)} \int_0^\infty G_d(\bm m,\tfrac{t}{h^2}) \frac{dt}{t^{1-s}},
                            & \quad                                                                                & \bm m\in\Z^d,\quad d>2s,        \\
    \omega_{\bm m}^{(s,h)}  & = \frac{1}{|\Gamma(-s)|} \int_0^\infty G_d(\bm m,\tfrac{t}{h^2}) \frac{dt}{t^{1+s}},
                            & \quad                                                                                & \bm m\in\Z^d\setminus\{\bm 0\}.
  \end{aligned}
\end{equation}

We have the following properties of the weights, that follow from \cite[Theorem 2.2]{GebertRojas-Molina2020} and \cite[Theorem 8]{DisertoriEscobarRojas-Molina2024}.
\begin{lemma}\label{lem:estweights}
  Let $s\in(0,1)$ and $h>0$, with $d>2s$ for the negative power. The weights defined in \eqref{eq:power discrete laplacian weights} satisfy the following properties.
  \begin{enumerateroman}
    \item The following scaling of the weights hold:
    \[
      \omega_{\bm m}^{(-s,h)} = h^{2s}\, \omega_{\bm m}^{(-s,1)}, \qquad
      \omega_{\bm m}^{(s,h)} = h^{-2s}\, \omega_{\bm m}^{(s,1)}.
    \]
    The first identity also holds for $\bm m=\bm 0$, with $0<\omega_{\bm 0}^{(-s,1)}<\infty$.
    \item There
    are constants $c(d,s),C(d,s)>0$ such that
    \begin{equation}
      \label{eq:pdl weight estimate s>0}
      \frac{c(d,s)}{|\bm m|^{d \pm 2s}} \le \omega_{\bm m}^{(\pm s,1)} \le \frac{C(d,s)}{|\bm m|^{d \pm 2s}},
      \quad \text{for all } \bm m\in \Z^d\setminus\{\bm 0\}.
    \end{equation}

    \item We have that
    \begin{equation*}
      c(d,s)\frac{h^d}{|\bm x_{\bm m}^{(h)}|^{d \pm 2s}} \le \omega_{\bm m}^{(\pm s,h)} \le C(d,s)\frac{h^d}{|\bm x_{\bm m}^{(h)}|^{d \pm 2s}},
      \quad \text{for all } \bm m\in \Z^d\setminus\{\bm 0\}.
    \end{equation*}
  \end{enumerateroman}
\end{lemma}

\subsection{Proof of the discrete Hardy-Littlewood-Sobolev inequality}\label{pf:HLS}
\begin{proof}[Proof of \Cref{eq:discrete HLS}]
  By
  Proposition (a) in \cite{SteinWainger2000}, if $0 < \lambda < d$, $1 < p < q < \infty$, and $\frac 1 q + 1 = \frac{1}{p} + \frac{%
      \lambda}{d}$, then
  \begin{equation}\label{eq:hardydiscgen}
    \bigg(\sum_{\bm i \in \mathbb Z^d} \bigg| \sum_{\substack{\bm j \in \mathbb Z^d \setminus \{0\}}} P_{i-j} |\bm j|^{-\lambda} \bigg|^q \bigg)^{\frac 1 q} \le A_{q,p} \bigg(\sum_{\bm i \in \mathbb Z^d} |P_i|^{p}\bigg)^{\frac 1 p}.
  \end{equation}
  We note that
  \begin{align*}
    (-\Delta_h)^{-s} [\bm \Rho]_{\bm i} =   P_{\bm i}\omega_{\bm 0}^{(-s,h)} + \sum_{\bm j \ne 0}  P_{\bm i - \bm j}\omega_{\bm j }^{(-s,h)},
  \end{align*}
  which implies
  \begin{align*}
    \left\|(-\Delta_{h})^{-s} [\bm \Rho]\right\|_{\ell^{q}_{h}(\mathbb Z^d)}
     & \le  \omega_{\bm 0}^{(-s,h)} \|\bm \Rho \|_{\ell^{q}_{h}(\mathbb Z^d)}
    + \bigg( \sum_{\bm i\in \Z^d}  h^d \bigg| \sum_{\bm j \ne 0}   P_{\bm i - \bm j}\omega_{\bm j}^{(-s,h)} \bigg|^{ q}\bigg)^{\frac 1 q}.
  \end{align*}
  Note that $\|\bm \Rho \|_{\ell^{q}(\mathbb Z^d)} \leq
    \|\bm \Rho \|_{\ell^{p}(\mathbb Z^d)}$ since $q>p$ and hence $\|\bm \Rho \|_{\ell^{q}_{h}(\mathbb Z^d)} \leq h^{d\left(\frac{1}{q}-\frac{1}{p}\right)}
    \|\bm \Rho \|_{\ell^{p}_{h}(\mathbb Z^d)}$. Since  $\omega_{\bm j}^{(-s,h)}= h^{2s} \omega_{\bm j}^{(-s,1)}$ and $\omega_{\bm j}^{(-s,1)}\lesssim|\bm j|^{-d+2s}$ for $\bm j\not=\bm 0$ by \Cref{lem:estweights}, we can then use \eqref{eq:hardydiscgen} with $\lambda =d-2s$ to get
  \begin{align*}
    \left\|(-\Delta_{h})^{-s} \bm \Rho\right\|_{\ell^{q}_{h}(\mathbb Z^d)}
     & \le  h^{d\left(\frac{1}{q}-\frac{1}{p}\right)+2s}\omega_{\bm 0}^{(-s,1)} \|\bm \Rho \|_{\ell^{p}_{h}(\mathbb Z^d)} + C h^{\frac{d}{q}+2s}\bigg( \sum_{\bm i\in \Z^d} \bigg|  \sum_{\bm j\ne \bm 0}  |\bm j|^{-d+2s}  |\Rho_{\bm i - \bm j}|\bigg|^{ q}\bigg)^{\frac 1 q}
    \\
     & \le h^{d\left(\frac{1}{q}-\frac{1}{p}\right)+2s}\omega_{\bm 0}^{(-s,1)} \|\bm \Rho \|_{\ell^{p}_{h}(\mathbb Z^d)} + C h^{\frac{d}{q}+2s}h^{-\frac dp}\Big(h^d \sum_{\bm i} |\Rho_{\bm i}|^{ p}\Big)^{\frac 1 p}                                                          \\
     & =h^{d\left(\frac{1}{q}-\frac{1}{p}\right)+2s} \big(\omega_{\bm 0}^{(-s,1)} + C\big)\left\|\bm \Rho\right\|_{\ell^p_{h}(\mathbb Z^d)}.
  \end{align*}
  Finally, note that $d(\frac{1}{q}-\frac{1}{p})+2s=0$ by the choice of $\lambda=d-2s$ made in \eqref{eq:hardydiscgen}. This concludes the proof.
\end{proof}
\begin{remark}
  From the proof we see that this type of discrete Hardy-Littlewood-Sobolev inequality %
  holds for any quadrature discretization on $\Z^d$ of the inverse fractional Laplacian with nonnegative weights that are upper bounded by $Ch^{2s}|j|^{-d+2s}$.
\end{remark}

\subsection{Discrete interpolation inequalities}\label{sec:intepineq}

\begin{proof}[Proof of \Cref{lem:spectral powers discrete Lap interpolation lemma}]
  For $h>0$, the semi-discrete Fourier transform on $h\Z^d$ is defined by
  \begin{equation*}
    \mathcal F_h[\bm\Rho](\bm\xi)
    \defeq \frac{h^d}{(2\pi)^{d/2}}\sum_{\bm j\in\Z^d}
           \Rho_{\bm j} e^{\mathrm i h\bm j\cdot\bm\xi},
    \qquad \bm\xi\in[-\pi/h,\pi/h)^d.
  \end{equation*}
  We can assume that $h=1$ since the general case then follows by scaling properties of the weights in \Cref{lem:estweights}. The result is trivial for $\theta = 0$ and $\theta = 1$ so we can also assume $\theta \in (0,1)$.
  On the unit grid,
  \begin{equation*}
    \mathcal F_1[(-\Delta_1) \bm P] (\bm \theta) = m(\bm \theta) \mathcal F_1[\bm P] (\bm \theta) \qquad \text{where}\qquad m(\bm \theta) = 2\sum_{k=1}^d (1 - \cos (\bm \theta \cdot \bm e_k)).
  \end{equation*}
  Applying $\mathcal F_1$ to the discrete heat equation gives
  $\mathcal F_1[e^{t\Delta_1}[\bm \Rho]](\bm\theta)=e^{-t m(\bm\theta)}\mathcal F_1[\bm \Rho](\bm\theta)$.
  For $s\in(0,1)$, the change of variables $r=t\,m(\bm\theta)$ in the semigroup formula for the positive power in \Cref{sec:defdiscFL} gives
  $\mathcal F_1[(-\Delta_1)^s[\bm \Rho]](\bm\theta)=m(\bm\theta)^s\mathcal F_1[\bm \Rho](\bm\theta)$. By Parseval's identity,
  \begin{align*}
    \sum_{\bm i} | (-\Delta_1 )^s [\bm \Rho]_{\bm i} |^2
     & = \int_{[-\pi,\pi)^d}  |\mathcal F_1[(-\Delta_1)^s \bm P] (\bm \theta)|^2d \bm \theta=\int_{[-\pi,\pi)^d} m(\bm \theta)^{2s} |\mathcal F_1[\bm \Rho] (\bm \theta)|^2 d \bm \theta
    \\
     & = \int_{[-\pi,\pi)^d} \left(m(\bm \theta)^{2s_1} |\mathcal F_1[\bm \Rho] (\bm \theta)|^{2} \right)^\theta \left( m(\bm \theta)^{2s_2} |\mathcal F_1[\bm \Rho] (\bm \theta)|^{2} \right)^{1-\theta} d \bm \theta.
  \end{align*}
  We then conclude by
  Hölder's inequality with $p = \frac 1 \theta$ and $p' = \frac 1 {1-\theta}$ followed by another application of Parseval.
\end{proof}

\subsection{Consistency of the discrete fractional gradient}
\begin{lemma}\label{lem:consisFraGra}
  Assume $s\in(0,1)$, $d>2s$, and $h>0$. There is a constant $C=C(d,s)>0$ such that,
  for $\phi\in C_c^\infty(\R^d)$, $\Phi_{\bm i}=\phi(\bm x_{\bm i}^{(h)})$,
  and $k=1,\ldots,d$,
  \[
    \sup_{\bm i\in\Z^d}\left|
      \partial_{x_k}(-\Delta)^{-s}\phi(\bm x_{\bm i}^{(h)})
      -\frac{(-\Delta_h)^{-s}[\bm\Phi]_{\bm i}
                  -(-\Delta_h)^{-s}[\bm\Phi]_{\bm i-\bm e_k}}{h}
    \right|\le C h\|\phi\|_{W^{d+2,1}(\R^d)} .
  \]
\end{lemma}

\begin{proof}
Set $Q_h=[-\pi/h,\pi/h)^d$ and $c_d=(2\pi)^{-d/2}$. With
$\mathcal{F}[\phi](\xi)=c_d\int_{\R^d}e^{\mathrm i x\cdot\xi}\phi(x)\,dx$,
the Poisson summation formula \cite[Theorem~3.2.8]{Grafakos2014} on $h\Z^d$ reads
\begin{equation}\label{eq:poissum}
 \mathcal{F}_h[\bm\Phi](\xi)
 :=c_d h^d\sum_{\bm j\in\Z^d}\Phi_{\bm j}e^{\mathrm i h\bm j\cdot\xi}
 =\sum_{\bm n\in\Z^d}\mathcal{F}[\phi](\xi+2\pi\bm n/h),\qquad \xi\in Q_h .
\end{equation}
Write $\nabla_k^{1-2s}\phi=\partial_{x_k}(-\Delta)^{-s}\phi$ and  $\nabla_{h,k}^{1-2s}[\bm\Phi]$ for its discrete version. Their Fourier and semi-discrete Fourier transforms are
$a(\xi)\mathcal F[\phi](\xi)$ and $a_h(\xi)\mathcal F_h[\bm\Phi](\xi)$, with symbols
\[
 a(\xi)=-\mathrm i\xi_k|\xi|^{-2s},\qquad
 a_h(\xi)=\frac{1-e^{\mathrm i h\xi_k}}{h}\,\lambda_h(\xi)^{-s},\qquad
 \lambda_h(\xi)=\frac4{h^2}\sum_{j=1}^d\sin^2(h\xi_j/2).
\]
By the semi-discrete Fourier inversion formula~\cite[Section~2.1, p.~44]{Strikwerda2004} and \eqref{eq:poissum},
\begin{align*}
 \nabla_{h,k}^{1-2s}[\bm\Phi]_{\bm i}
 &=c_d\int_{Q_h}e^{-\mathrm i h\bm i\cdot\xi}a_h(\xi)\mathcal{F}_h[\bm\Phi](\xi)\,d\xi=
   c_d\int_{\R^d}e^{-\mathrm i h\bm i\cdot\eta}a_h(\eta)\mathcal{F}[\phi](\eta)\,d\eta .
\end{align*}
This, together with the continuous inversion formula, yields for all $\bm i\in \Z^d$
\begin{align*}
\left|\nabla_k^{1-2s}\phi(h\bm i)-\nabla_{h,k}^{1-2s}[\bm\Phi]_{\bm i}\right|
 &\leq c_d\int_{\R^d}|a(\xi)-a_h(\xi)|\,|\mathcal{F}[\phi](\xi)|\,d\xi \lesssim \|\phi\|_{W^{d+2,1}(\R^d)} \int_{\R^d}\frac{|a(\xi)-a_h(\xi)|}{(1+|\xi|)^{d+2}}d\xi.
\end{align*}
We used that $|\mathcal F[\phi](\xi)|\lesssim \|\phi\|_{L^1}$ for $|\xi|\le1$ and $|\mathcal F[\phi](\xi)|\lesssim |\xi|^{-d-2}\|\phi\|_{W^{d+2,1}(\R^d)}$ for $|\xi|>1$.
Thus, it suffices to bound by $Ch$ each of the three integrals
\[
I_1(h)= \int_{Q_h}\frac{|a(\xi)-a_h(\xi)|}{(1+|\xi|)^{d+2}}\,d\xi,\quad
I_2(h)= \int_{\R^d\setminus Q_h}\frac{|a(\xi)|}{(1+|\xi|)^{d+2}}\,d\xi,\quad
I_3(h) =\int_{\R^d\setminus Q_h}\frac{|a_h(\xi)|}{(1+|\xi|)^{d+2}}\,d\xi.
\]
Let us estimate the error between symbols $|a-a_h|$ on $Q_h$. By Taylor's formula,
\[
 \left|\frac{1-e^{\mathrm i h\xi_k}}{h}+\mathrm i\xi_k\right|\le C h|\xi|^2, \quad \lambda_h(\xi)\asymp|\xi|^2, \quad
 \big|\lambda_h(\xi)-|\xi|^2\big|\le C h^2|\xi|^4 \quad \textup{for all} \quad \xi \in Q_h.
\]
For  all $\xi\in Q_h\setminus\{0\}$, we have that $h|\xi|\le\pi\sqrt d$, and thus
\begin{align*}
 |a_h(\xi)-a(\xi)|
 &\le \left|\frac{1-e^{\mathrm i h\xi_k}}h+\mathrm i\xi_k\right|\lambda_h(\xi)^{-s}
      +|\xi_k|\big|\lambda_h(\xi)^{-s}-|\xi|^{-2s}\big|\\
 &\lesssim h|\xi|^{2-2s}
      +|\xi_k|\,|\xi|^{-2s-2}\big|\lambda_h(\xi)-|\xi|^2\big|\lesssim \big(h|\xi|^{2-2s}+h^2|\xi|^{3-2s}\big)
 \le Ch|\xi|^{2-2s}.
\end{align*}
This gives the bound for $I_1(h)$. Moreover
$|a(\xi)|\le Ch|\xi|^{2-2s}$ in $\R^d\setminus Q_h$, since $h|\xi|\ge\pi$ there, which gives the bound for $I_2(h)$. Let us finally estimate $I_3(h)$. By periodicity and
the bound $|a_h(\eta)|\le C|\eta|^{1-2s}$ on $Q_h\setminus\{0\}$,
\[
 \int_{Q_h+2\pi\bm n/h}|a_h(\xi)|\,d\xi
 =\int_{Q_h}|a_h(\eta)|\,d\eta
 \le C\int_{Q_h}|\eta|^{1-2s}\,d\eta
 \le C h^{2s-1-d}.
\]
For $\xi\in Q_h+2\pi\bm n/h$ with $\bm n\ne0$, we have $|\xi|\ge\pi|\bm n|/h$, and 
 $(1+|\xi|)^{-(d+2)}
 \leq(1+|\xi|)^{-(d+2-2s)}
 \le \left(h/(\pi|\bm n|)\right)^{d+2-2s}$. Using this bound on each translated cube gives
\begin{align*}
I_3(h)
 &\le \sum_{\bm n\ne0}\left(\frac{h}{\pi|\bm n|}\right)^{d+2-2s}
       \int_{Q_h+2\pi\bm n/h}|a_h(\xi)|\,d\xi\le C h\sum_{\bm n\ne0}\frac{1}{|\bm n|^{d+2-2s}},
\end{align*}
which concludes the proof by the summability of the last term.
\end{proof}

\section*{Acknowledgements}

The research of DGC was partially supported by grants RYC2022-037317-I from the Spanish Government.
The research of the DGC and FdT was partially supported by PID2023-151120NA-I00 from the Spanish Government. The research of FdT was partially supported by grant CNS2024-154515 from the Spanish Governmen. ERJ received funding from the Research Council of
Norway under Grant Agreement No. 325114 “IMod. Partial differential equations,
statistics and data: An interdisciplinary approach to data-based modelling”.

\section*{Declaration of use of AI}

The generative AI tools Claude Fable 5.2 (Anthropic) and ChatGPT-6.2 Astra (OpenAI) were used for text manipulations and the numerical experiments. We used OpenAI Codex to review and refine parts of the convergence proof, including the extension of the range in which the flux is identified through the velocity and the adaptation of the duality argument of Stan, del Teso and V\'azquez~\cite{stan2019ExistenceWeakSolutions} to the discrete setting. The authors retain responsibility for the mathematical claims, proofs, numerical results, and final content of the paper.

\printbibliography

\printaddresses

\end{document}